\documentclass[11pt]{amsart}

\usepackage[a4paper,textwidth=150mm,textheight=232mm,centering,headsep=8mm,footskip=11mm]{geometry}
\usepackage[T1]{fontenc}
\usepackage{lmodern}
\usepackage{amsmath,amssymb,amsthm,mathtools}
\usepackage[shortlabels]{enumitem}
\usepackage{graphicx}
\usepackage{array,booktabs,placeins}
\usepackage[final]{microtype}
\usepackage{xcolor}
\usepackage[colorlinks=true,linkcolor=blue!45!black,citecolor=blue!45!black,urlcolor=blue!45!black]{hyperref}
\hypersetup{pdftitle={Quadratic integers in the connectedness loci of collinear fractals},pdfauthor={Bernat Espigul\'e},pdfsubject={Connectedness loci, quadratic integers, self-affine sets and self-similar measures}}
\usepackage[capitalise,nameinlink]{cleveref}

\graphicspath{{figures/}}

\newtheorem{theorem}{Theorem}[section]
\newtheorem{proposition}[theorem]{Proposition}
\newtheorem{lemma}[theorem]{Lemma}
\newtheorem{corollary}[theorem]{Corollary}
\newtheorem{maintheorem}{Theorem}

\newtheorem{maincorollary}[theorem]{Corollary}
\theoremstyle{definition}

\newtheorem{question}[theorem]{Question}
\theoremstyle{remark}
\newtheorem{remark}[theorem]{Remark}
\numberwithin{equation}{section}

\crefname{maintheorem}{Theorem}{Theorems}
\Crefname{maintheorem}{Theorem}{Theorems}
\crefname{maincorollary}{Corollary}{Corollaries}
\Crefname{maincorollary}{Corollary}{Corollaries}
\crefname{question}{Question}{Questions}
\crefname{figure}{Figure}{Figures}
\Crefname{figure}{Figure}{Figures}
\AddToHook{env/proposition/begin}{\crefalias{theorem}{proposition}}
\AddToHook{env/lemma/begin}{\crefalias{theorem}{lemma}}
\AddToHook{env/corollary/begin}{\crefalias{theorem}{corollary}}
\AddToHook{env/maincorollary/begin}{\crefalias{theorem}{maincorollary}}
\AddToHook{env/definition/begin}{\crefalias{theorem}{definition}}
\AddToHook{env/question/begin}{\crefalias{theorem}{question}}
\AddToHook{env/remark/begin}{\crefalias{theorem}{remark}}

\newcommand{\C}{\mathbb C}
\newcommand{\R}{\mathbb R}
\newcommand{\Z}{\mathbb Z}

\newcommand{\Dbar}{\overline{\mathbb D}}
\newcommand{\calM}{\mathcal M}
\newcommand{\calR}{\mathcal R}
\newcommand{\calX}{\mathcal X}
\newcommand{\calE}{\mathcal E}
\newcommand{\calC}{\mathcal C}
\newcommand{\Thetafin}{\Theta_{\mathrm{fin}}}
\DeclareMathOperator{\Real}{Re}
\DeclareMathOperator{\Imag}{Im}
\DeclareMathOperator{\interior}{int}
\DeclareMathOperator{\dist}{dist}
\DeclareMathOperator{\area}{area}
\DeclareMathOperator{\por}{por}
\newcommand{\dimH}{\dim_{\mathrm H}}
\newcommand{\dimP}{\dim_{\mathrm P}}
\newcommand{\doi}[1]{\href{https://doi.org/#1}{doi:#1}}

\begin{document}

\title[Quadratic integers in collinear connectedness loci]{Quadratic integers in the connectedness loci\\ of collinear fractals}

\author{Bernat Espigul\'e}
\address{Universitat de Girona, Girona, Catalonia, Spain}
\email{bernat@espigule.com}
\urladdr{\href{https://orcid.org/0000-0002-8036-7851}{0000-0002-8036-7851}}

\date{30 November 2026}
\subjclass[2020]{Primary 28A80; Secondary 11C08, 11R06, 11R11, 28A78, 30C15, 42B10, 52C20}
\keywords{Connectedness locus, iterated function system, self-affine set, self-affine tile,
self-similar measure, Bernoulli convolution, Mahler measure, quadratic integer,
polynomials of bounded height, porosity}

\begin{abstract}
We study self-similar sets generated by equally spaced collinear digits in a
non-real quadratic base. Trace and norm give the exact connectedness
threshold. An analysis of real eigenvalues completes the classification for
expanding planar integer matrices with a cyclic digit direction and identifies
the infinite family on which the threshold conjectured by Liu, Luo and Xie is
one digit too large. For an explicit trace range, we describe
boundary-to-interior transitions and establish a logarithmic depth law for
canonical capture, a finite test for interior membership. We also prove
porosity and local dimension gaps for the parameters missed by capture.
At every expanding non-real quadratic integer, simple roots of monic integer
polynomials of bounded height attain the optimal exponential approximation
scale. The equal-weight measure on \(n\) consecutive digits has a bounded
density exactly when the norm divides \(n\); otherwise its Hausdorff dimension
is below two, even when its support has interior. We give a direct
fundamental-cell proof of the underlying determinant obstruction and deduce
a corresponding classification for cyclic integral dilations in every dimension.
\end{abstract}

\maketitle

% ---------------------------------------------------------------------------
\section{Introduction}\label{sec:intro}

The two-map system in complex base \(1+i\) produces the twin-dragon tile,
and its equal-weight measure is normalized area measure. With three
consecutive digits in the same base, the attractor still contains a translate
of this tile, but the measure is singular and has Hausdorff dimension below
two. Four digits give a continuous density. Connectedness has its own
threshold: in base \(3+i\sqrt2\), the attractor first becomes connected at
seven digits, tiles the plane at eleven, and has positive-area overlaps
between adjacent pieces at twelve.

Our main classification determines the connectedness threshold for every
expanding planar integer matrix with a cyclic digit direction. It proves the
threshold conjectured by Liu, Luo and Xie~\cite{LiuLuoXie2014} in the non-real
case and identifies exactly the infinite family of real-eigenvalue exceptions
(\cref{thm:A,thm:E,cor:LLX-real}). For non-real quadratic bases, the same
lattice arithmetic also controls the position of a parameter in the
connectedness locus, finite certificates of interior membership, and
approximation by bounded-height polynomial roots. The distribution of mass
has a separate arithmetic criterion: divisibility by the norm. These results
explain why connectedness, interior membership and absolute continuity can
change at different digit counts.

For integers \(m\ge1\) and complex numbers \(c\) with \(|c|>1\), let
\[
 A_m=\{-m+1,-m+3,\ldots,m-1\},\qquad
 E(c,m)=\Bigl\{\sum_{k\ge0}t_kc^{-k}:t_k\in A_m\Bigr\}.
\]
Thus \(E(c,m)\) is the attractor of the \(m\) contracting similarities
\(z\mapsto t+z/c\), \(t\in A_m\), whose fixed points are equally spaced on a
line. For \(n\ge2\) the \emph{connectedness locus} is
\[
 \calM_n=\{c\in\C\setminus\Dbar: E(c,n)\text{ is connected}\}.
\]
All interiors and boundaries are taken in \(\C\).
For \(n=2\) and \(\lambda=1/c\), the set \(E(c,2)\) is the attractor of the pair
\(z\mapsto\lambda z\pm1\), and \(\calM_2\) is the ``Mandelbrot set for pairs of
linear maps'' of Barnsley and Harrington~\cite{BarnsleyHarrington1985}. It was
studied by Bousch~\cite{Bousch1992Thesis,Bousch1993},
Bandt~\cite{Bandt2002}, Solomyak and Xu~\cite{SolomyakXu2003},
Solomyak~\cite{Solomyak2004,Solomyak2005Asymptotic} and Shmerkin and
Solomyak~\cite{ShmerkinSolomyak2006}; Calegari, Koch and
Walker~\cite{CalegariKochWalker2017} proved Bandt's conjecture that its
interior is dense away from the real axis, and Calegari and
Walker~\cite{CalegariWalker2026} introduced laminations and external angles.  For
general \(n\) these loci were studied in~\cite{Espigule2026Holes,Espigule2026Regular,EspiguleJuher2026InteriorLayers,EspiguleJuherSaldana2024CollinearFractals};
in particular, for every \(n\ge2\), \(\calM_n\) has infinitely many holes
(\cite{CalegariKochWalker2017} for \(n=2\),~\cite{Espigule2026Holes} for
\(n\ge3\)), and every non-real point of \(\calM_n\) is a limit of interior
points~\cite{CalegariKochWalker2017,Espigule2026Regular}.

The locus \(\calM_n\) is arithmetic in two ways. For a nonzero polynomial
\(P(z)=\sum_{j=0}^d p_jz^j\in\Z[z]\), its \emph{height} is
\(H(P)=\max_{0\le j\le d}|p_j|\). Write
\(D_n=\{-n+1,\ldots,n-1\}\), and let \(\calR_n\) be the set of roots of monic
integer polynomials with \(H(P)\le n-1\). Then
\(\calM_n=\overline{\calR_n}\setminus\Dbar\)~\cite[Proposition~2.3]{EspiguleJuher2026InteriorLayers}; the closures of the
non-real roots of all integer polynomials of bounded height are studied in~\cite{Espigule2026RootClosures}.  Second, since
\(A_n-A_n=A_{2n-1}\), connectedness is decided by one \emph{marked point}:
\begin{equation}\label{eq:marked-intro}
 c\in\calM_n\quad\Longleftrightarrow\quad 2c\in E(c,2n-1)
\end{equation}
(Hata's criterion~\cite{Hata1985} reduces connectedness to intersections of
first-level pieces; the neighbouring-piece criterion behind \eqref{eq:marked-intro} is in~\cite[p.~41]{Bousch1992Thesis}; for the marked-point form see~\cite{EspiguleJuherSaldana2024CollinearFractals} and~\cite[Proposition~2.2]{EspiguleJuher2026InteriorLayers}).  An
\emph{address} of \(2c\) is a sequence \((t_k)_{k\ge0}\) in \(A_{2n-1}\) with
\(2c=\sum_kt_kc^{-k}\).

These loci also describe planar self-affine sets. Let \(A\in M_2(\Z)\) be
expanding, meaning that every eigenvalue has modulus greater than one,
with characteristic polynomial \(X^2+bX+\nu\), and let
\(v\in\R^2\) be cyclic for \(A\), meaning that \(v,Av\) are linearly independent. Liu, Luo and Xie~\cite{LiuLuoXie2014} studied the
connectedness of the self-affine set
\(T(A,\mathcal D)=\{\sum_{k\ge1}A^{-k}d_k:d_k\in\mathcal D\}\) with consecutive
collinear digits \(\mathcal D=\{0,1,\ldots,m\}v\), \(m\ge1\); for \(m=|\nu|-1\) these are
self-affine tiles, whose connectedness was characterized by Kirat and
Lau~\cite{KiratLau2000} and whose topology is described
in~\cite{Akiyama2021CollinearTiles,LeungLau2007}.  If \(b^2<4\nu\) and
\(\lambda\) is an eigenvalue of \(A\), then \(T(A,\mathcal D)\) is an affine
image of \(E(\lambda,m+1)\) (\cref{sec:proof-A}). Liu, Luo and Xie found the
exact connectedness threshold when \(b^2\in\{\nu,2\nu,3\nu\}\) or \(b=0\)~\cite[Theorem~1.2]{LiuLuoXie2014}, and conjectured it in general~\cite[Conjecture~3.3]{LiuLuoXie2014}.

The results are organized around three transitions: connectedness before
and at the tiling level; capture and polynomial-root approximation near a
tiling parameter; and the distribution of mass as the digit count varies.
The lattice-tiling facts used below come from the established tile theory,
while the extensions are identified after
\cref{thm:C}. The relation of the measure criterion to earlier integral
self-affine criteria is explained after \cref{thm:F}.

\subsection{Connectedness of quadratic integers}
For integers \(\nu\ge2\) and \(0\le a<2\sqrt\nu\) put
\[
 q_{\nu,a}=\frac{a+i\sqrt{4\nu-a^2}}2,\qquad q_{\nu,a}^2-aq_{\nu,a}+\nu=0 .
\]
As \(\nu\) and \(a\) vary, \(q_{\nu,a}\) runs through the non-real quadratic
integers of modulus greater than \(1\) in the closed first quadrant; \(a\) is the
trace and \(\nu=|q_{\nu,a}|^2\) the norm.  Since
\(\calM_n\) is invariant under \(c\mapsto\overline c\) and \(c\mapsto-c\), they
represent all non-real quadratic integers outside \(\Dbar\). Define
\[
 n_0(\nu,a)=\min\bigl\{\nu,\max\{a,\nu-a+2\}\bigr\}.
\]

\begin{maintheorem}\label{thm:A}
Let \(c\) be a non-real quadratic integer with minimal polynomial
\(X^2-aX+\nu\) and \(|c|>1\). For every integer \(n\ge2\),
\[
 c\in\calM_n\quad\Longleftrightarrow\quad n\ge n_0(\nu,|a|).
\]
\end{maintheorem}

\begin{maincorollary}\label{cor:LLX}
Let \(A\in M_2(\Z)\) be expanding with characteristic polynomial
\(X^2+bX+\nu\), where \(b^2<4\nu\). Let \(m\ge1\) be an integer and \(v\in\R^2\setminus\{0\}\). Then
\(T(A,\{0,1,\ldots,m\}v)\) is connected if and only if
\(m\ge\max\{\nu-|b|+1,|b|-1\}\) when \(|b|\ge2\), and \(m\ge\nu-1\) when
\(|b|\le1\).  Thus~\cite[Conjecture~3.3(ii)]{LiuLuoXie2014} holds for all
matrices with non-real eigenvalues.
\end{maincorollary}

\noindent For real eigenvalues the conjecture can fail; see
\cref{thm:E,cor:LLX-real}.

\begin{figure}[tbp]
  \centering
  \includegraphics[width=0.95\linewidth]{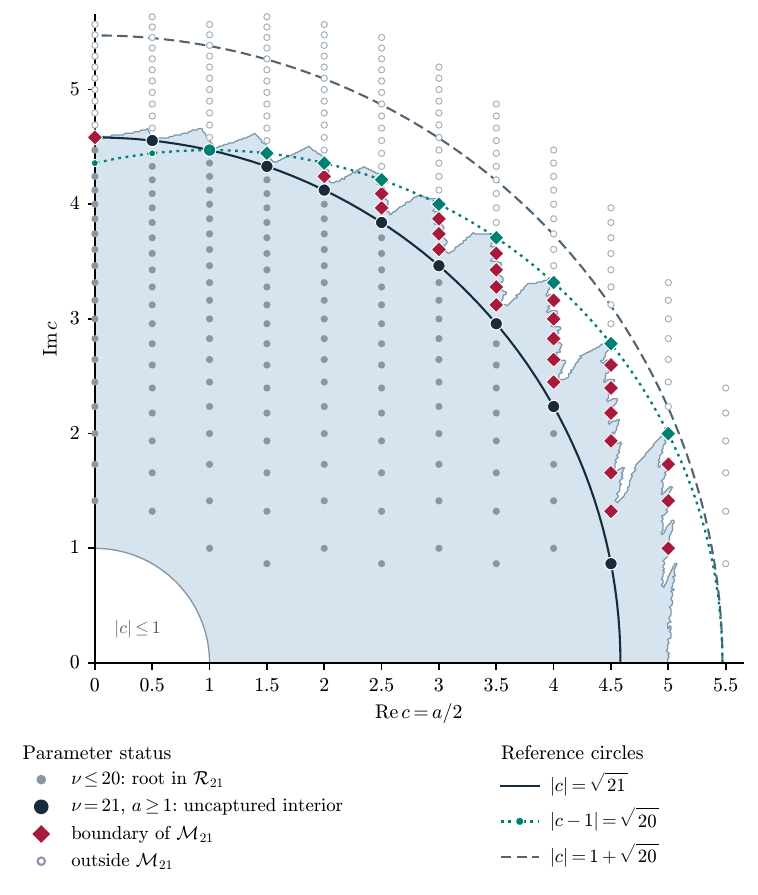}
  \caption{The non-real quadratic integers \(q_{\nu,a}\) of the closed first
  quadrant at \(n=21\). Small filled circles: \(\nu\le20\), roots of
  \(X^2-aX+\nu\) in \(\calR_{21}\), interior and captured. Large filled circles: the nine points
  \(q_{21,a}\), \(1\le a\le9\), interior points of \(\calM_{21}\) that are
  neither in \(\calR_{21}\) nor captured (\cref{thm:B,thm:C}). Diamonds: the \(33\)
  boundary points, namely \(i\sqrt{21}\) (\cref{rem:trace-zero}) and the
  \(q_{\nu,a}\) with \(\nu\ge22\) and \(|q_{\nu,a}-1|\le\sqrt{20}\)
  (\cref{thm:B}). Hollow circles: points outside \(\calM_{21}\)
  (\cref{thm:A}). Teal symbols retain their shape and mark the eleven
  parameters on \(|c-1|=\sqrt{20}\), equivalently \(\nu-a=19\): two roots,
  one uncaptured interior point and eight boundary points. The quarter unit
  disk is excluded; horizontal ticks occur at integer values of \(2\Real c\).
  The non-real part of \(\calM_{21}\) lies in the disk
  \(|c|\le1+\sqrt{20}\) (\cref{sec:enclosure}); the pale region is a
  finite-depth numerical outline of \(\calM_{21}\), for orientation only.}
  \label{fig:m21}
\end{figure}

The norm \(\nu\) controls the finer position of \(q_{\nu,a}\) relative to
\(\calM_n\), as summarized in \cref{fig:m21}.

\begin{maintheorem}\label{thm:B}
Let \(\nu\ge3\) and \(1\le a\le\nu-2\) be integers with \(a^2<4\nu\), let
\(q=q_{\nu,a}\) and \(n_0=n_0(\nu,a)\).  For every integer \(n\ge2\),
\[
 q\notin\calM_n\ (n<n_0),\qquad
 q\in\partial\calM_n\ (n_0\le n<\nu),\qquad
 q\in\interior(\calM_n)\ (n\ge\nu),
\]
and \(q\in\calR_n\) if and only if \(n\ge\nu+1\).  For \(n_0\le n<\nu\), the
marked point has exactly one address:
\(2q=2(a-1)+2(a-\nu-1)\sum_{k\ge1}q^{-k}\).
\end{maintheorem}

Thus a quadratic integer of norm \(\nu\) and trace \(1\le a\le\nu-2\) enters
the interior of \(\calM_n\) exactly at \(n=\nu\), one level before it becomes a
root of a polynomial of height at most \(n-1\); at \(n=\nu\) it belongs to
\(\interior(\overline{\calR_\nu})\setminus\calR_\nu\).
For trace zero the picture is different: \(i\sqrt\nu\) lies on
\(\partial\calM_\nu\) (\cref{rem:trace-zero}).

\begin{figure}[tbp]
  \centering
  \includegraphics[width=\linewidth]{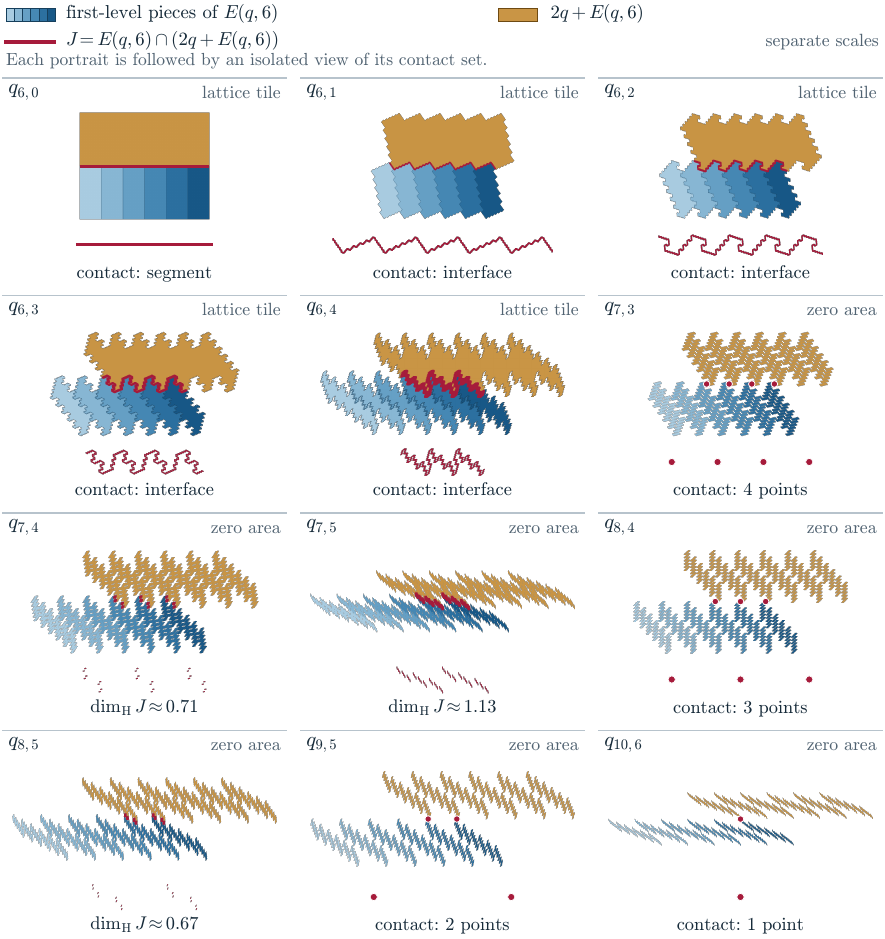}
  \caption{The contact sets \(J=E(q,6)\cap(2q+E(q,6))\) at the twelve
  quadratic integers \(q=q_{\nu,a}\in\calM_6\) with \(\nu\ge6\), ordered by
  increasing \((\nu,a)\), left to right and top to bottom. Each portrait shows
  the first-level pieces \(t+E(q,6)/q\), from \(t=-5\) (light blue) to
  \(t=5\) (dark blue), the translate \(2q+E(q,6)\) (ochre), and \(J\) (red).
  Below each portrait, \(J\) is shown alone at its own scale; all views
  preserve Euclidean aspect ratio. For \(\nu=6\), \(E(q,6)\) is a lattice tile
  and \(J\) is a tile interface, the segment \(q+[-6,6]\) when \(a=0\).
  For \(\nu\ge7\), the attractor has zero area and the parameter is on
  \(\partial\calM_6\). The contact consists of \(7-a\) points when
  \(\nu-a=4\); otherwise its Hausdorff dimension is shown
  (\cref{rem:contact}). Infinite contacts are drawn from admissible addresses
  and thickened slightly for visibility; point symbols indicate exact finite
  contacts.}
  \label{fig:contacts}
\end{figure}

\begin{figure}[tbp]
  \centering
  \includegraphics[width=\linewidth]{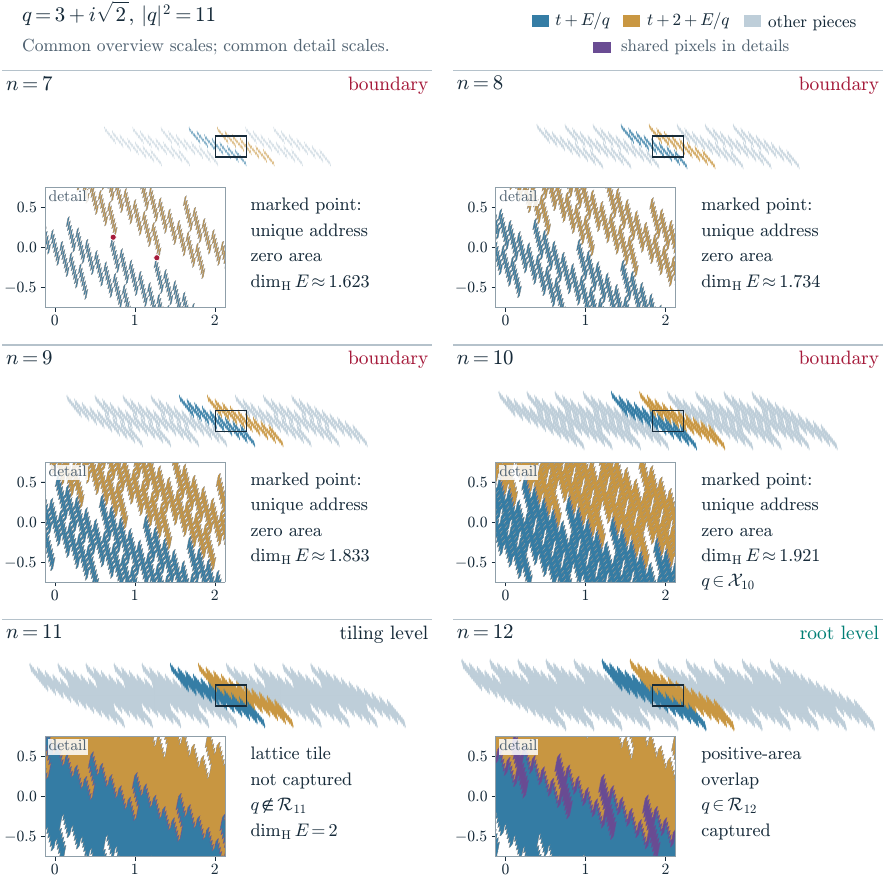}
  \caption{The digit-count transition for \(q=q_{11,6}=3+i\sqrt2\).
  The overviews share a Euclidean scale and use depth-four numerical cylinder
  covers. Blue and ochre show adjacent pieces \(t+E(q,n)/q\) and
  \(t+2+E(q,n)/q\), with \(t=0\) for odd \(n\) and \(t=-1\) for even \(n\);
  the remaining pieces are pale. Each boxed region is enlarged below in
  coordinates \(w-t\), using a common window and scale. Details use depth-eight
  admissible digit expansions with a fixed infinite tail. Purple pixels are
  occupied by both approximations; they do not certify intersection area.
  The two exact contacts at \(n=7\), \(w-t=1\pm q^{-1}\), are red.
  For \(7\le n\le10\), the parameter is on \(\partial\calM_n\), its marked
  point has a unique address and \(E(q,n)\) has zero area
  (\cref{thm:B,prop:tile}). At \(n=11\), the attractor is a lattice tile and
  \(q\) is an uncaptured interior point outside \(\calR_{11}\) (\cref{thm:C});
  at \(n=12\), it is a captured root and adjacent pieces overlap in positive
  area (\cref{prop:capture,prop:tile}). Here \(q\in\calX_n\) exactly when
  \(n\ge10\). The equal-weight measure is normalized Lebesgue measure for
  \(n=11\) and singular for every other digit count shown (\cref{thm:F}).}
  \label{fig:cascade}
\end{figure}

Since \(A_n-A_n=A_{2n-1}\), \eqref{eq:marked-intro} says that \(c\in\calM_n\)
exactly when \(E(c,n)\) meets its translate \(2c+E(c,n)\), and the addresses of
\(2c\) describe the contact set \(E(c,n)\cap(2c+E(c,n))\) (\cref{rem:contact}).
For \(n_0\le n<\nu\) the unique address of \cref{thm:B} gives
\[
 E(q,n)\cap\bigl(2q+E(q,n)\bigr)=q+A_{n+1-a}+q^{-1}E(q,n-1-\nu+a),
\]
with \(E(q,1)=\{0\}\): a set of \(n+1-a\) points if \(\nu-a=n-2\), and
otherwise a set of Hausdorff dimension \(2\log(n-1-\nu+a)/\log\nu\).
In this range \(n<\nu\), the finite-contact condition \(\nu-a=n-2\) is
equivalent to \(|q-1|=\sqrt{n-1}\).
\Cref{fig:contacts} shows the contact sets at the twelve quadratic integers
\(q_{\nu,a}\in\calM_6\) with \(\nu\ge6\), and \cref{fig:cascade} shows the
attractors \(E(q,n)\) through the phases of \cref{thm:B} for
\(q_{11,6}=3+i\sqrt2\).  \Cref{fig:orbits} shows the inverse orbits of the
marked point at \(q=2+2i\) for \(n=7,8,9\), on both sides of the norm.

\subsection{The tiling level}
Canonical capture~\cite{EspiguleJuher2026InteriorLayers} turns
\eqref{eq:marked-intro} into a finite certificate of interior membership.  On
the \emph{lens}
\[
 \calX_n=\bigl\{c\in\C\setminus\Dbar:|c-1|<\sqrt{2n},\ |c+1|<\sqrt{2n}\bigr\}
\]
every non-real parameter \(c\) carries an explicit open parallelogram
\(\calC(c)\subset\interior E(c,2n-1)\), the \emph{canonical parallelogram}
(\cref{sec:capture}). A parameter is \emph{captured} if a finite composition of
inverse branches \(z\mapsto c(z-t)\), \(t\in A_{2n-1}\), sends \(2c\) into
\(\calC(c)\); the least number of branches is the \emph{capture depth}
\(\kappa_n(c)\).  The captured parameters form an open set
\(\Thetafin(n)\subset\interior(\calM_n)\), each finite-depth part is
semialgebraic, and \(\Thetafin(n)\) is dense in
\(\calM_n\cap(\calX_n\setminus\R)\)~\cite[Theorem~D]{EspiguleJuher2026InteriorLayers}.  The parameter
\(q_{\nu,a}\) of \cref{thm:B} lies in \(\calX_n\) exactly when
\(\nu+a<2n-1\), and it is captured exactly when \(n\ge\nu+1\)
(\cref{prop:capture}).

% The float barrier outputs fig:m21 and fig:contacts before thm:C, so that
% they do not interrupt its statement.
\FloatBarrier
\begin{maintheorem}\label{thm:C}
Let \(n\ge3\) and \(1\le a\le n-2\) be integers with \(a^2<4n\), and let
\(q=q_{n,a}\).
\begin{enumerate}[label=\textup{(\roman*)},leftmargin=2.1em]
\item \(E(q,n)\) is a self-affine lattice tile: its \(n\) first-level pieces
have disjoint interiors, its translates by \(2q\Z[q]\) cover the plane with
disjoint interiors, and its area is \(2n\sqrt{4n-a^2}\).  It is homeomorphic to a
closed disk unless \((n,a)=(7,5)\); the interior of \(E(q_{7,5},7)\) is
disconnected, and the closure of each of its components is a closed disk.
\item \(q\in\calX_n\setminus\Thetafin(n)\), and there are a neighbourhood
\(U\subset\calX_n\) of \(q\) and a constant \(C\) such that
\(U\setminus\{q\}\subset\Thetafin(n)\), \(U\subset\interior(\calM_n)\), and
\[
 \Bigl|\kappa_n(c)-\frac{\log(1/|c-q|)}{\log\sqrt n}\Bigr|\le C
 \qquad(c\in U\setminus\{q\}).
\]
\item Every root \(c\) of a nonzero integer polynomial of degree \(d\ge1\) and
height at most \(n-1\) satisfies
\begin{equation}\label{eq:root-separation}
 |c-q|\ge\frac{\sqrt n-1}{(\sqrt n+1)\,n^{d/2}-\sqrt n}.
\end{equation}
Conversely, for every sufficiently large \(d\), a monic integer polynomial
of degree \(d\) and height at most \(n-1\) has a simple root \(c_d\) with
\(|c_d-q|\asymp_q n^{-d/2}\).
\end{enumerate}
\end{maintheorem}

For each \(n\ge3\), parts (i) and (ii) apply to
\(N_n=\min\{n-2,\lceil2\sqrt n\rceil-1\}\) traces, and therefore to \(4N_n\)
parameters after conjugation and negation; these are interior points of
\(\calM_n\) at which canonical capture fails, each isolated among such points.
For trace \(a=1\), Espigul\'e and Juher proved the depth law in (ii),
including the resulting diameter and area estimates for the components missed
by finite capture~\cite[Theorem~5.2 and~(5.2)]{EspiguleJuher2026InteriorLayers}.
Their degree-dependent lower bound for monic polynomials already applies at
every non-real root of \(X^2-aX+n\)~\cite[(5.4) and the end of Appendix~D]{EspiguleJuher2026InteriorLayers}.
Part~(ii) extends the depth law to the other stated traces. Part~(iii) allows
nonmonic polynomials and constructs simple monic roots of every sufficiently
large degree attaining the same exponential scale. The approximation theorem
in fact holds at every expanding non-real quadratic integer, including trace
zero and the small cases outside the capture range, with explicit asymptotic formulas (\cref{prop:all-quadratic-roots}). Below the
tiling level, \(E(q_{\nu,a},m)\) has Hausdorff dimension \(2\log m/\log\nu<2\)
(\cref{prop:tile}); at the levels \(n_0\le m<\nu\) of \cref{thm:B} it is a
connected set of zero area.  At the tiling level the unique address of
\cref{thm:B} gives way to uncountably many: if \((n,a)\ne(7,5)\), the iterates of
the marked point along its addresses are exactly the six neighbours of the
tile, and the number of length-\(k\) prefixes of addresses is the Fibonacci
number \(F_{k+2}\) when \(a\ge2\) (\cref{prop:neighbours}, \cref{fig:tile}).
The six-state subsystem in \cref{prop:neighbours}(a) is also admissible at
\((\nu,a)=(7,5)\) and remains admissible when the digit set is enlarged.
Thus the marked point has uncountably many addresses at every level
\(n\ge\nu\) under the trace hypotheses of \cref{thm:B}.
\Cref{fig:capture} compares the parameters near \(q_{8,4}\) at \(n=7\), where it is
a boundary point, and at \(n=8\), where it is an isolated uncaptured interior
point.

\subsection{The uncaptured set}
Define the \emph{uncaptured set}
\[
 \Upsilon_n=(\calM_n\cap\calX_n)\setminus\bigl(\Thetafin(n)\cup\R\bigr).
\]
It contains the non-real boundary points of \(\calM_n\) in \(\calX_n\), and by
\cref{thm:C} it contains interior points for every \(n\ge3\).  For
\(S\subset\C\) and \(z\in\C\), the \emph{lower porosity} of \(S\) at \(z\) is
\[
 \por(S,z)=\liminf_{r\downarrow0}\,\sup\bigl\{\alpha\ge0:
 \overline{B(w,\alpha r)}\subset B(z,r)\setminus S\text{ for some }w\in\C\bigr\}.
\]
A set is \emph{uniformly porous} if, for some \(\alpha>0\) and \(r_0>0\),
every disk \(B(z,r)\) with \(z\in S\) and \(r<r_0\) contains a closed disk of
radius \(\alpha r\) disjoint from \(S\); a countable union of such sets is
\emph{\(\sigma\)-uniformly porous}, hence \(\sigma\)-porous in the sense of~\cite{Zajicek2005}.  We write \(\dimH\) and \(\dimP\) for Hausdorff and packing
dimension.

\begin{maintheorem}\label{thm:D}
Let \(n\ge2\) and let \(K\subset\calX_n\setminus\R\) be compact. There are
\(\alpha_K,\delta_K>0\) such that, for every \(c\in\Upsilon_n\cap K\), every
sufficiently small disk \(B(c,r)\) contains a closed disk of radius
\(\alpha_Kr\) contained in \(\Thetafin(n)\). Consequently
\(\por(\Upsilon_n,c)\ge\alpha_K\) for \(c\in\Upsilon_n\cap K\),
\[
 \dimH(\Upsilon_n\cap K)\le\dimP(\Upsilon_n\cap K)\le2-\delta_K,
\]
and \(\Upsilon_n\) is \(\sigma\)-uniformly porous and has zero area.  If
\(n\ge20\), the same conclusions hold for \(\partial\calM_n\) and every compact
\(K\subset\C\setminus(\Dbar\cup\R)\); in particular \(\partial\calM_n\setminus\R\)
is \(\sigma\)-uniformly porous.
\end{maintheorem}

The lens-density result of~\cite[Theorem~D and Corollary~5.4]{EspiguleJuher2026InteriorLayers} already
gives relative nowhere density of the uncaptured set inside the interior.
Theorem~\ref{thm:D} quantifies the size of capture disks at every small scale.
Kewarth independently proved that \(\partial\calM_n\) has zero area for every
\(n\ge2\) and that the non-real points of \(\calR_n\setminus\Dbar\) are interior~\cite[Theorems~1.1 and~1.3]{Kewarth2026Boundary}; his interior disks near
non-real boundary parameters with \(|c|>\sqrt n\)~\cite[Lemma~6.1]{Kewarth2026Boundary} imply lower porosity with point-dependent
constants, and hence \(\sigma\)-uniform porosity of that boundary portion by
countable decomposition. \Cref{thm:D} gives holes in the capture set with
constants uniform on compact sets, also at interior parameters missed by
capture, and a dimension bound.

\subsection{Real eigenvalues}
For matrices with real eigenvalues, Liu, Luo and Xie proved the threshold of
their conjecture when both eigenvalues have modulus at least \(2\)~\cite[Theorem~1.1]{LiuLuoXie2014}, and noted that their method needs this
hypothesis. The remaining expanding matrices have an eigenvalue of modulus
between \(1\) and \(2\). For them the lattice method of \cref{thm:A} applies,
with \(\Z[\lambda]\) embedded in \(\R^2\) by its two real embeddings, and the
conjecture fails infinitely often.

\begin{maintheorem}\label{thm:E}
Let \(A\in M_2(\Z)\) be expanding with characteristic polynomial
\(X^2+bX+\nu\) and real eigenvalues, one of which has modulus less than \(2\),
and let \(v\in\R^2\) be such that \(v\) and \(Av\) are linearly independent.
For every integer \(m\ge1\), the set \(T(A,\{0,1,\ldots,m\}v)\) is connected if and only if
\[
 m\ge\begin{cases}
 \max\{|\nu|-|b|-1,\,|b|+1\} &\text{if }\nu<0,\\
 |b|-2 &\text{if }\nu>0\text{ and }2\nu\le3|b|-4,\\
 |b|-1 &\text{if }\nu>0\text{ and }2\nu\ge3|b|-3.
 \end{cases}
\]
\end{maintheorem}

The hypothesis on the eigenvalues means that \(|b|+2\le|\nu|\le2|b|+3\) if
\(\nu<0\), and that \(5\le|b|\le\nu\le2|b|-5\) if \(\nu>0\) (\cref{sec:real}).

\begin{maincorollary}\label{cor:LLX-real}
Let \(A\in M_2(\Z)\) be expanding with characteristic polynomial
\(X^2+bX+\nu\), and let \(v\in\R^2\) be such that \(v\) and \(Av\) are linearly
independent. For every integer \(m\ge1\), the set \(T(A,\{0,1,\ldots,m\}v)\) is connected if and only if
\(m\ge m_0(b,\nu)\), where
\[
 m_0(b,\nu)=\begin{cases}
 \max\{|\nu|-|b|-1,\,|b|+1\} &\text{if }\nu<0,\\
 \nu-1 &\text{if }\nu>0\text{ and }|b|\le1,\\
 2 &\text{if }\nu=|b|=4,\\
 |b|-2 &\text{if }|b|\ge5\text{ and }|b|\le\nu\le(3|b|-4)/2,\\
 \max\{\nu-|b|+1,\,|b|-1\} &\text{otherwise}.
 \end{cases}
\]
Liu, Luo and Xie conjectured this with \(m_0=|b|-1\) in the fourth case~\cite[Conjecture~3.3]{LiuLuoXie2014}, so their conjecture holds exactly for the
matrices outside that case.
\end{maincorollary}

The first exception, in the order of \(|b|\), is \(X^2-5X+5\): for
\(A=\bigl(\begin{smallmatrix}2&1\\1&3\end{smallmatrix}\bigr)\) the set
\(T(A,\{0,1,2,3\}e_1)\) is connected, although the conjecture predicts that
four digits do not suffice. The identity
\[
 e_1=3A^{-1}e_1+3A^{-2}e_1-2\sum_{k\ge3}A^{-k}e_1
\]
provides a direct certificate: the signed digits belong to \(\{-3,\ldots,3\}\),
so adjacent first-level pieces meet. Multiplication by \(A^2(A-I)\) reduces
the identity to \((A+I)(A^2-5A+5I)=0\) on applying it to \(e_1\).

\subsection{Self-similar measures}\label{sec:intro-measures}
For \(|c|>1\) and \(n\ge2\) let \(\mu_{c,n}\) be the law of
\(\sum_{k\ge0}t_kc^{-k}\), where the \(t_k\) are independent and uniformly
distributed on \(A_n\).  It is the self-similar probability measure on
\(E(c,n)\) that gives equal weight to the \(n\) maps; for \(n=2\) it is the
complex Bernoulli convolution with parameter \(1/c\)~\cite{SolomyakXu2003}.  
We use \(\dimH\mu=\inf\{\dimH B:B\text{ is Borel and }\mu(B)=1\}\)
for the Hausdorff dimension of a probability measure, and write
\(\mathcal L^d\) for \(d\)-dimensional Lebesgue measure.
For Bernoulli convolutions, the classical results of
Erd\H{o}s~\cite{Erdos1939} and Garsia~\cite{Garsia1962} show how algebraic
properties of the contraction can force singularity or bounded density;
see~\cite{Varju2018Survey} for the wider context. For integral self-affine
systems, absolute continuity can be characterized through Fourier zeros,
Haar projection and transition matrices~\cite[\S7]{FengLoShen2020}.
Streck relates maximal Garsia entropy to absolute continuity and power
Fourier decay on the contraction space~\cite[Corollary~1.8]{Streck2026}.
Here these general criteria reduce to a single divisibility condition for
consecutive equal-weight digits.

Let \(q\) be an expanding non-real quadratic integer, so its norm
\(\nu=q\overline q\) satisfies \(\nu\ge2\) and
\(|q|=|\overline q|=\sqrt\nu>1\). Its Mahler measure is \(\nu\).
A \emph{complex Pisot number} is a non-real algebraic integer of modulus
greater than one whose conjugates other than itself and its complex conjugate
have modulus less than one. Thus every such \(q\) is a complex Pisot number.
Let
\(S_K=\sum_{k=0}^{K-1}d_kq^k\), with \(d_k\) independent and uniform in
\(\{0,1,\ldots,n-1\}\), and let \(h_n(q)=\lim_{K\to\infty}H(S_K)/K\) be the
entropy of this random walk, where \(H\) is Shannon entropy with natural logarithms; the limit exists
by subadditivity (\cref{sec:measures}).

\begin{maintheorem}\label{thm:F}
Let \(q\) be a non-real quadratic integer with minimal polynomial
\(X^2-aX+\nu\), where \(\nu\ge2\), and let \(n\ge2\) be an integer.
\begin{enumerate}[label=\textup{(\roman*)},leftmargin=2.1em]
\item If \(n\le\nu\), the maps \(z\mapsto t+z/q\), \(t\in A_n\), satisfy the
open set condition, \(E(q,n)\) has Hausdorff dimension \(s=2\log n/\log\nu\)
and positive finite \(s\)-dimensional Hausdorff measure, and \(\mu_{q,n}\) is
the normalized restriction of this measure to \(E(q,n)\).  Thus it is singular
when \(n<\nu\), while \(\mu_{q,\nu}\) is normalized Lebesgue measure on
the tile \(E(q,\nu)\).
\item If \(n=m\nu\) for some integer \(m\ge1\), then \(\mu_{q,n}\) has a density \(f_{q,n}\) satisfying
\[
 \|f_{q,n}\|_\infty\le
 \frac{1}{m^2\area E(q,\nu)}
 =\frac{1}{2m^2\nu\sqrt{4\nu-a^2}}.
\]
If \(\nu^2\mid n\), this density has a continuous representative.
\item If \(\nu\nmid n\), then \(\mu_{q,n}\) is singular and its Fourier transform
does not tend to zero at infinity.
\item \(h_n(q)\le\min\{\log n,\log\nu\}\), with equality exactly when \(n\le\nu\) or
\(\nu\mid n\).
\item The following are equivalent:
\[
 \nu\mid n
 \quad\Longleftrightarrow\quad
 \mu_{q,n}\ll\mathcal L^2
 \quad\Longleftrightarrow\quad
 \dimH\mu_{q,n}=2
 \quad\Longleftrightarrow\quad
 h_n(q)=\log\nu.
\]
They are also equivalent to bounded density, to
\(\widehat{\mu_{q,n}}(\xi)\to0\) as \(|\xi|\to\infty\), and to
\(|\widehat{\mu_{q,n}}(\xi)|\ll(1+|\xi|)^{-\delta}\) for some \(\delta>0\).
For every \(K\ge1\),
\[
 \dimH\mu_{q,n}\le\frac{2h_n(q)}{\log\nu}
 \le\frac{2H(S_K)}{K\log\nu}.
\]
\end{enumerate}
\end{maintheorem}

\begin{figure}[p]
  \centering
  \includegraphics[width=\linewidth]{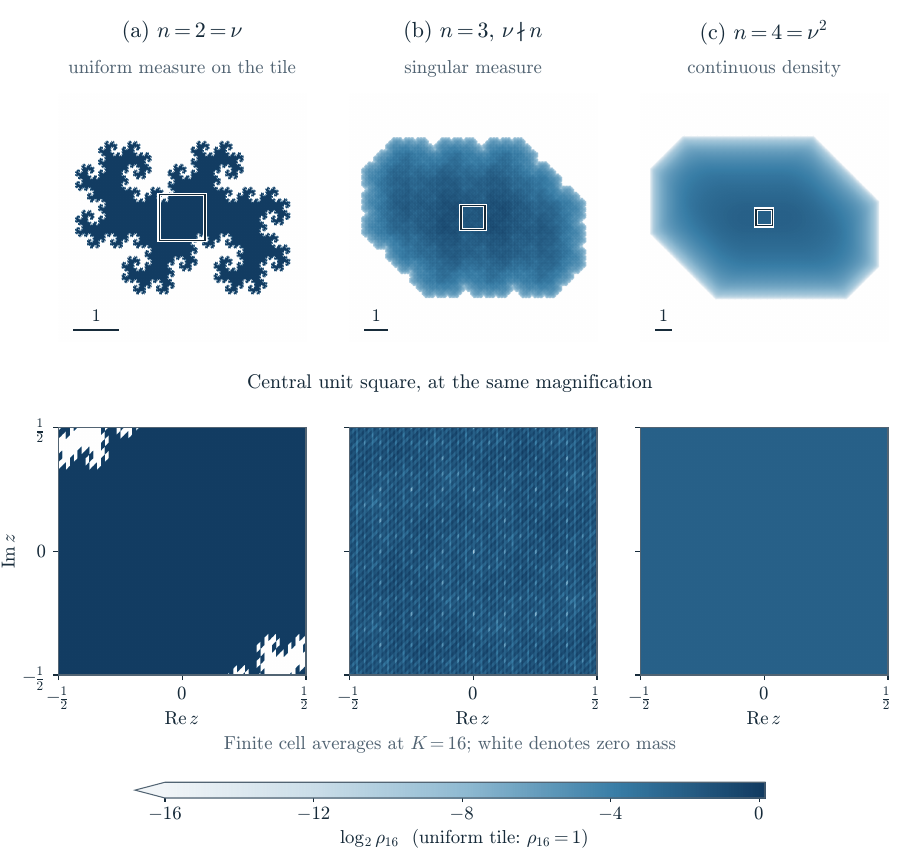}
  \caption{The twin-dragon base \(q=1+i\), \(\nu=2\), with two, three and four
  equally spaced digits. The limiting measures are normalized area measure,
  singular measure with support containing an open set, and a measure with
  continuous density, respectively (\cref{thm:F}). The upper row shows
  depth-\(16\) cell averages at separate spatial scales, indicated by unit bars.
  The lower row enlarges the same central square
  \([-1/2,1/2]+i[-1/2,1/2]\), outlined above, at a common scale.
  Each exact prefix mass \(P_K\) is spread over its centred fundamental cell of
  \(2q^{1-K}\Z[q]\), of area \(8/2^K\). All panels use the same logarithmic colour
  scale for \(\rho_K=2^KP_K\); white is zero mass, and positive pixel averages
  below \(2^{-16}\) have the palest shade. These finite-resolution histograms
  are not densities of the limiting measures.}
  \label{fig:measures}
\end{figure}

The geometry and the measure have different arithmetic thresholds
(\cref{tab:regimes}). At every level \(n>\nu\), the support contains a
translate of the tile \(E(q,\nu)\). Whenever \(\nu\nmid n\), however, the
measure carried by that support is singular and has dimension below two.
The two-, three- and four-digit systems in base \(1+i\) illustrate this
distinction (\cref{fig:measures}).

% tab:regimes follows the paragraph that cites it; if it does not fit there,
% it moves to a later page, not to the top of this one.
\suppressfloats[t]
\begin{table}[htbp]
\centering
\caption{Geometry, parameter position and measure for
\(q=q_{\nu,a}\), \(1\le a\le\nu-2\), \(a^2<4\nu\), and \(n\ge2\).
Here \(n_0=n_0(\nu,a)\), and a root means a point of \(\calR_n\).
The connected range \(n<\nu\) is empty when \(a\le2\).
See \cref{thm:A,thm:B,thm:C,thm:F}.}
\label{tab:regimes}
\medskip
\small
\renewcommand{\arraystretch}{1.2}
\begin{tabular}{@{}>{\raggedright\arraybackslash}p{22mm}
 *{2}{>{\raggedright\arraybackslash}p{24mm}}
 >{\raggedright\arraybackslash}p{27mm}
 >{\raggedright\arraybackslash}p{34mm}@{}}
\toprule
 & \(n<n_0\) & \(n_0\le n<\nu\) & \(n=\nu\) & \(n>\nu\)\\
\midrule
Attractor & disconnected & connected; zero area & lattice tile & interior;
adjacent pieces overlap in positive area\\
Parameter \(q\) & outside \(\calM_n\) & on \(\partial\calM_n\) & interior;
not a root, not captured & interior; a root, captured\\
Marked-point addresses & none & unique & uncountably many & uncountably many\\
Equal-weight measure & singular & singular & normalized area measure &
bounded density if \(\nu\mid n\); dimension below two otherwise\\
\bottomrule
\end{tabular}
\end{table}

Rapaport characterized the self-similar systems in \(\R^d\) for which
some positive weights give a measure whose Fourier transform does not tend to
zero~\cite{Rapaport2022Rajchman}.  In coordinates adapted to \(\Z[q]\), the
measure \(\mu_{q,n}\) is an integral self-affine measure.  For such measures
singularity is equivalent to the failure of the Rajchman property; this is
known, and a proof is given by Feng and Yi~\cite[Proposition~7.2]{FengYi2026},
who also show that the weights giving absolutely continuous measures can be
found algorithmically~\cite[Remark~8.2]{FengYi2026}.  See also~\cite{LauNgaiRao2001} for a
spectral criterion under a weak separation condition.  Lai, Lau and Rao proved the cardinality obstruction for
integer dilations on the line~\cite[Proposition~6.1]{LaiLauRao2013}. The integral-matrix
obstruction also follows from the matrix criterion of Feng, Lo and Shen~\cite[\S7]{FengLoShen2020}. Below we give a direct proof using a fundamental
parallelepiped and combine it with the consecutive-digit convolution identity
to obtain the exact criterion for this family.

The arithmetic criterion also holds for expanding integral matrices with a
cyclic digit direction. Here no assumption on the reality or multiplicity
of the eigenvalues is needed.

\begin{maincorollary}\label{cor:measures-matrix}
Let \(A\in M_d(\Z)\) be expanding and let \(v\in\R^d\) be cyclic:
the vectors \(v,Av,\ldots,A^{d-1}v\) form a basis of \(\R^d\).
Put \(\Delta=|\det A|\). For an integer \(n\ge2\), let
\(\eta_{A,v,n}\) be the law of
\[
 \sum_{k\ge1}A^{-k}d_kv,
 \qquad d_k\text{ independent and uniform on }\{0,\ldots,n-1\}.
\]
Then \(\eta_{A,v,n}\) is absolutely continuous if and only if
\(\Delta\mid n\). In that case its density is bounded; otherwise it is
singular and its Fourier transform does not tend to zero at infinity.
For \(n=\Delta\), it is normalized Lebesgue measure on
\(T=T(A,\{0,\ldots,\Delta-1\}v)\). More generally, if \(n=m\Delta\)
with \(m\ge1\) an integer, its density satisfies
\[
 \left\|\frac{d\eta_{A,v,n}}{d\mathcal L^d}\right\|_\infty
 \le \frac{1}{m^d\mathcal L^d(T)}.
\]
If \(\Delta^2\mid n\), the density has a continuous representative.
\end{maincorollary}

In particular, the matrix measure criterion applies to all planar matrices
in \cref{cor:LLX-real}. Applied to companion matrices, it also gives the
maximal-entropy criterion in every algebraic degree when all conjugates
are expanding (\cref{cor:expanding-algebraic-entropy}).

\subsection{Methods}\label{sec:methods}
The inverse orbit of the normalized marked point lies in \(\Z[q]\).
Integer-valued coordinates turn the enclosure of the difference attractor
into restrictions on two integer sequences. Below the norm these
restrictions force a unique eventually constant address and give the
connectedness threshold without a lens assumption. For real eigenvalues,
the two real embeddings give the corresponding enclosure; explicit
addresses and a short forcing argument determine the threshold in the
remaining cases.

At the tiling level, the marked orbit contains a four-cycle. When the base is
perturbed, the displacement after \(r\) turns is proportional to
\((c^{4r}-1)(c^2-ac+\nu)\). The canonical number system in base \(-q\)
supplies finitely many digit words that complete capture, while a lattice gap gives the matching lower bound
on its depth. For root approximation, the nonzero algebraic norm gives a
separation estimate, and truncations of explicit addresses attain its
exponential scale. Rouch\'e's theorem gives a simple root in each
sufficiently large degree.

Boundary membership is obtained by transferring a boundary state of a
unique eventually periodic address to the parameter plane. The transfer
produces exterior disks at every sufficiently small scale. In the other
direction, holomorphic address functions produce disks of captured
parameters. Jensen's formula bounds their orders of vanishing uniformly
on compact sets, which yields the porosity and dimension estimates.

For the measure classification, the first \(\nu\) digits form a complete
residue system modulo \(q\). Splitting a larger consecutive alphabet into
blocks gives convolution with normalized area measure on a tile whenever
\(\nu\mid n\). Conversely, Haar measure on the lattice torus assigns mass
\(\nu^{-k}\) to a level-\(k\) fundamental cell. Counting the digit prefixes
that reach this cell expresses \((n/\nu)^k\) as an integer combination of
a fixed finite set of tail probabilities. The rational numbers in their
additive group have bounded denominators, forcing \(\nu\mid n\).
Streck's entropy theorem supplies the maximal-entropy and Fourier-decay
equivalences; a finite-block covering argument gives the dimension bound.

\Cref{sec:prelim} fixes the normalized coordinates and recalls the capture
results used here. The connectedness thresholds are proved in
\cref{sec:proof-A}. The tiling level and the levels below it are treated in
\cref{sec:tiling,sec:boundary}, followed by porosity in
\cref{sec:porosity} and the measure classification in \cref{sec:measures}.
\Cref{sec:questions} records the remaining questions.
The only computational checks used in the proofs are the finite rational
inequalities in \cref{lem:theta-tiling,lem:theta-check}; the supplied program
verifies them in exact rational arithmetic. The supplementary material also
provides independent checks of the threshold formulas, transition graphs
and Fourier certificates, together with the seven figures and their
generation programs.

\section*{AI Declaration}
OpenAI ChatGPT and Anthropic Claude were used during the development
and preparation of this work. They assisted with proof exploration
and review, literature searches, exact verification and figure code,
\LaTeX{} editing, and exposition. The author checked the mathematical arguments, references and
computations and assumes responsibility for the final manuscript.

% ---------------------------------------------------------------------------
\section{Preliminaries}\label{sec:prelim}

\subsection{The marked point in normalized coordinates}\label{sec:normalized}
Fix \(n\ge2\) and \(c\) with \(|c|>1\).  Dividing \(E(c,2n-1)\) by \(2c\), and
using \(A_{2n-1}=2D_n\), we obtain the \emph{normalized difference attractor}
\[
 \Delta_c=\frac{E(c,2n-1)}{2c}=\Bigl\{\sum_{j\ge1}\varepsilon_jc^{-j}:
 \varepsilon_j\in D_n\Bigr\},
\]
which depends on \(n\); we suppress \(n\) when it is fixed.  By
\eqref{eq:marked-intro}, \(c\in\calM_n\) if and only if \(1\in\Delta_c\).  The
inverse branches become
\[
 T_\varepsilon(w)=T_{\varepsilon,c}(w)=cw-\varepsilon\qquad(\varepsilon\in D_n),
\]
and for a word \(u=(\varepsilon_1,\ldots,\varepsilon_k)\) we write
\(T_u=T_{\varepsilon_k}\circ\cdots\circ T_{\varepsilon_1}\), so that
\begin{equation}\label{eq:word}
 T_u(1)=c^k-\varepsilon_1c^{k-1}-\cdots-\varepsilon_{k-1}c-\varepsilon_k .
\end{equation}
An \emph{address} of \(w\in\Delta_c\) is a sequence
\((\varepsilon_j)_{j\ge1}\) in \(D_n\) with \(w=\sum_j\varepsilon_jc^{-j}\); the
addresses of \(1\) correspond to the addresses of \(2c\) in \(E(c,2n-1)\) via
\(t_k=2\varepsilon_{k+1}\).  If \(w_0=w\) and
\(w_k=T_{\varepsilon_k}(w_{k-1})\), then
\[
 w=\sum_{j=1}^k\varepsilon_jc^{-j}+c^{-k}w_k .
\]
Hence \(w\in\Delta_c\) if and only if some sequence of branches gives a bounded
orbit \((w_k)\); the digits of such an orbit form an address of \(w\), and all
\(w_k\) lie in \(\Delta_c\).  In particular \(w\notin\Delta_c\) whenever
\(T_\varepsilon(w)\notin\Delta_c\) for every \(\varepsilon\in D_n\).  By
\eqref{eq:word}, \(c\in\calR_n\) if and only if \(T_u(1)=0\) for some word \(u\).
Since \(D_n\subset D_{n+1}\), we have \(\calM_n\subset\calM_{n+1}\) and
\(\calR_n\subset\calR_{n+1}\).  Since \(A_n=-A_n\) and the digits are real,
\(\calM_n\) and \(\calR_n\) are invariant under \(c\mapsto\overline c\) and
\(c\mapsto-c\).  For \(|c|,|c'|\ge r>1\),
\begin{equation}\label{eq:hausdorff}
 \Delta_c\subset\overline{B}\Bigl(0,\frac{n-1}{|c|-1}\Bigr),\qquad
 d_{\mathrm H}(\Delta_c,\Delta_{c'})\le\frac{(n-1)\,|c-c'|}{(r-1)^2},
\end{equation}
where \(d_{\mathrm H}\) is the Hausdorff distance; the second estimate follows
from \(|c^{-j}-c'^{-j}|\le jr^{-j-1}|c-c'|\).

\subsection{Coordinates and the enclosure}\label{sec:enclosure}
Let \(c=x+iy\) with \(y\ne0\).  The real-linear functionals
\[
 \ell_1(w)=\frac{\Imag(cw)}{y},\qquad \ell_2(w)=\frac{\Imag(c^2w)}{y}
\]
are coordinates on \(\C\), with \(\ell_1(1)=1\) and \(\ell_2(1)=2x\).  From
\(c^2=2xc-|c|^2\) we obtain, for every \(\xi\in\C\) and \(\varepsilon\in\R\),
\begin{equation}\label{eq:step}
 \begin{gathered}
 \ell_1(c\xi)=\ell_2(\xi),\qquad
 \ell_2(c\xi)=2x\,\ell_2(\xi)-|c|^2\ell_1(\xi),\\
 \ell_1(T_\varepsilon w)=\ell_2(w)-\varepsilon,\qquad
 \ell_2(T_\varepsilon w)=2x\,\ell_1(T_\varepsilon w)-|c|^2\ell_1(w).
 \end{gathered}
\end{equation}
For \(w=\sum_j\varepsilon_jc^{-j}\in\Delta_c\) we have
\(\ell_1(w)=\sum_{k\ge1}\varepsilon_{k+1}\Imag(c^{-k})/y\) and
\(\ell_2(w)=\varepsilon_1+\sum_{k\ge1}\varepsilon_{k+2}\Imag(c^{-k})/y\).
Hence \(\Delta_c\) lies in the closed parallelogram
\begin{gather*}
 \calE_c=\bigl\{w:|\ell_1(w)|\le\vartheta_n(c),\ |\ell_2(w)|\le
 n-1+\vartheta_n(c)\bigr\},\\
 \vartheta_n(c)=\frac{n-1}{|y|}\sum_{k\ge1}\bigl|\Imag(c^{-k})\bigr|,
\end{gather*}
the \emph{enclosure} (the normalized form of the canonical enclosure of~\cite[Definition~6.1]{EspiguleJuher2026InteriorLayers}).  Writing
\(c=|c|e^{i\phi}\) and using \(|\sin k\phi|\le k|\sin\phi|\), we get
\begin{equation}\label{eq:theta-bound}
 \vartheta_n(c)\le\frac{n-1}{(|c|-1)^2}.
\end{equation}
If \(c\in\calM_n\setminus\R\), then \(1\in\Delta_c\subset\calE_c\) and
\(\ell_1(1)=1\) give \(\vartheta_n(c)\ge1\), so \(|c|\le1+\sqrt{n-1}\).

\subsection{The lens and canonical capture}\label{sec:capture}
For \(|c|>1\), \(c\in\calX_n\) if and only if \(|c|^2+2|\Real c|<2n-1\).  For
\(c\in\calX_n\setminus\R\), the canonical parallelogram of~\cite[Definition~3.3]{EspiguleJuher2026InteriorLayers} is
\(\calC(c)=2c\,Q(c)\), where, in the coordinates of \cref{sec:enclosure},
\begin{equation}\label{eq:trap}
 Q(c)=\Bigl\{w:\ |\ell_2(w)|<n-\tfrac12,\ \
 |\ell_1(w)|<\frac{n-\frac12-|\Real c|}{|c|^2}\Bigr\}.
\end{equation}
A word \(u\) \emph{captures} \(c\in\calX_n\setminus\R\) if \(T_u(1)\in Q(c)\).
Let \(\kappa_n(c)\) be the least length of a capturing word
(\(\kappa_n(c)=\infty\) if there is none), \(\Theta_k(n)=\{c:\kappa_n(c)\le k\}\),
and \(\Thetafin(n)=\bigcup_k\Theta_k(n)\).
\\

\begin{proposition}\label{prop:imported}
Let \(n\ge2\).
\begin{enumerate}[label=\textup{(\alph*)},leftmargin=2.1em]
\item Let \(c\in\calX_n\setminus\R\) and \(w\in Q(c)\).  If \(\varepsilon\) is an
integer nearest to \(\ell_2(w)\), then \(\varepsilon\in D_n\) and
\(T_\varepsilon(w)\in Q(c)\).  Hence \(Q(c)\subset\interior\Delta_c\).
\item \(\Theta_k(n)\) and \(\Thetafin(n)\) are open, and
\(\Thetafin(n)\subset\interior(\calM_n)\cap(\calX_n\setminus\R)\).  Moreover
\(\calR_n\cap(\calX_n\setminus\R)\subset\Thetafin(n)\).
\item If \(n\ge20\), then \(\calM_n\setminus\R\subset\calX_n\).
\end{enumerate}
\end{proposition}

\begin{proof}
(a) Let \(x=\Real c\) and \(V=(n-\frac12-|x|)/|c|^2\); the lens condition
\(|c|^2+2|x|<2n-1\) says exactly that \(V>\frac12\).  Since
\(|\ell_2(w)|<n-\frac12\), we have \(\varepsilon\in D_n\), and
\(w'=T_\varepsilon(w)\) satisfies \(|\ell_1(w')|=|\ell_2(w)-\varepsilon|\le\frac12<V\) and,
by \eqref{eq:step}, \(|\ell_2(w')|\le2|x|\,|\ell_1(w')|+|c|^2|\ell_1(w)|<|x|+|c|^2V
=n-\frac12\).  So \(w'\in Q(c)\).  Iterating, every point of \(Q(c)\) has a
bounded orbit, so \(Q(c)\subset\Delta_c\); and \(Q(c)\) is open.

(b) For each word \(u\), the condition \(T_{u,c}(1)\in Q(c)\) is open in \(c\), so
\(\Theta_k(n)\) is open.  If \(T_u(1)\in Q(c)\), then \(T_u(1)\in\Delta_c\) by (a),
and prefixing \(u\) to an address of \(T_u(1)\) gives an address of \(1\); so
\(\Thetafin(n)\subset\calM_n\), and since \(\Thetafin(n)\) is open, it lies in
\(\interior(\calM_n)\).  If \(c\in\calX_n\setminus\R\) is a root, then
\(T_u(1)=0\in Q(c)\) for some word \(u\).

(c) Let \(c\in\calM_n\setminus\R\).  By \cref{sec:enclosure},
\(|c|\le1+\sqrt{n-1}\), so
\(|c|^2+2|\Real c|<(|c|+1)^2-1\le n+2+4\sqrt{n-1}\).  For \(n\ge21\) this is at
most \(2n-1\), because \((n-3)^2-16(n-1)=n^2-22n+25>0\); so \(c\in\calX_n\).  The
case \(n=20\) is~\cite[Theorem~5.3]{EspiguleJuher2026InteriorLayers}.
\end{proof}

Parts (a) and (b) are the normalized forms of~\cite[Corollary~3.4 and Proposition~4.1]{EspiguleJuher2026InteriorLayers}.
Conversely, \(\calX_n\setminus\R\) is exactly the set of non-real parameters at
which some bounded open parallelogram with sides parallel to \(1\) and
\(\overline c\) is self-covering~\cite[Theorem~A]{EspiguleJuher2026InteriorLayers}.  In~\cite[Theorem~5.3]{EspiguleJuher2026InteriorLayers} the threshold \(20\) in~(c)
is shown to be sharp.

\subsection{Address functions}
Let \(|q|>1\) and let \(\mathbf b=(b_j)_{j\ge1}\) be an address of \(1\) at
\(q\).  For \(|c|>1\) put \(\pi_c(\mathbf b)=\sum_jb_jc^{-j}\),
\[
 F(c)=\pi_c(\mathbf b)-1,\qquad s_j(c)=\pi_c(\sigma^j\mathbf b)
 =\sum_{i\ge1}b_{j+i}c^{-i},
\]
where \(\sigma\) is the shift.  Then \(F\) is holomorphic, \(F(q)=0\), and
\(F(c)\to-1\) as \(c\to\infty\); so \(F\) has a zero of some finite order
\(p\ge1\) at \(q\), and \(F(c)=A(c-q)^p(1+O(c-q))\) with \(A\ne0\).

\begin{lemma}[Address identity]\label{lem:address}
For every \(j\ge0\) and \(|c|>1\),
\begin{equation}\label{eq:address}
 T_{b_1\cdots b_j,c}(1)=s_j(c)-c^jF(c).
\end{equation}
For \(B>0\), put \(r_k=(B/(|A||q|^k))^{1/p}\) and
\(e^{i\theta_k}=Aq^k/|Aq^k|\).  Uniformly for \(|\xi|\le1\) and \(0\le j\le k\),
\[
 T_{b_1\cdots b_j,\,q+r_k\xi}(1)=s_j(q)-Be^{i\theta_k}q^{j-k}\xi^p+O(kr_k).
\]
\end{lemma}

\begin{proof}
By \eqref{eq:word}, \(T_{b_1\cdots b_j,c}(w)=c^jw-\sum_{i\le j}b_ic^{j-i}\).
Substituting \(w=1=\pi_c(\mathbf b)-F(c)\) gives \eqref{eq:address}.  On a disk
about \(q\) on which \(|c|\ge r>1\), the functions \(s_j\) are bounded by
\((n-1)/(r-1)\) and are Lipschitz with constant \((n-1)/(r-1)^2\), uniformly in
\(j\).

Since \(A q^jr_k^p=Be^{i\theta_k}q^{j-k}\) and
\((1+r_k\xi/q)^j=1+O(kr_k)\), we get
\((q+r_k\xi)^jF(q+r_k\xi)=Be^{i\theta_k}q^{j-k}\xi^p(1+O(kr_k))\).  Together with
\(s_j(q+r_k\xi)=s_j(q)+O(r_k)\), \eqref{eq:address} gives the claim.
\end{proof}

% ---------------------------------------------------------------------------
\section{The connectedness threshold}\label{sec:proof-A}

\subsection{Integer coordinates}
Throughout this section \(q=q_{\nu,a}\) with \(\nu\ge2\) and \(0\le a<2\sqrt\nu\),
so \(q^2=aq-\nu\), \(|q|^2=\nu\) and \(2\Real q=a\).  Let
\(p_0=0\), \(p_1=1\) and \(p_{k+1}=ap_k-\nu p_{k-1}\); then
\(q^k\in p_kq+\Z\), so \(\Imag q^k=p_k\Imag q\), and
\(|p_k|\le k\nu^{(k-1)/2}\).  Since \(\Imag(q^{-k})=-\nu^{-k}\Imag(q^k)\),
\begin{equation}\label{eq:theta-series}
 \vartheta_n(q)=(n-1)\sum_{k\ge1}|p_k|\,\nu^{-k}.
\end{equation}

\begin{lemma}\label{lem:lattice}
For \(w=\alpha+\beta q\) with \(\alpha,\beta\in\Z\),
\[
 \ell_1(w)=\alpha+a\beta,\qquad \ell_2(w)=a\,\ell_1(w)-\nu\beta .
\]
Thus \(w\mapsto(\ell_1(w),\ell_2(w))\) maps \(\Z[q]\) bijectively onto
\(\{(v,s)\in\Z^2:s\equiv av\pmod\nu\}\).  In particular, a nonzero \(w\in\Z[q]\)
with \(\ell_1(w)=0\) satisfies \(|\ell_2(w)|\ge\nu\).
\end{lemma}

\begin{proof}
Use \(\Imag(q^2)=a\Imag q\) and \(\Imag(q^3)=(a^2-\nu)\Imag q\).
\end{proof}

\begin{lemma}\label{lem:nonvanishing}
If \(\nu\ge n\), no nonzero integer polynomial of height at most \(n-1\)
vanishes at \(q\).  In particular \(q\notin\calR_n\), and every iterate
\(T_u(1)\) is a nonzero element of \(\Z[q]\).
\end{lemma}

\begin{proof}
Let \(G\ne0\) have coefficients in \(D_n\) and \(G(q)=0\), and write
\(G=X^mG_1\) with \(G_1(0)\ne0\).  The monic irreducible polynomial
\(X^2-aX+\nu\) divides \(G_1\) in \(\Z[X]\), so \(\nu\) divides \(G_1(0)\), a
nonzero coefficient of \(G\) of absolute value at most \(n-1<\nu\).  The last
assertion follows from \eqref{eq:word}.
\end{proof}

\subsection{Two explicit addresses}

\begin{lemma}\label{lem:witness}
\begin{enumerate}[label=\textup{(\alph*)},leftmargin=2.1em]
\item The digits \((a,1-\nu,-a,\nu-1)\) give the four-cycle
\(1\mapsto q-a\mapsto-1\mapsto a-q\mapsto1\).
\item The digit \(a-1\) sends \(1\) to \(s=q-a+1\), and the digit
\(a-\nu-1\) fixes \(s\).
\end{enumerate}
Consequently \(q\in\calM_n\) whenever \(n\ge n_0(\nu,a)\).
\end{lemma}

\begin{proof}
Using \(q^2-aq+\nu=0\): \(T_a(1)=q-a\), \(T_{1-\nu}(q-a)=q^2-aq+\nu-1=-1\),
\(T_{-a}(-1)=a-q\) and \(T_{\nu-1}(a-q)=aq-q^2-\nu+1=1\); and
\(T_{a-\nu-1}(s)=q^2-aq+q-a+\nu+1=s\).  The digits in (a) lie in \(D_n\) if and
only if \(n\ge\max\{a+1,\nu\}\), and those in (b) if and only if
\(n\ge\max\{a,\nu-a+2\}\).  Since \(a\le\nu\), with equality only for
\((\nu,a)\in\{(2,2),(3,3)\}\), where \(n_0(\nu,a)=a\), one of the two conditions
holds whenever \(n\ge n_0(\nu,a)\); the orbit of \(1\) is then bounded, so
\(1\in\Delta_q\).
\end{proof}

\begin{figure}[tbp]
  \centering
  \includegraphics[width=\linewidth]{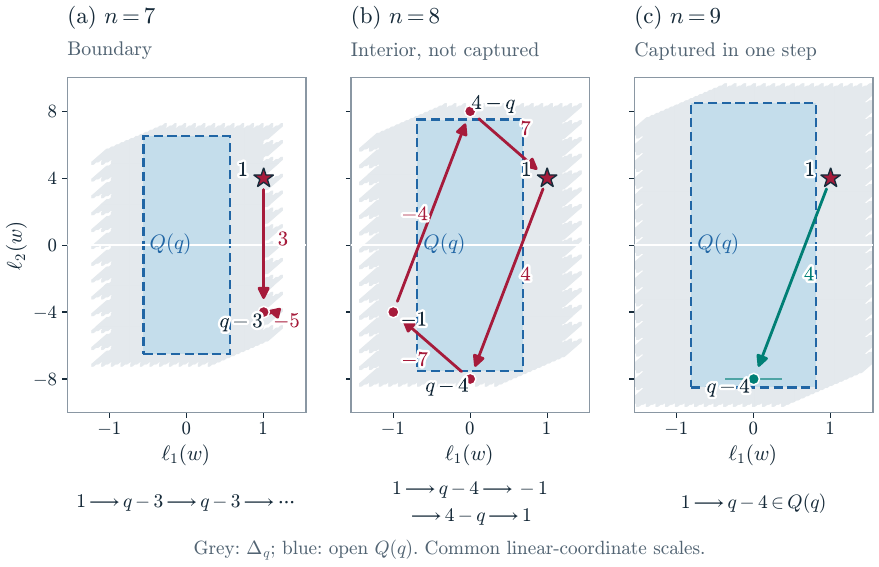}
  \caption{Inverse orbits of the marked point \(1\) at \(q=q_{8,4}=2+2i\)
  for \(n=7,8,9\), in the linear coordinates \((\ell_1,\ell_2)\) of
  \cref{sec:prelim}. All panels use the same coordinate scales. The normalized
  difference attractor \(\Delta_q\) is shown in pale grey by numerical
  depth-three cylinder covers; the open canonical parallelogram \(Q(q)\)
  becomes the blue rectangle with dashed boundary. Stars mark \(1\);
  arrows carry the digits \(\varepsilon\) of \(T_\varepsilon\).
  Orbit states and membership in \(Q(q)\) are computed exactly.
  (a) The unique address \((3,(-5)^\infty)\) of \cref{prop:below} ends at
  the fixed point \(q-3\). (b) At \(n=\nu\) the four-cycle of
  \cref{lem:witness}(a) stays outside \(Q(q)\) (\cref{prop:capture}).
  (c) The first iterate \(q-4\) lies in \(Q(q)\). Its coordinates are
  \((0,-8)\); the lower edge of the rectangle moves from \(-7.5\) at
  \(n=8\) to \(-8.5\) at \(n=9\).}
  \label{fig:orbits}
\end{figure}

\Cref{fig:orbits} shows these two inverse orbits for \(q=2+2i\), together with the
capture that sets in one level above the norm.

\subsection{Below the norm}
\begin{proposition}\label{prop:below}
Let \(2\le n\le\nu-1\).  Then \(q\in\calM_n\) if and only if \(a\le n\) and
\(\nu-a\le n-2\).  In that case \((a-1,(a-\nu-1)^\infty)\) is the only address
of \(1\).
\end{proposition}

\begin{proof}
We first show \(\vartheta:=\vartheta_n(q)<2\).  By \eqref{eq:theta-bound},
\(\vartheta\le(n-1)/(\sqrt\nu-1)^2\).  If \(n\ne3\), this is at most
\((n-1)/(\sqrt{n+1}-1)^2\), which is less than \(2\) because
\(4\sqrt{n+1}<n+5\), that is, \((n-3)^2>0\); if \(n=3\) and \(\nu\ge5\), it is
at most \(2/(\sqrt5-1)^2<2\).  If \((n,\nu)=(3,4)\), then
\eqref{eq:theta-series} with \(|p_k|\le k2^{k-1}\) for \(k\ge2\) gives
\(\vartheta\le2(\frac14+\sum_{k\ge2}k2^{-k-1})=2\).  Here equality would
require \(|p_2|=4\), whereas \(|p_2|=a\le3\); so again \(\vartheta<2\).

Let \((\varepsilon_j)\) be an address of \(1\), and let
\(w_k=T_{\varepsilon_1\cdots\varepsilon_k}(1)\).  Each \(w_k\) lies in
\(\Delta_q\subset\calE_q\), and it is a nonzero element of \(\Z[q]\) by
\cref{lem:nonvanishing}; put \(v_k=\ell_1(w_k)\) and \(s_k=\ell_2(w_k)\), which
are integers by \cref{lem:lattice}.  Since \(|v_k|\le\vartheta<2\), we have
\(|v_k|\le1\). If \(v_k=0\), then \(|s_k|\ge\nu\ge n+1>n-1+\vartheta\), which is
impossible; so \(v_k=\pm1\).  By \eqref{eq:step},
\(s_{k+1}=av_{k+1}-\nu v_k\).  If \(v_{k+1}=-v_k\), then
\(|s_{k+1}|=a+\nu>n-1+\vartheta\), again impossible.  Hence \(v_k=v_0=1\) for
all \(k\), so \(s_k=a-\nu\) for \(k\ge1\) and \(s_0=a\).  Since
\(\varepsilon_{k+1}=s_k-v_{k+1}\) by \eqref{eq:step}, the address is
\((a-1,(a-\nu-1)^\infty)\).  It is admissible if and only if \(a-1\) and
\(a-\nu-1\) lie in \(D_n\), that is, \(a\le n\) and \(\nu-a+2\le n\); and then it
is an address by \cref{lem:witness}(b).
\end{proof}

\begin{remark}[Contact sets]\label{rem:contact}
For \(|c|>1\) let \(J_n(c)=E(c,n)\cap(2c+E(c,n))\), which is non-empty exactly
when \(c\in\calM_n\).  A point \(x=\sum_kt_kc^{-k}\) with \(t_k\in A_n\) lies in
\(2c+E(c,n)\) if and only if \(x-2c=\sum_kt'_kc^{-k}\) with \(t'_k\in A_n\), and
then \(\bigl((t_{j-1}-t'_{j-1})/2\bigr)_{j\ge1}\) is an address of \(1\).  Since
\(A_n\cap(A_n+2\varepsilon)=\varepsilon+A_{n-|\varepsilon|}\) for
\(\varepsilon\in D_n\), the set \(J_n(c)\) is the union, over the addresses
\((\varepsilon_j)\) of \(1\), of the sets
\(\{\sum_{k\ge0}t_kc^{-k}:t_k\in\varepsilon_{k+1}+A_{n-|\varepsilon_{k+1}|}\}\),
and the first-level pieces \(t+E(c,n)/c\) that meet \(2c+E(c,n)\) are those
with \(t\in\varepsilon_1+A_{n-|\varepsilon_1|}\) for some address.

Now let \(q\in\calM_n\) with \(n\le\nu-1\).  By \cref{prop:below} the only
address of \(1\) is \((a-1,(a-\nu-1)^\infty)\).  Since
\((a-1)+(a-\nu-1)/(q-1)=q\), we obtain
\begin{equation}\label{eq:contact}
 J_n(q)=q+A_{n+1-a}+q^{-1}E(q,n-1-\nu+a),
\end{equation}
where \(E(q,1)=\{0\}\).  Thus \(J_n(q)\) consists of \(n+1-a\) points if
\(\nu-a=n-2\); otherwise it is a union of \(n+1-a\) translates of
\(q^{-1}E(q,n-1-\nu+a)\), and it has Hausdorff dimension
\(2\log(n-1-\nu+a)/\log\nu\) by \cref{thm:F}(i).  The pieces that meet
\(2q+E(q,n)\) are those with \(t\in(a-1)+A_{n+1-a}\).  The same holds at the
tiling level \(n=\nu\) when \(1\le a\le\nu-2\) and \((\nu,a)\ne(7,5)\), because
there the addresses begin with \(a-1\) or \(a\) (\cref{prop:neighbours}(a)) and
\(a+A_{n-a}\subset(a-1)+A_{n+1-a}\); there \(J_\nu(q)\) is the intersection of
two neighbouring tiles (\cref{prop:neighbours}(b)).  For \(q=i\sqrt\nu\) and
\(n=\nu\), splitting the sum into even and odd \(k\) gives
\(E(q,\nu)=X-iX/\sqrt\nu\), where \(X\) is the attractor of the maps
\(x\mapsto t-x/\nu\), \(t\in A_\nu\); since the intervals \([t-1,t+1]\) tile
\([-\nu,\nu]\), \(X=[-\nu,\nu]\).  So \(E(i\sqrt\nu,\nu)\) is the rectangle
\([-\nu,\nu]+i[-\sqrt\nu,\sqrt\nu]\), its first-level pieces are the rectangles
\([t-1,t+1]+i[-\sqrt\nu,\sqrt\nu]\), and \(J_\nu(i\sqrt\nu)=i\sqrt\nu+[-\nu,\nu]\)
meets all of them.  \Cref{fig:contacts} shows these sets for \(n=6\).
\end{remark}

% fig:orbits is placed after rem:contact, so that it does not fall inside the
% proof of prop:below.

\subsection{Proof of \texorpdfstring{\cref{thm:A}}{Theorem A} and \texorpdfstring{\cref{cor:LLX}}{Corollary 1.1}}
By the symmetries of \(\calM_n\) we may assume \(c=q_{\nu,a}\) with
\(0\le a<2\sqrt\nu\) and \(\nu\ge2\).  If \(n\ge n_0(\nu,a)\), then
\(q\in\calM_n\) by \cref{lem:witness}.  Conversely, let \(q\in\calM_n\).  If
\(n\ge\nu\), then \(n\ge n_0\).  If \(n\le\nu-1\), \cref{prop:below} gives
\(n\ge\max\{a,\nu-a+2\}\ge n_0\).

For \cref{cor:LLX}, let \(\lambda\) be an eigenvalue of \(A\) and \(\ell\) a
row vector with \(\ell A=\lambda\ell\).  Since \(\lambda\notin\R\), the vectors
\(\ell\) and \(\overline\ell\) are independent, so \(x\mapsto\ell x\) is a
real-linear isomorphism \(\R^2\to\C\) and \(\ell v\ne0\).  It maps
\(T(A,\{0,\ldots,m\}v)\) onto
\(\ell v\cdot\{\sum_{k\ge1}j_k\lambda^{-k}:0\le j_k\le m\}\), which equals
\(\ell v\,(2\lambda)^{-1}\bigl(E(\lambda,m+1)+m\lambda/(\lambda-1)\bigr)\).  So
the set is connected if and only if \(\lambda\in\calM_{m+1}\).  The eigenvalue
\(\lambda\) is a quadratic integer with minimal polynomial \(X^2+bX+\nu\), and
\(|b|\le\nu\) since \(b^2<4\nu\). By \cref{thm:A}, connectedness is equivalent
to \(m+1\ge n_0(\nu,|b|)\), that is, to \(m\ge\max\{\nu-|b|+1,|b|-1\}\) if
\(|b|\ge2\) and to \(m\ge\nu-1\) if \(|b|\le1\).  This is the assertion of~\cite[Conjecture~3.3(ii)]{LiuLuoXie2014} for \(b^2<4\nu\). \qed

\subsection{Real eigenvalues}\label{sec:real}
In this subsection \(A\), \(b\), \(\nu\) and \(v\) are as in \cref{thm:E},
\(\mathcal D=\{0,1,\ldots,m\}v\) and \(n=m+1\).  By~\cite[Lemma~2.1]{LiuLuoXie2014}, \(T(A,\mathcal D)\) is connected if and only if
\(v\in T(A,\mathcal D)-T(A,\mathcal D)=\{\sum_{k\ge1}e_kA^{-k}v:e_k\in D_n\}\).
This set does not change when \(A\) is replaced by \(-A\) (replace \(e_k\) by
\((-1)^ke_k\)), so we may assume \(b\le0\) and put \(a=-b\ge0\).  The
eigenvalues are the roots of \(f=X^2-aX+\nu\).  They are irrational: if one were
an integer, both would be integers of modulus at least \(2\).  Since their sum
\(a\) is non-negative, we can call them \(\lambda\) and \(\lambda'\) with
\(\lambda>0\) and \(\lambda\ge|\lambda'|\); then \(1<|\lambda'|<2\).

Let \(\ell\) and \(\ell'\) be row vectors with \(\ell A=\lambda\ell\) and
\(\ell'A=\lambda'\ell'\).  As \(v\) is not an eigenvector, \(\ell v\ne0\ne\ell'v\),
and \(x\mapsto(\ell x/\ell v,\ell'x/\ell'v)\) is a linear isomorphism of \(\R^2\)
that sends \(A^{-k}v\) to \((\lambda^{-k},\lambda'^{-k})\).  Hence
\(T(A,\mathcal D)\) is connected if and only if \((1,1)\) lies in
\(\{\sum_{k\ge1}e_k(\lambda^{-k},\lambda'^{-k}):e_k\in D_n\}\).  For
\(w\in\Z[\lambda]\) let \(w'\) be its conjugate and \(T_\varepsilon(w)=\lambda
w-\varepsilon\), so that \(T_\varepsilon(w)'=\lambda'w'-\varepsilon\).  Call a
sequence \((\varepsilon_k)_{k\ge1}\) in \(D_n\) an \emph{address} of \(1\) if
\(\sum_k\varepsilon_k\lambda^{-k}=1=\sum_k\varepsilon_k\lambda'^{-k}\).  As in
\cref{sec:normalized}, a sequence in \(D_n\) is an address if and only if the
iterates \(w_k=T_{\varepsilon_1\cdots\varepsilon_k}(1)\) satisfy, for all
\(k\ge0\),
\begin{equation}\label{eq:real-box}
 |w_k|\le R:=\frac{n-1}{\lambda-1},\qquad
 |w_k'|\le R':=\frac{n-1}{|\lambda'|-1};
\end{equation}
indeed \(\lambda^{-k}w_k=1-\sum_{j\le k}\varepsilon_j\lambda^{-j}\) and
\(\lambda'^{-k}w_k'=1-\sum_{j\le k}\varepsilon_j\lambda'^{-j}\), and for an
address \(w_k=\sum_{j>k}\varepsilon_j\lambda^{k-j}\) and
\(w_k'=\sum_{j>k}\varepsilon_j\lambda'^{k-j}\).  For \(k=0\) the first inequality
gives \(n-1\ge\lambda-1\); since \(\lambda\) is irrational,
\begin{equation}\label{eq:real-projection}
 \text{if \(1\) has an address, then }n>\lambda .
\end{equation}
For \(w=\alpha+\beta\lambda\) with \(\alpha,\beta\in\Z\) put
\(\ell_1(w)=\alpha+a\beta\), as in \cref{lem:lattice}.  Since
\(T_\varepsilon(w)=(-\nu\beta-\varepsilon)+\ell_1(w)\lambda\), the integers
\(p_k=\ell_1(w_k)\), with \(p_{-1}=0\) and \(p_0=1\), satisfy
\begin{equation}\label{eq:real-p}
 w_k=p_k-\lambda'p_{k-1},\qquad w_k'=p_k-\lambda p_{k-1}\qquad(k\ge0).
\end{equation}

% Keeps item (a) of lem:real-witness from standing alone at the foot of a page.
\pagebreak[3]
\begin{lemma}\label{lem:real-witness}
\begin{enumerate}[label=\textup{(\alph*)},leftmargin=2.1em]
\item The digits \(a-1\) and \(a-\nu-1\) give
\(1\mapsto\lambda-a+1\mapsto\lambda-a+1\).
\item If \(\nu<0\), the digits \(a+1\), \(|\nu|-a-1\) and \(a+1-|\nu|\) give
\(1\mapsto\lambda-a-1\mapsto a+1-\lambda\mapsto\lambda-a-1\).
\item If \(\nu>0\), the digits \(a-2\), \(2a-2-\nu\) and \(2a-2-2\nu\) give
\(1\mapsto\lambda-a+2\mapsto2(\lambda-a+1)\mapsto2(\lambda-a+1)\).
\end{enumerate}
Accordingly, \((a-1,(a-\nu-1)^\infty)\), and, under the conditions of (b) and
(c), \((a+1,(|\nu|-a-1,a+1-|\nu|)^\infty)\) and
\((a-2,2a-2-\nu,(2a-2-2\nu)^\infty)\) are addresses of \(1\) whenever their terms
lie in \(D_n\).
\end{lemma}

\begin{proof}
The transitions follow from \(\lambda^2=a\lambda-\nu\), as in
\cref{lem:witness}.  Each sequence produces finitely many iterates, so
\(\lambda^{-k}w_k\) and \(\lambda'^{-k}w_k'\) tend to \(0\).
\end{proof}

\begin{proof}[Proof of \cref{thm:E}]
\emph{Case \(\nu<0\).}  Put \(\mu=-\nu\).  Then \(\lambda'<0<\lambda\), and
\(1<|\lambda'|<2\) means \(f(-1)<0<f(-2)\), that is, \(a+2\le\mu\le2a+3\);
moreover \(\lambda=a-\lambda'\in(a+1,a+2)\).  If \(n\ge\max\{a+2,\mu-a\}\),
\cref{lem:real-witness}(b) gives an address, since \(a+1\le n-1\) and
\(1\le\mu-a-1\le n-1\).  Conversely, if \(1\) has an address, then
\(n>\lambda>a+1\) by \eqref{eq:real-projection}, so \(n\ge a+2\), which equals
\(\max\{a+2,\mu-a\}\) unless \(\mu=2a+3\).  Let \(\mu=2a+3\) and suppose that
\(n=a+2\).  Put \(\delta=2+\lambda'\).  Then \(f(\lambda')=0\) gives
\(\delta^2-(a+4)\delta+1=0\), so \(0<\delta<1/(a+3)\), \(\lambda=a+2-\delta\),
\(R=(a+1)/(a+1-\delta)\) and \(R'=(a+1)/(1-\delta)\).  If \(\varepsilon_1\le a\),
then \(w_1=\lambda-\varepsilon_1\ge2-\delta>R\), since
\((2-\delta)(a+1-\delta)-(a+1)=a+1-(a+3)\delta+\delta^2>0\).  If
\(\varepsilon_1=a+1\), then \(|w_1'|=|\lambda'-a-1|=a+3-\delta>R'\), since
\((a+3-\delta)(1-\delta)-(a+1)=2-(a+4)\delta+\delta^2=1\).  Both contradict
\eqref{eq:real-box}, so \(n\ge a+3=\mu-a\).  With \(m=n-1\) and \(a=|b|\), this
is the assertion for \(\nu<0\).

\emph{Case \(\nu>0\).} Both roots are positive. They cannot both lie in
\((1,2)\): their integer sum would be \(3\) and then \(2<\nu\le9/4\), which
contains no integer. Thus \(\lambda>2\), and \(1<\lambda'<2\) means \(f(1)>0>f(2)\), that is,
\(a\le\nu\le2a-5\); in particular \(a\ge5\), and \(\lambda=a-\lambda'\in(a-2,a-1)\).
Put \(d=\nu-a+1=f(1)=(\lambda-1)(\lambda'-1)\), so that \(1\le d\le a-4\).  If
\(n\ge a\), \cref{lem:real-witness}(a) gives an address, its digits being
\(a-1\) and \(-d\).  If \(n=a-1\) and \(2d\le a-2\),
\cref{lem:real-witness}(c) gives one, its digits being \(a-2\), \(a-1-d\) and
\(-2d\).  Conversely, let \(1\) have an address.  Then \(n>\lambda>a-2\) by
\eqref{eq:real-projection}, so \(n\ge a-1\), and it remains to show that
\(n=a-1\) implies \(2d\le a-2\).  Suppose that \(n=a-1\) and \(2d\ge a-1\); then
\(a\ge7\), because \(d\le a-4\).  We have \(R=(a-2)/(\lambda-1)<(a-2)/(a-3)\le5/4\)
and \(\lambda'-1=d/(\lambda-1)>1/2\), and
\[
 R+R'=\frac{(a-2)^2}{d},\qquad \lambda-\lambda'=\sqrt{(a-2)^2-4d}.
\]
We claim that
\begin{equation}\label{eq:real-claim}
 3(\lambda-\lambda')>R+R'.
\end{equation}
With \(s=a-2\ge5\), \eqref{eq:real-claim} reads \(9d^2(s^2-4d)>s^4\).  On the
interval \((s+1)/2\le d\le s-2\) the left side increases with \(d\), its
derivative \(18d(s^2-6d)\) being positive as \(6d\le6s-12<s^2\), so it suffices to take
\(d=(s+1)/2\); then the left side equals
\(\frac94(s+1)^2(s^2-2s-2)>\frac94s^2(s^2-2s-2)\ge s^4\), because
\(5s^2-18s-18\ge0\) for \(s\ge5\).

If \(p_k\ge3\) for some \(k\ge1\), then \eqref{eq:real-p},
\eqref{eq:real-box} and \eqref{eq:real-claim} give
\[
 |w_{k+1}'|=|w_{k+1}-(\lambda-\lambda')p_k|\ge3(\lambda-\lambda')-R>R',
\]
contradicting \eqref{eq:real-box}.  Hence \(p_k\le2\) for all \(k\ge1\).  Since
\(p_1=a-\varepsilon_1\ge2\), we get \(p_1=2\); and \(|p_2-2\lambda'|=|w_2|\le R\)
gives \(p_2\ge2\lambda'-R>3-\frac54\), so \(p_2=2\).  But then
\(|w_2'|=2(\lambda-1)>R'\), because \(2(\lambda-1)(\lambda'-1)=2d>a-2\).  This
contradiction shows that \(2d\le a-2\).  Since \(2d\le a-2\) means
\(2\nu\le3a-4\), the assertion for \(\nu>0\) follows with \(m=n-1\).
\end{proof}

\begin{proof}[Proof of \cref{cor:LLX-real}]
In the fourth case \(b^2-4\nu\ge(|b|-2)(|b|-4)>0\), and in the third
\(b^2=4\nu\), so non-real eigenvalues occur only in the second and fifth cases;
there the threshold is that of \cref{cor:LLX}.  Let the eigenvalues be real.  If
both have modulus at least \(2\),~\cite[Theorem~1.1]{LiuLuoXie2014} gives
\(m_0=2\) if \(\nu=4\) (then \(|b|=4\)), \(m_0=\max\{\nu-|b|+1,|b|-1\}\) for the
other \(\nu>0\), and \(m_0=|\nu|-|b|-1\) if \(\nu<0\).  These are the first,
third and fifth cases: if \(\nu<0\), then \(f(-2)\le0\) for
\(f=X^2-|b|X+\nu\) gives \(|\nu|\ge2|b|+4\), so \(|\nu|-|b|-1\ge|b|+3\); and if
\(\nu>0\), then \(f(2)\ge0\) gives \(\nu\ge2|b|-4>(3|b|-4)/2\) when \(|b|\ge5\).
Otherwise \cref{thm:E} applies.  For \(\nu<0\) it gives the first case.  For
\(\nu>0\) we have \(|b|\ge5\) and \(|b|\le\nu\le2|b|-5\), and it gives
\(|b|-2\) if \(2\nu\le3|b|-4\), which is the fourth case, and
\(|b|-1=\max\{\nu-|b|+1,|b|-1\}\) otherwise.  The thresholds of~\cite[Conjecture~3.3]{LiuLuoXie2014} are those of the first, second, third and
fifth cases, and \(|b|-1\) in the fourth.  Finally, each pair in the fourth case
satisfies \(\nu\le2|b|-5\), so it arises from such a matrix, for instance from
the companion matrix of \(X^2+bX+\nu\).
\end{proof}

% ---------------------------------------------------------------------------
\section{The tiling level}\label{sec:tiling}

Unless otherwise stated, in this section \(\nu\ge3\), \(1\le a\le\nu-2\), \(a^2<4\nu\) and
\(q=q_{\nu,a}\); in \cref{sec:defect,sec:depth} we take \(n=\nu\).

\subsection{Capture}
\begin{proposition}\label{prop:capture}
One has \(q\in\calX_n\) if and only if \(\nu+a<2n-1\).  If \(q\in\calX_n\) and
\(n\le\nu\), then no iterate \(T_u(1)\) lies in \(\overline{Q(q)}\); in
particular \(q\notin\Thetafin(n)\), and
\[
 \delta_n(q):=\inf_u\dist\bigl(T_u(1),\overline{Q(q)}\bigr)>0 .
\]
If \(n\ge\nu+1\), then \(q\in\calR_n\cap\Thetafin(n)\).
\end{proposition}

\begin{proof}
The lens criterion is \(|q|^2+2|\Real q|=\nu+a<2n-1\).  Let \(n\le\nu\).  By
\eqref{eq:trap}, a point \(w\in\Z[q]\cap\overline{Q(q)}\) satisfies
\(|\ell_1(w)|\le(2n-1-a)/(2\nu)<1\), hence \(\ell_1(w)=0\), and then
\(|\ell_2(w)|\le n-\frac12<\nu\) forces \(w=0\) by \cref{lem:lattice}.  The
iterates \(T_u(1)\) are nonzero elements of the discrete set \(\Z[q]\)
(\cref{lem:nonvanishing}), and \(\overline{Q(q)}\) is compact, so
\(\delta_n(q)>0\).  If \(n\ge\nu+1\), then the coefficients \(-a\) and \(\nu\) of
\(X^2-aX+\nu\) lie in \(D_n\), so \(q\in\calR_n\); and \(\nu+a\le2\nu-2<2n-1\),
so \(q\in\calX_n\), and \cref{prop:imported}(b) applies.
\end{proof}

\subsection{The tile}
The next lemma is the canonical number system property of the base \(-q\)~\cite{Gilbert1981,KataiKovacs1981}; we include the short proof.

\begin{lemma}\label{lem:cns}
Every \(z\in\Z[q]\) has a finite expansion \(z=\sum_{j<J}d_j(-q)^j\) with
\(d_j\in\{0,\ldots,\nu-1\}\).
\end{lemma}

\begin{proof}
Put \(\tau=-q\), so \(\tau^2+a\tau+\nu=0\).  Starting from \(z_0=z\), write
\(z_j=A_j\tau+B_j\) with \(A_j,B_j\in\Z\), let \(d_j\in\{0,\ldots,\nu-1\}\) and
\(Q_j\in\Z\) satisfy \(B_j=\nu Q_j+d_j\), and put \(z_{j+1}=(z_j-d_j)/\tau\);
since \(\nu/\tau=-a-\tau\), this gives \(A_{j+1}=-Q_j\) and
\(B_{j+1}=A_j-aQ_j\).  As \(|z_{j+1}|\le(|z_j|+\nu-1)/\sqrt\nu\), the orbit
stays bounded, so it is eventually periodic.  For \(j\ge1\) we have
\(Q_{j+1}=\lfloor(A_j-aQ_j)/\nu\rfloor=-\lceil(Q_{j-1}+aQ_j)/\nu\rceil\).  If
\(M=\max|Q_j|\ge1\) on the period, then \((Q_{j-1}+aQ_j)/\nu>-M\) because
\(a+1<\nu\), so \(Q_j\le M-1\) on the period; substituting this bound gives
\((Q_{j-1}+aQ_j)/\nu\le M-1\), so \(Q_j\ge1-M\), a contradiction.  Hence
\(Q_j=0\) on the period, which forces \(A_j=B_j=0\), and \(z_J=0\) for some
\(J\).
\end{proof}

\begin{proposition}\label{prop:tile}
Let \(\nu\ge2\), \(0\le a<2\sqrt\nu\) and \(q=q_{\nu,a}\).
\begin{enumerate}[label=\textup{(\alph*)},leftmargin=2.1em]
\item \(E(q,\nu)\) tiles the plane by \(2q\Z[q]\), with area
\(2\nu\sqrt{4\nu-a^2}\). It is homeomorphic to a closed disk except at
\[
 (\nu,a)=(3,3),\quad(5,4),\quad(7,5).
\]
Each exceptional tile has disconnected interior and no cut point. The closure
of every component of its interior is a closed disk.
\item For \(1\le m\le\nu-1\), \(\dimH E(q,m)=2\log m/\log\nu\); in particular
\(E(q,m)\) has zero area.  For \(m>\nu\), \(E(q,m)\) has non-empty interior and
every pair of adjacent first-level pieces overlaps in positive area.
\end{enumerate}
\end{proposition}

\begin{proof}
(a) Let \(T_m=\{\sum_{k\ge1}b_kq^{-k}:0\le b_k\le m-1\}\), the attractor of the
maps \(z\mapsto(z+b)/q\), \(0\le b\le m-1\).  Since
\(\sum_{k\ge0}(2b_k-m+1)q^{-k}=2q\sum_{k\ge1}b_{k-1}q^{-k}-(m-1)q/(q-1)\),
\begin{equation}\label{eq:affine}
 E(q,m)=2q\,T_m-(m-1)\frac{q}{q-1}.
\end{equation}
In the basis \((1,q)\) the digit vector and its image under multiplication
by \(q\) form the standard basis of \(\Z^2\). The consecutive digit set is
therefore primitive in the sense of~\cite[Proposition~2.2]{LeungLau2007}.
That proposition gives a lattice tiling by \(T=T_\nu\) and \(\Z[q]\). Its area
is \(\Imag q\), the covolume of the lattice. The tile is the closure of its
interior~\cite{LagariasWang1996Adv}. Comparing areas in
\(qT=\bigcup_{j=0}^{\nu-1}(T+j)\) shows that its first-level pieces have
pairwise null intersections. The similarity \eqref{eq:affine} gives the stated
lattice and area for \(E(q,\nu)\).

By~\cite[Theorem~1.4]{LeungLau2007}, the tile is a closed topological disk
exactly when \(2a\le\nu+2\). Otherwise \(a^2<4\nu\le8a-12\) implies
\((a-2)(a-6)<0\). Testing \(a=3,4,5\) yields the three pairs in (a).
In all three, \(2a-\nu=3\), so the remaining topological assertions follow from~\cite[main theorem]{Akiyama2021CollinearTiles}.

(b) Let \(V=\interior T\).  The sets \((V+b)/q\), \(0\le b\le\nu-1\), are
disjoint and contained in \(V\), so the maps defining \(T_m\) satisfy the open
set condition, and their contraction ratio is \(\nu^{-1/2}\).  By~\cite{Hutchinson1981}, \(\dimH T_m=\log m/\log\sqrt\nu\), and
\eqref{eq:affine} transfers this to \(E(q,m)\).  If \(m>\nu\), then
\(A_m=A_\nu+A_{m-\nu+1}\) gives \(E(q,m)=E(q,\nu)+E(q,m-\nu+1)\), which contains a
translate of the tile. To see the overlap for each adjacent pair, use
\(1+\nu q^{-2}=a q^{-1}\). Since \(a\) and \(\nu\) are digits at level \(m\),
\[
 a q^{-1}+q^{-2}T_m=1+\nu q^{-2}+q^{-2}T_m\subset T_m\cap(1+T_m).
\]
This common cylinder has positive area. Translating, scaling and applying
\eqref{eq:affine} proves the assertion for all adjacent first-level pieces.
\end{proof}

\begin{lemma}\label{lem:theta-tiling}
If \((\nu,a)\ne(7,5)\), then \(\vartheta_\nu(q)<2\).
\end{lemma}

\begin{proof}
By \eqref{eq:theta-bound}, \(\vartheta_\nu(q)\le(\nu-1)/(\sqrt\nu-1)^2
=(\sqrt\nu+1)/(\sqrt\nu-1)\), which is less than \(2\) for \(\nu\ge10\).  For
the \(24\) pairs with \(3\le\nu\le9\) other than \((7,5)\), we bound
\eqref{eq:theta-series} by its first forty terms plus
\((\nu-1)\sum_{k>40}k\nu^{-(k+1)/2}\) in exact rational arithmetic; the largest
bound obtained is \(1.755\).  (For \((7,5)\) one finds \(2<\vartheta_7(q)<2.0005\).)
\end{proof}

\begin{proposition}\label{prop:neighbours}
Let \((\nu,a)\ne(7,5)\), and let \(T=T_\nu\) be the tile of \cref{prop:tile}.
\begin{enumerate}[label=\textup{(\alph*)},leftmargin=2.1em]
\item At level \(n=\nu\), the iterates of \(1\) along its addresses are exactly the
six points \(\pm1\), \(\pm(q-a)\), \(\pm(q-a+1)\).  Among them the branches act
by
\begin{gather*}
 1\xrightarrow{a}q-a,\qquad 1\xrightarrow{a-1}q-a+1,\qquad
 q-a\xrightarrow{1-\nu}-1,\\
 q-a+1\xrightarrow{a-\nu}q-a,\qquad
 q-a+1\xrightarrow{a-1-\nu}q-a+1,
\end{gather*}
the last arrow occurring only for \(a\ge2\), and by the images of these arrows
under \(w\mapsto-w\), \(\varepsilon\mapsto-\varepsilon\); there are no other
transitions.
\item These six points are the neighbours of \(T\), that is, the
\(L\in\Z[q]\setminus\{0\}\) with \(T\cap(T+L)\ne\varnothing\).  Hence \(E(q,\nu)\)
has exactly six neighbours in its tiling by \(2q\Z[q]\): its translates by
\(\pm2q\), \(\pm2\nu\) and \(\pm2(q-\nu)\).
\item The number \(N_k\) of words of length \(k\) that are prefixes of addresses
of \(1\) is the Fibonacci number \(F_{k+2}\) (\(F_1=F_2=1\)) if \(a\ge2\); if
\(a=1\), then \((N_0,N_1,N_2)=(1,2,2)\) and \(N_k=N_{k-2}+N_{k-3}\).  In
particular, \(1\) has uncountably many addresses.
\end{enumerate}
\end{proposition}

\begin{proof}
(a) Every iterate \(w\) of \(1\) along an address lies in \(\Delta_q\subset\calE_q\)
and is a nonzero element of \(\Z[q]\) (\cref{lem:nonvanishing}).  By
\cref{lem:lattice,lem:theta-tiling}, \((v,s)=(\ell_1(w),\ell_2(w))\) is an integer
pair with \(s\equiv av\pmod\nu\), \(|v|<2\) and \(|s|<\nu+1\).  The nonzero
solutions are \((0,\pm\nu)\), \(\pm(1,a)\) and \(\pm(1,a-\nu)\), that is,
\(w=\mp(q-a)\), \(\pm1\) and \(\pm(q-a+1)\).  Since \(q\cdot1=q\),
\(q(q-a)=-\nu\) and \(q(q-a+1)=q-\nu\), the images \(T_\varepsilon(w)=qw-\varepsilon\)
that are again among the six points are those displayed; for instance,
\(T_\varepsilon(q-a+1)=q-\nu-\varepsilon\) equals \(q-a\) for \(\varepsilon=a-\nu\), and
\(q-a+1\) for \(\varepsilon=a-1-\nu\), a digit in \(D_\nu\) if and only if \(a\ge2\).
The four-cycle of \cref{lem:witness}(a) and the path \(1\to q-a+1\to q-a\) show
that all six points lie on infinite paths from \(1\).

(b) The differences of two digits in \(\{0,\ldots,\nu-1\}\) form \(D_\nu\), so
\(T-T=\Delta_q\), and \(T\cap(T+L)\ne\varnothing\) if and only if \(L\in\Delta_q\).
The nonzero points of \(\Delta_q\cap\Z[q]\) lie in \(\calE_q\), so they are among
the six points of (a), all of which lie in \(\Delta_q\).  By \eqref{eq:affine},
the neighbours of \(E(q,\nu)\) are its translates by \(2qL\), and
\(2q(q-a)=-2\nu\), \(2q(q-a+1)=2(q-\nu)\).

(c) The pair \(\{q-a,q-a+1\}\) is entered only from \(1\) and left only from
\(q-a\), towards \(-1\); the pair \(\{a-q,a-q-1\}\) behaves symmetrically.  So
every path from \(1\) is, in a unique way, a concatenation of tokens
\(\pm(a,1-\nu)\) and \(\pm(a-1,(a-1-\nu)^m,a-\nu,1-\nu)\), \(m\ge0\) (with \(m=0\) if
\(a=1\)), of alternating signs starting with \(+\), followed by a proper prefix of
a further token; and every such word labels a path, which extends to an
infinite one.  The token lengths have generating function \(x^2+x^3\) if
\(a=1\) and \(x^2+x^3/(1-x)\) if \(a\ge2\), and the distinct proper prefixes of
tokens have generating function \(1+2x+x^2\), respectively \((1+x)/(1-x)\).
Hence \(\sum_kN_kx^k\) equals \((1+x)^2/(1-x^2-x^3)\) if \(a=1\) and
\((1+x)/(1-x-x^2)=\sum_kF_{k+2}x^k\) if \(a\ge2\).  Since every return to \(\pm1\)
offers two tokens, the addresses form an uncountable set.
\end{proof}

This agrees with the neighbour count \(2+4J\),
\(J=\max\{1,\lfloor(\nu-1)/(\nu-a+1)\rfloor\}\), of Akiyama, Loridant and
Thuswaldner~\cite[(3.2) and (3.3)]{Akiyama2021CollinearTiles}; here \(J=1\)
except at \((7,5)\), where \(J=2\). The signed-digit graph records addresses of the displacement
itself. The graph that records all pairs of ordinary digit addresses on a tile
boundary gives each such edge its digit-pair multiplicity; see~\cite[Sections~2 and~3]{LeungLuo2013}. These conventions give different counting
problems.

\begin{figure}[tbp]
  \centering
  \includegraphics[width=\linewidth]{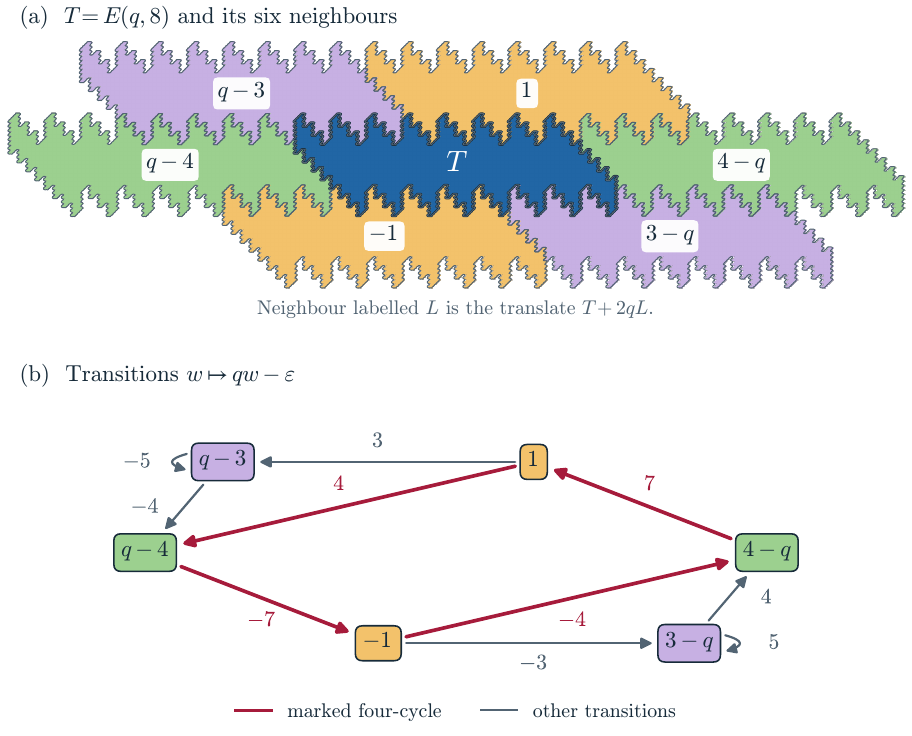}
  \caption{The tile \(T=E(q,8)\) for \(q=2+2i\) and its neighbour graph.
  (a) The central tile is blue. Its six neighbours \(T+2qL\), in the tiling
  by \(2q\Z[q]\), are labelled by \(L\) (\cref{prop:neighbours}(b));
  the translations are \(\pm2q\), \(\pm16\) and \(\pm2(q-8)\).
  Opposite neighbours have the same colour. (b) The graph nodes retain the
  spatial arrangement and colours of their corresponding neighbours.
  Arrows are the transitions \(w\mapsto T_\varepsilon(w)\) between
  \(\pm1\), \(\pm(q-4)\) and \(\pm(q-3)\), labelled by
  \(\varepsilon\) (\cref{prop:neighbours}(a)); red arrows form the marked
  four-cycle. Digit words along paths from \(1\) are precisely the prefixes
  of marked-point addresses, with \(F_{k+2}\) prefixes of length \(k\).}
  \label{fig:tile}
\end{figure}

For completeness, consider the three exceptional shapes of \cref{prop:tile}(a).
Let \(u=q-a\), \(v=u+1\), \(w=u+2\) and \(h=2v\). Their ten neighbours are
\(\pm1,\pm u,\pm v,\pm w,\pm h\), by~\cite[(4.1)]{Akiyama2021CollinearTiles}
in the basis \((1,-q)\); replacing the base by its negative only translates
the unsigned tile, by complementing the digits at odd positions. Substitution
in \(z\mapsto qz-\varepsilon\), \(|\varepsilon|\le\nu-1\), gives the following
successors, together with the negatives of all transitions:
\[
 \begin{array}{c|ccccc}
 z&1&u&v&w&h\\ \hline
 \text{successors}&u,\ v,\ w&-1&u,\ v,\ w&h&h
 \end{array}
\]
The arrow \(1\to u\) is absent when \((\nu,a)=(3,3)\), since its label would be
\(a=\nu\). Each arrow has exactly one signed digit, namely \(qz-z'\), and all
ten states are reached from \(1\). Write \(G_z(x)\) for the generating function
of the numbers of finite paths from \(z\), including its empty path. By sign
symmetry \(G_z=G_{-z}\). Using \(G_z=1+x\sum_{z\to z'}G_{z'}\) gives
\[
 G_1(x)=
 \begin{cases}
 \displaystyle\frac{1+x^2-x^3}{(1-x)(1-x-x^3)}, &(\nu,a)=(3,3),\\[6pt]
 \displaystyle\frac{1+x-x^2}{(1-x)(1-x-x^2)}, &(\nu,a)=(5,4),(7,5).
 \end{cases}
\]
Every finite path continues because each state has an outgoing edge. The
coefficients thus count exactly the prefixes of marked-point addresses. For
the six-state graph in \cref{prop:neighbours}, the prefix counts grow like the golden ratio, or, for \(a=1\), like the
real root \(1.3247\ldots\) of \(x^3=x+1\).  \Cref{fig:tile} shows the tile, its
neighbours and the transitions for \(q=2+2i\).

\subsection{Perturbing the four-cycle}\label{sec:defect}
Let \(n=\nu\), \(P(c)=c^2-ac+n\), and \(\sigma=(a,1-n,-a,n-1)\in D_n^4\).  A
direct expansion gives, for every \(c\) and \(w\),
\begin{equation}\label{eq:return}
 T_{\sigma,c}(w)-1=c^4(w-1)+(c^2-1)P(c),\qquad
 T_{(a,\,s-n),c}(w)=c^2(w-1)+P(c)-s .
\end{equation}
Iterating the first identity from \(w=1\) and then applying the second with
\(s=1\),
\begin{equation}\label{eq:exit}
 T_{\sigma^r(a,1-n),c}(1)=\Lambda_r(c)P(c)-1,\qquad
 \Lambda_r(c)=\frac{c^{4r+2}+1}{c^2+1}\qquad(r\ge0).
\end{equation}
At \(c=q\) the word \(\sigma^r\) repeats the four-cycle of
\cref{lem:witness}(a). For \(c\) near \(q\), the first identity in
\eqref{eq:return} gives the displacement after \(r\) turns:
\[
 T_{\sigma^r,c}(1)-1=\frac{c^{4r}-1}{c^2+1}P(c).
\]
Thus the orbit amplifies the perturbation \(P(c)\) at the rate \(|c|^{4r}\).

For \(c\notin\R\) and \(\gamma\ge0\), let
\[
 \Pi_\gamma(c)=\bigl\{\alpha+\beta c:\ |\alpha+a\beta|\le\tfrac12+\gamma,\
 |\beta|\le\tfrac12+\gamma\bigr\},
\]
and let \(\Pi_\gamma^\circ(c)\) be the same set with strict inequalities.  In
the coordinates \((\alpha+a\beta,\beta)\) the lattice \(\Z[q]\) is \(\Z^2\), so
\(\Pi_0(q)\) is a closed fundamental domain of \(\Z[q]\).  By
\cref{lem:lattice}, \(w\in\Pi_0(q)\) satisfies \(|\ell_1(w)|\le\frac12\) and
\(|\ell_2(w)|\le\frac a2+\frac n2\le n-1\).  Since \(a\le n-2\),
\eqref{eq:trap} gives \(\Pi_0(q)\subset Q(q)\).  By compactness of the
coefficient set and continuity in \(c\), there are \(\gamma>0\) and a
neighbourhood \(U_0\subset\calX_n\setminus\R\) of \(q\) with
\(\Pi_\gamma(c)\subset Q(c)\) for \(c\in U_0\); we fix them.

\subsection{Monic expansions and capture}
We next construct finitely many digit words that can be appended to the
repeated four-cycle to send its exit point into \(Q(c)\).
\begin{lemma}\label{lem:monic}
Every \(L\in\Z[q]\setminus\{0\}\) can be written as
\(L=q^K+\varepsilon_1q^{K-1}+\cdots+\varepsilon_K\) with all
\(\varepsilon_j\in D_n\), for every sufficiently large \(K\).
\end{lemma}

\begin{proof}
By \cref{lem:cns}, \(L=\sum_{j\le m}\delta_jq^j\) with \(\delta_j=(-1)^jd_j\in
D_n\) and \(\delta_m\ne0\).  For \(-n+1\le t\le-1\) and \(1\le t\le n-1\),
\[
 t=q^2-aq+(n+t),\qquad t=q^4-aq^3+(n-1)q^2+aq+(t-n),
\]
and all digits on the right lie in \(D_n\) because \(1\le a\le n-2\).
Replacing \(\delta_mq^m\) by \(q^m\) times the appropriate identity gives a
monic representation.  Moreover
\begin{align*}
 1&=q^4-aq^3+(n-1)q^2+aq-(n-1)\\
  &=q^5-aq^4+(n-1)q^3+(a-1)q^2+(a-n)q-(n-1),
\end{align*}
with digits in \(D_n\); replacing the leading term \(q^K\) by \(q^K\) times one
of these raises the degree by \(4\) or \(5\), and every integer \(\ge12\) is a
non-negative combination of \(4\) and \(5\).
\end{proof}

For a word \(v=(\varepsilon_1,\ldots,\varepsilon_K)\) put
\(L_v(c)=c^K+\varepsilon_1c^{K-1}+\cdots+\varepsilon_K\).  By \eqref{eq:word},
\begin{equation}\label{eq:suffix}
 T_{v,c}(\eta-1)=c^K\eta-L_v(c).
\end{equation}

\begin{proposition}\label{prop:cover}
There are a neighbourhood \(U\subset U_0\) of \(q\), radii \(0<R_-<R_+\), an
integer \(K\) and words \(v_1,\ldots,v_J\in D_n^K\) such that
\begin{equation}\label{eq:ratio}
 \sup_{r\ge0,\ c\in U}\Bigl|\frac{\Lambda_{r+1}(c)}{\Lambda_r(c)}\Bigr|<\frac{R_+}{R_-},
\end{equation}
and for every \(c\in U\) and every \(\eta\) with \(R_-\le|\eta|\le R_+\) some
\(v_j\) satisfies \(T_{v_j,c}(\eta-1)\in Q(c)\).
\end{proposition}

\begin{proof}
Since \(|q|>1\), no \(\Lambda_r(q)\) vanishes, and
\(\Lambda_{r+1}(q)/\Lambda_r(q)\to q^4\).  Choose a number \(S\) larger than
\(n^2\) and than \(\sup_r|\Lambda_{r+1}(q)/\Lambda_r(q)|\), and
\(R_0>\max\{|w|:w\in\Pi_0(q)\}\).  Every point of the annulus
\(\{R_0\le|w|\le SR_0\}\) lies in a translate \(L+\Pi_0(q)\) with
\(L\in\Z[q]\setminus\{0\}\), and the open sets \(L+\Pi^\circ_\gamma(q)\)
cover it; by compactness, finitely many suffice, say with
\(L_1,\ldots,L_J\ne0\).  By \cref{lem:monic}, for a common large \(K\) we have
\(L_j=L_{v_j}(q)\) with \(v_j\in D_n^K\).  Put \(R_-=R_0|q|^{-K}\) and
\(R_+=SR_0|q|^{-K}\).  For \(R_-\le|\eta|\le R_+\), \(q^K\eta\) lies in the
annulus, so \(q^K\eta-L_{v_j}(q)\in\Pi_\gamma^\circ(q)\) for some \(j\).  For each
\(j\), the set of pairs \((c,\eta)\) with \(c^K\eta-L_{v_j}(c)\in\Pi^\circ_\gamma(c)\)
is open, since the coefficients of \(w\) in the basis \((1,c)\) depend
continuously on \((c,w)\); by compactness of the annulus in \(\eta\), the same covering holds
for all \(c\) in a neighbourhood \(U\subset U_0\) of \(q\).  By
\eqref{eq:suffix} and \(\Pi_\gamma(c)\subset Q(c)\), the second assertion
follows.  Finally, \(\Lambda_{r+1}(c)/\Lambda_r(c)\to c^4\) uniformly near
\(q\), and the finitely many remaining ratios are continuous at \(q\); since
\(S>n^2=|q|^4\), shrinking \(U\) gives \eqref{eq:ratio}.
\end{proof}

\subsection{Proof of \texorpdfstring{\cref{thm:C}}{Theorem C}}\label{sec:depth}
Part~(i) is \cref{prop:tile}(a).

(ii) By \cref{prop:capture}, \(q\in\calX_n\setminus\Thetafin(n)\), and
\(q\in\calM_n\) by \cref{lem:witness}(a).  Since \(P'(q)=2q-a=2i\Imag q\ne0\),
we may choose a disk \(U_1\subset U\) about \(q\) on which \(|c|\ge r_*>1\),
\(|P(c)|\ge\frac12|P'(q)||c-q|\) and \(|P(c)|<R_-\).  By the closed form of
\(\Lambda_r\) there are \(0<b_1\le b_2\) with
\(b_1|c|^{4r+2}\le|\Lambda_r(c)|\le b_2|c|^{4r+2}\) for \(c\in U_1\) and
\(r\ge0\).

\emph{Upper bound.} Let \(c\in U_1\setminus\{q\}\) and \(\xi=P(c)\ne0\).  Let
\(r\) be the least integer with \(|\Lambda_r(c)\xi|\ge R_-\); then \(r\ge1\),
and by \eqref{eq:ratio}
\(R_-\le|\Lambda_r(c)\xi|\le|\Lambda_r(c)/\Lambda_{r-1}(c)|\,|\Lambda_{r-1}(c)\xi|<R_+\).
By \eqref{eq:exit} and \cref{prop:cover}, the word \(\sigma^r(a,1-n)v_j\)
captures \(c\) for some \(j\).  Thus \(U_1\setminus\{q\}\subset\Thetafin(n)\subset\calM_n\);
since \(q\in\calM_n\) and \(U_1\) is open, \(U_1\subset\interior(\calM_n)\).
Moreover \(\kappa_n(c)\le4r+2+K\).  Minimality gives \(b_1|c|^{4r-2}|\xi|<R_-\), hence
\(\kappa_n(c)\le\log(1/|c-q|)/\log|c|+C'\).  Since
\(|1/\log|c|-1/\log\sqrt n|=O(|c-q|)\) and \(|c-q|\log(1/|c-q|)\) is bounded,
\(\log|c|\) can be replaced by \(\log\sqrt n\).

\emph{Lower bound.} Shrink \(U_1\) so that
\(d_{\mathrm H}(\overline{Q(c)},\overline{Q(q)})\le L_*|c-q|\) on \(U_1\); the
vertices of \(Q(c)\) are smooth in \(c\).  Let a word \(u\) of length \(k\)
capture \(c\in U_1\setminus\{q\}\), and let \(w_j(c)\) be its prefix iterates of
\(1\).  Since \(w_k(c)\in Q(c)\) and \(w_{j-1}=(w_j+\varepsilon_j)/c\), the
iterates are bounded by a constant \(B_*\) independent of \(u\).  The errors
\(e_j=w_j(q)-w_j(c)\) satisfy \(e_0=0\) and \(e_{j+1}=qe_j+(q-c)w_j(c)\), so
\(|e_k|\le B_*|c-q|\,n^{k/2}/(\sqrt n-1)\).  By \cref{prop:capture},
\(\delta_n(q)\le\dist(w_k(q),\overline{Q(q)})\le|e_k|+L_*|c-q|\le
C_*|c-q|\,n^{k/2}\), so \(k\ge\log(1/|c-q|)/\log\sqrt n-\log(C_*/\delta_n(q))/\log\sqrt n\).
This applies to \(k=\kappa_n(c)\), and (ii) holds with \(U=U_1\).

(iii) This is the special case of \cref{prop:all-quadratic-roots} with
\(\nu=n\) and \(1\le a\le n-2\). \qed

\begin{remark}\label{rem:capture-of-roots}
At a non-real root \(c\in\calX_n\) of a monic polynomial of degree \(d\) and
height at most \(n-1\), the corresponding word of length \(d\) sends \(1\) to
\(0\), and its iterate after \(d-1\) steps is \(\varepsilon_d/c\), which lies in
\(Q(c)\) because \(\ell_1(\varepsilon_d/c)=0\) and \(|\ell_2(\varepsilon_d/c)|
=|\varepsilon_d|\le n-1\).  So \(\kappa_n(c)\le d-1\), and (ii) and (iii) give
\(\kappa_n(c_d)=d+O(1)\) for the roots \(c_d\) of (iii).
\end{remark}

\subsection{Sharp root approximation for all traces}
The root estimate does not require the trace restrictions used for capture.
The following proposition gives its full range, including trace zero and the
twin-dragon base. The monic lower bound is already contained in~\cite[(5.4) and Appendix~D]{EspiguleJuher2026InteriorLayers}; the proof below
also covers nonmonic polynomials and supplies matching simple monic roots.

\begin{proposition}[Sharp root approximation at every quadratic integer]
\label{prop:all-quadratic-roots}
Let \(\nu\ge2\) and \(0\le a<2\sqrt\nu\) be integers, and let \(q=q_{\nu,a}\).
Every root \(c\) of a nonzero integer polynomial of degree \(d\ge1\)
and height at most \(\nu-1\) satisfies
\[
 |c-q|\ge
 \frac{\sqrt\nu-1}{(\sqrt\nu+1)\nu^{d/2}-\sqrt\nu}.
\]
For every sufficiently large \(d\), there is a monic integer polynomial
of degree \(d\) and height at most \(\nu-1\) with a simple root \(c_d\)
such that \(|c_d-q|\asymp_q\nu^{-d/2}\).
More precisely, if \(a\le\nu-1\), then one may choose
\[
 c_d-q=-\frac{q^2+1}{2q-a}\,w_dq^{-d}
          +O_q(d\nu^{-d}),
 \qquad
 w_d=\begin{cases}
 1,&d\equiv0\pmod4,\\
 q-a,&d\equiv1\pmod4,\\
 -1,&d\equiv2\pmod4,\\
 a-q,&d\equiv3\pmod4.
 \end{cases}
\]
For the remaining pairs \((\nu,a)=(2,2),(3,3)\), one may choose
\[
 c_d-q=\frac{q^{1-d}}{2q-a}+O_q(d\nu^{-d}).
\]
The separation and approximation conclusions therefore hold at every
expanding non-real quadratic integer, by conjugation and negation.
\end{proposition}

\begin{proof}
Put \(\rho=\sqrt\nu\). If \(G\ne0\) is an integer polynomial of height
at most \(\nu-1\), then \(G(q)\ne0\) by \cref{lem:nonvanishing}, with
\(n=\nu\). Write \(G(q)=A+Bq\), where \(A,B\in\Z\). Its squared modulus
\(A^2+aAB+\nu B^2\) is a positive integer, so \(|G(q)|\ge1\).

Let \(G(c)=0\), \(\deg G=d\), and \(t=|c-q|\). The asserted lower
bound is smaller than \(\rho-1\), so it suffices to consider
\(t<\rho-1\). In this case \(|c|>1\). Write
\(G(z)=\gamma_0z^d+\cdots+\gamma_d\), and define its Horner prefixes by
\(h_0=\gamma_0\) and \(h_j(z)=zh_{j-1}(z)+\gamma_j\).
Since \(G(c)=0\), for \(0\le j<d\),
\[
 h_j(c)=-\sum_{i=1}^{d-j}\gamma_{j+i}c^{-i},
 \qquad
 |h_j(c)|\le\frac{\nu-1}{|c|-1}.
\]
The identity
\[
 h_j(q)-h_j(c)
 =q\bigl(h_{j-1}(q)-h_{j-1}(c)\bigr)+(q-c)h_{j-1}(c)
\]
therefore gives
\[
 1\le|G(q)|
 \le t\frac{\nu-1}{\rho-1-t}\frac{\rho^d-1}{\rho-1}.
\]
Solving for \(t\) proves the lower bound.

Suppose first that \(a\le\nu-1\). The periodic digit sequence
\(\varepsilon=(a,1-\nu,-a,\nu-1)^\infty\) takes values in
\(D_\nu\), and
\[
 P_d(z)=z^d-\sum_{j=1}^d\varepsilon_jz^{d-j}
\]
is monic of degree \(d\) and height at most \(\nu-1\). Set
\[
 f(z)=1-\sum_{j\ge1}\varepsilon_jz^{-j}
      =\frac{z^2-az+\nu}{z^2+1},\qquad
 g_\ell(z)=\sum_{j\ge1}\varepsilon_{\ell+j}z^{-j}.
\]
Then \(z^{-d}P_d(z)=f(z)+z^{-d}g_{d\bmod4}(z)\).
The four values \(g_\ell(q)\) are respectively
\(1,q-a,-1,a-q\), and
\(f'(q)=(2q-a)/(q^2+1)\ne0\).

The only pairs with \(a>\nu-1\) are \((2,2)\) and \((3,3)\).
For either pair, use instead the eventually constant digits
\(\varepsilon=(a-1,-1,-1,\ldots)\). They again belong to \(D_\nu\),
and their truncations give
\[
 P_d(z)=z^d-(a-1)z^{d-1}+\sum_{j=0}^{d-2}z^j,
 \qquad
 z^{-d}P_d(z)
 =\frac{z^2-az+\nu}{z(z-1)}-\frac{z^{-d}}{z-1}
 \quad(d\ge2).
\]
Thus in this case take
\(f(z)=(z^2-az+\nu)/(z(z-1))\) and \(g(z)=-1/(z-1)\).
Here \(f'(q)=(2q-a)/(q(q-1))\ne0\), and
\(-g(q)/f'(q)=q/(2q-a)\).

In both constructions there are finitely many analytic tail functions
\(g\) near \(q\), with \(g(q)\ne0\). Uniformly for
\(|t|\le R\rho^{-d}\), for any fixed \(R>0\),
\[
 f(q+t)+(q+t)^{-d}g(q+t)
 =f'(q)t+q^{-d}g(q)+O_q(d\rho^{-2d}).
\]
Choose \(R>2\max_g|g(q)|/|f'(q)|\).
On \(|t|=R\rho^{-d}\), Rouch\'e's theorem gives exactly one zero,
counted with multiplicity, for all sufficiently large \(d\).
This zero is simple and satisfies
\[
 c_d-q=-\frac{g(q)}{f'(q)}q^{-d}+O_q(d\nu^{-d}),
\]
which proves both formulas. All leading constants are nonzero.
Finally, integer polynomials are preserved by conjugation, and replacing
\(P_d(z)\) by \((-1)^dP_d(-z)\) preserves degree, height and monicity.
\end{proof}

% fig:capture compares the tiling level with the level below it; it closes
% this section on a page of its own, and the next section starts after it.
\begin{figure}[tbp]
  \centering
  \includegraphics[width=\linewidth]{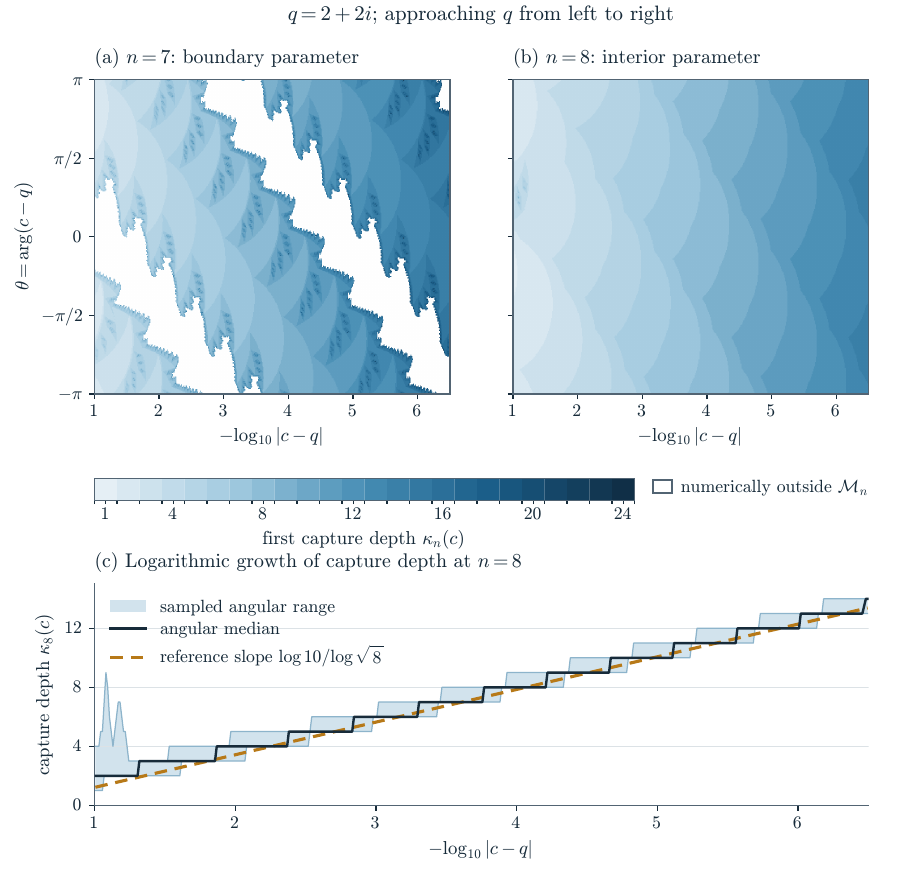}
  \caption{Capture near \(q=q_{8,4}=2+2i\). (a), (b) First capture depth
  \(\kappa_n(c)\) at \(c=q+re^{i\theta}\),
  \(10^{-6.5}\le r\le10^{-1}\); the horizontal coordinate
  \(-\log_{10}r\) increases towards \(q\). White denotes parameters classified
  numerically as outside \(\calM_n\). At \(n=7\), \(q\) lies on
  \(\partial\calM_7\) (\cref{thm:B}), whereas at \(n=8\) it is an isolated
  uncaptured interior point and every sufficiently close parameter is captured
  (\cref{thm:C}). (c) Minimum and maximum capture depths (shaded band) and median
  (dark line) over the \(360\) sampled angles at each of the \(440\) radii in
  panel~(b). Every sample in that panel is captured. The dashed reference line
  has slope \(\log10/\log\sqrt8\), as predicted by \cref{thm:C}(ii), and fixed
  vertical offset \(-1\). These binary64 computations illustrate the theorems;
  they are not used in the proofs.}
  \label{fig:capture}
\end{figure}
\FloatBarrier

% ---------------------------------------------------------------------------
\section{Below the tiling level}\label{sec:boundary}

\subsection{A transfer principle}
\begin{theorem}\label{thm:transfer}
Let \(n\ge2\) and \(|q|>1\), and suppose that \(1\) has exactly one address
\(\mathbf b\) in \(\Delta_q\), and that \(\mathbf b\) is eventually periodic.  If
some state \(s=T_{b_1\cdots b_j,q}(1)\) of the periodic part lies on
\(\partial\Delta_q\), there exist \(\alpha>0\) and \(r_0>0\) such that every
\(B(q,r)\), \(0<r<r_0\), contains a closed disk of radius \(\alpha r\) disjoint
from \(\calM_n\). In particular \(q\in\partial\calM_n\).
\end{theorem}

\begin{proof}
Let \(s_j=T_{b_1\cdots b_j,q}(1)\). For \(\varepsilon\ne b_{j+1}\), the
point \(qs_j-\varepsilon\) lies outside \(\Delta_q\), by uniqueness of the
address. These points form a finite set by eventual periodicity; let
\(\delta>0\) be its distance to \(\Delta_q\). Choose \(z\notin\Delta_q\)
with \(0<|z-s|<\delta/4\) and put \(B=2|s-z|\), \(d=\dist(z,\Delta_q)>0\).
Take an arithmetic progression of indices \(k\) with \(s_k=s\), of step \(m\).
Use \(p,r_k,e^{i\theta_k}\) from \cref{lem:address} for this value of \(B\),
and choose \(\xi_k\) with \(B e^{i\theta_k}\xi_k^p=s-z\). Then
\(|\xi_k|=2^{-1/p}<1\). Fix \(e>0\) with
\(e<1-2^{-1/p}\) and \(Bp e<d/4\).

Write \(c=q+r_k\xi\), where \(|\xi-\xi_k|\le e\). At step \(k\), the orbit
following \(\mathbf b\) is within \(Bp e+O(kr_k)\) of \(z\), since
\(|\xi^p-\xi_k^p|\le p|\xi-\xi_k|\). If instead the first different digit
is \(\varepsilon\) at step \(j+1\le k\), the corresponding iterate equals
\[
 qs_j-\varepsilon - B e^{i\theta_k}q^{j+1-k}\xi^p + O(kr_k)
\]
by \cref{lem:address}, uniformly in \(j,\varepsilon,\xi\). Its distance
from \(qs_j-\varepsilon\) is at most \(B+O(kr_k)\). Since \(B<\delta/2\)
and \(d_{\mathrm H}(\Delta_c,\Delta_q)=O(r_k)\) by \eqref{eq:hausdorff},
for all large \(k\) either alternative produces an iterate outside
\(\Delta_c\). Thus \(1\) has no address at any such \(c\), and
\(\overline B(q+r_k\xi_k,e r_k)\subset B(q,r_k)\setminus\calM_n\).
Consecutive radii on the progression have ratio \(|q|^{-m/p}\), so these
disks give the conclusion for every small radius with
\(\alpha=e|q|^{-m/p}\). Finally, \(1\in\Delta_q\) gives \(q\in\calM_n\).
\end{proof}

\subsection{The fixed state}
Let \(\nu\ge5\), \(3\le a\le\nu-2\), \(a^2<4\nu\), \(q=q_{\nu,a}\) and
\(n=\nu-1\).  By \cref{prop:below}, \(1\) has the unique address
\((a-1,(d_*)^\infty)\), \(d_*=a-\nu-1\in D_n\), and its periodic state is the
fixed point \(s=q-a+1\) of \(T_{d_*}\).  By \cref{lem:lattice},
\(\ell_1(s)=1\) and \(\ell_2(s)=a-\nu\), and \(T_{d_*}(s+\xi)=s+q\xi\) for every
\(\xi\).  For \(\xi\in\C\) and \(k\in\Z\) put \(t_k(\xi)=\ell_1(q^k\xi)\); by
\eqref{eq:step}, \(\ell_2(q^k\xi)=t_{k+1}(\xi)\) and
\begin{equation}\label{eq:recurrence}
 t_{k+1}=a\,t_k-\nu\,t_{k-1}\qquad(k\in\Z).
\end{equation}

\begin{proposition}\label{prop:fixed-state}
Let \(\vartheta=\vartheta_{\nu-1}(q)\) and \(M=2-\vartheta\).  If
\begin{equation}\label{eq:theta-condition}
 M>\beta(\nu,a):=\frac{a(a-2)}{a^2+(a-1)\nu+1},
\end{equation}
then \(s\in\partial\Delta_q\).
\end{proposition}

\begin{proof}
\emph{Step~1: near \(s\) only the digit \(d_*\) is possible.} Let
\(t_1(\xi)>-M\) and \(t_2(\xi)<M\), and let \(\varepsilon\in D_n\) satisfy
\(T_\varepsilon(s+\xi)\in\calE_q\).  Put \(j=d_*-\varepsilon\in\Z\).  Then
\(T_\varepsilon(s+\xi)=s+q\xi+j\), so
\(\ell_1=1+t_1(\xi)+j\) and \(\ell_2=a-\nu+t_2(\xi)+ja\) at this point.  If
\(j\ge1\), then \(\ell_1>2-M=\vartheta\); if \(j\le-1\), then
\(\ell_2<-\nu+M=-(n-1+\vartheta)\).  Both contradict membership in \(\calE_q\),
so \(\varepsilon=d_*\).

\emph{Step~2: propagation.} Let \(\omega\) satisfy \(t_k(\omega)>-M\) for all
\(k\le0\) and \(t_k(\omega)<M\) for all \(k\le1\), and suppose that
\(s+\omega\notin\Delta_q\).  If \(s+q^{-m}\omega\in\Delta_q\) for some \(m\ge1\),
take \(m\) minimal.  Some digit sends \(s+q^{-m}\omega\) into
\(\Delta_q\subset\calE_q\); since \(t_1(q^{-m}\omega)=t_{1-m}(\omega)>-M\) and
\(t_2(q^{-m}\omega)=t_{2-m}(\omega)<M\), Step~1 shows that this digit is
\(d_*\), so \(s+q^{1-m}\omega\in\Delta_q\), contradicting minimality or
\(s+\omega\notin\Delta_q\).  Hence \(s+q^{-m}\omega\notin\Delta_q\) for all
\(m\ge0\), and \(s\in\partial\Delta_q\).

\emph{Step~3: an exterior point.} Let \(0<\delta<M\), and let \(\omega\) be
determined by \(t_0(\omega)=-(M-\delta)\) and \(t_{-1}(\omega)=M-\delta\) (these
are the coordinates \(\ell_2\) and \(\ell_1\) of \(q^{-1}\omega\)).  By
\eqref{eq:recurrence}, \(t_1(\omega)=-(\nu+a)(M-\delta)<M\), and an induction
gives \(t_{-m}=\nu^{1-m}(p_mt_{-1}-p_{m-1}t_0)\), that is,
\[
 t_{-m}(\omega)=(M-\delta)\,\nu^{1-m}(p_m+p_{m-1})\qquad(m\ge1).
\]
Here \(|p_m+p_{m-1}|\le\nu^{m-1}\): for \(m=1,2,3\) this reads \(1\le1\),
\(a+1\le\nu\) and \(|a^2+a-\nu|\le\nu^2\) (recall \(a^2<4\nu\) and \(\nu\ge5\)), and for \(m\ge4\) it follows from
\(|p_k|\le k\nu^{(k-1)/2}\) and \(2m-1\le5^{(m-1)/2}\le\nu^{(m-1)/2}\).  So
\(|t_k(\omega)|<M\) for all \(k\le0\), and \(\omega\) satisfies the hypotheses of
Step~2 on the sequence \((t_k)\).

It remains to show that \(s+\omega\notin\Delta_q\); we show that no branch sends
it into \(\calE_q\).  A branch with digit \(\varepsilon=d_*-j\) sends \(s+\omega\)
to \(w'=s+q\omega+j\), and \(\varepsilon\ge-(n-1)\) gives \(j\le a-3\).  Then
\(\ell_1(w')=1+t_1(\omega)+j\le a-2-(\nu+a)(M-\delta)\), and by \eqref{eq:step},
\(\ell_2(w')=a\,\ell_1(w')-\nu\,\ell_1(s+\omega)\) with
\(\ell_1(s+\omega)=1+t_0(\omega)=\vartheta-1+\delta\).  If \(w'\in\calE_q\), then
\(\ell_2(w')\ge-(\nu-2+\vartheta)\) gives
\(a\,\ell_1(w')\ge-(\nu-1)M+\nu\delta\), and therefore
\[
 a(a-2)\ge M\bigl(a^2+(a-1)\nu+1\bigr)-\delta\bigl(a(\nu+a)-\nu\bigr).
\]
By \eqref{eq:theta-condition} this fails for small \(\delta>0\).  Hence
\(s+\omega\notin\Delta_q\), and Step~2 completes the proof.
\end{proof}

\begin{lemma}\label{lem:theta-check}
Inequality \eqref{eq:theta-condition} holds for all integers \(\nu\ge5\) and
\(3\le a\le\nu-2\) with \(a^2<4\nu\).
\end{lemma}

\begin{proof}
Since \(\beta(\nu,a)<a(a-2)/((a-1)\nu)<a/\nu<2/\sqrt\nu\), and
\(\vartheta\le(\nu-2)/(\sqrt\nu-1)^2\) by \eqref{eq:theta-bound}, it suffices
that \((x^2-2)/(x-1)^2<2-2/x\) for \(x=\sqrt\nu\), that is,
\(x^3-6x^2+8x-2>0\).  This holds for \(x\ge4.3\), hence for \(\nu\ge19\).  For
\(5\le\nu\le18\) there are \(56\) pairs \((\nu,a)\).  For each, we bound
\eqref{eq:theta-series} by its first five terms plus
\((\nu-2)\sum_{k\ge6}k\nu^{-(k+1)/2}\), using \(|p_k|\le k\nu^{(k-1)/2}\), and
compare with \(2-\beta(\nu,a)\) in exact rational arithmetic, with a rational
lower bound for \(\sqrt\nu\).  The inequality holds in all \(56\) cases.  The
smallest margin occurs at \((\nu,a)=(7,5)\), where
\(\vartheta_6(q_{7,5})<1.705<31/18=2-\beta(7,5)\).
\end{proof}

\subsection{Proof of \texorpdfstring{\cref{thm:B}}{Theorem B}}
By \cref{thm:A}, \(q\notin\calM_n\) for \(n<n_0\) and \(q\in\calM_n\) for
\(n\ge n_0\).  By \cref{thm:C}(ii) with \(n=\nu\), \(q\in\interior(\calM_\nu)\),
hence \(q\in\interior(\calM_n)\) for \(n\ge\nu\).  If \(n_0\le n<\nu\), then
\(a\ge3\), since \(n_0=\nu\) when \(a\le2\).  By \cref{prop:fixed-state} and
\cref{lem:theta-check}, \(s\in\partial\Delta_q\) at level \(\nu-1\), where the
address of \(1\) is unique (\cref{prop:below}); so \cref{thm:transfer} gives
\(q\in\partial\calM_{\nu-1}\).  Since
\(\interior(\calM_n)\subset\interior(\calM_{\nu-1})\), we get
\(q\in\partial\calM_n\). Moreover, the exterior disks supplied by
\cref{thm:transfer} for \(\calM_{\nu-1}\) also miss \(\calM_n\) at every
level \(n_0\le n<\nu\) below the tiling level. Whenever \(q\in\calX_n\),
\cref{thm:D} supplies, in the same small disk about \(q\), a second disk of
proportional radius inside \(\Thetafin(n)\). The address statement is
\cref{prop:below}, and the assertion on \(\calR_n\) is
\cref{lem:nonvanishing,prop:capture}. \qed

\begin{remark}[Trace zero]\label{rem:trace-zero}
For \(c=iy\) with \(y>1\), \(\Imag(c^{-k})\) vanishes for even \(k\) and equals
\(\pm y^{-k}\) for odd \(k\), so \(\vartheta_n(iy)=(n-1)/(y^2-1)\).  If
\(y^2>n\), then \(\vartheta_n(iy)<1=\ell_1(1)\), so \(1\notin\calE_{iy}\) and
\(iy\notin\calM_n\).  Since \(i\sqrt\nu\in\calM_\nu\) by \cref{lem:witness}(a),
\(i\sqrt\nu\in\partial\calM_\nu\).  By \cref{thm:A} and
\cref{prop:imported}(b), \(i\sqrt\nu\notin\calM_n\) for \(n<\nu\), and for
\(n\ge\nu+1\) it is a captured root, hence an interior point.
\end{remark}

\Cref{fig:capture} contrasts the two sides of the tiling level for
\(q=2+2i\): at \(n=7\) the parameter lies on \(\partial\calM_7\), and at \(n=8\) it
is an isolated uncaptured interior point. At \(n=7\), the address of \(1\)
ends at a fixed point. Thus \cref{lem:address} explains the approximate
repetition under \((\log r,\theta)\mapsto
(\log r-\log|q|,\theta-\arg q)\) visible in the boundary pattern.

% ---------------------------------------------------------------------------
\section{Porosity of the uncaptured set}\label{sec:porosity}

The holes of \cref{thm:D} are capture disks at the scales \(|c_0|^{-k/p}\)
produced by \cref{lem:address}; \cref{fig:capture}(a) shows them near the
boundary point \(q_{8,4}\) of \(\calM_7\).

\begin{proposition}\label{prop:holes}
Let \(n\ge2\), and let \(K'\subset\calX_n\setminus\R\) be a compact
neighbourhood of a compact set \(K\).  Put \(\rho_-=\min_{K'}|c|\),
\(\rho_+=\max_{K'}|c|\), \(R_E=(n-1)/(\rho_--1)\), and
\[
 r_C=\min_{c=x+iy\in K'}\min\Bigl\{\frac{(n-\frac12)|y|}{|c|^2},\
 \frac{(n-\frac12-|x|)|y|}{|c|^3}\Bigr\}>0.
\]
There is an integer \(P\ge1\) such that, for every \(c_0\in\calM_n\cap K\) and
every address \(\mathbf b\) of \(1\) at \(c_0\), the function \(F\) of
\cref{lem:address} has a zero of order \(p\le P\) at \(c_0\).  Put
\(\beta_0=\min\{r_C/(4R_E),\frac14\}\) and
\(\varepsilon_0=\min\{\beta_0/P,1-2^{-1/P}\}\).  For each such \(c_0\) and address there is \(\varrho>0\) such
that, for all sufficiently large \(k\) (depending on \(c_0\) and the address), the disk \(B(c_0,r_k)\) with
\(r_k=\varrho|c_0|^{-k/p}\) contains an open disk of radius
\(\varepsilon_0r_k\) contained in \(\Theta_k(n)\).
\end{proposition}

\begin{proof}
For \(c\in K'\) we have \(|\ell_1(w)|\le|c||w|/|y|\) and
\(|\ell_2(w)|\le|c|^2|w|/|y|\), so \eqref{eq:trap} gives
\(B(0,r_C)\subset Q(c)\); and \(|s_j(c)|\le R_E\) by \eqref{eq:hausdorff}.

\emph{Order bound.} Let \(t=\rho_-^{-1}\) and \(T=(1+t)/2\).  The function
\(f(z)=\sum_jb_jz^j-1\) satisfies \(F(c)=f(1/c)\), \(f(0)=-1\) and
\(|f|\le1+(n-1)T/(1-T)\) on \(|z|\le T\).  By Jensen's formula, the number of
zeros of \(f\) in \(|z|\le t\), counted with multiplicity, is at most
\(P:=\lfloor\log(1+(n-1)T/(1-T))/\log(T/t)\rfloor\), which depends only on
\(n\) and \(K'\); and \(1/c_0\) is such a zero.

\emph{Holes.} Apply \cref{lem:address} with \(q=c_0\) and \(B=2R_E\):
uniformly for \(|\xi|\le1\),
\[
 T_{b_1\cdots b_k,\,c_0+r_k\xi}(1)=s_k(c_0)-2R_Ee^{i\theta_k}\xi^p+o(1),
 \qquad r_k=\Bigl(\frac{2R_E}{|A||c_0|^k}\Bigr)^{1/p}.
\]
Choose \(\xi_k\) with \(\xi_k^p=e^{-i\theta_k}s_k(c_0)/(2R_E)\); then
\(|\xi_k|\le2^{-1/p}\).  If \(|\xi-\xi_k|<\varepsilon_0\), then \(|\xi|<1\) and
\(|\xi^p-\xi_k^p|\le p|\xi-\xi_k|<\beta_0\), so the displayed iterate has
modulus less than \(2R_E\beta_0+o(1)<r_C\) for large \(k\) and lies in
\(Q(c_0+r_k\xi)\).  Hence \(B(c_0+r_k\xi_k,\varepsilon_0r_k)\subset
B(c_0,r_k)\cap\Theta_k(n)\), which is the claim with
\(\varrho=(2R_E/|A|)^{1/p}\).
\end{proof}

\begin{proof}[Proof of \cref{thm:D}]
Let \(c_0\in\Upsilon_n\cap K\) and let \(r>0\) be small.  With the notation of
\cref{prop:holes}, choose \(k\) with \(r_k\le r<r_{k-1}\).  Since
\(r_{k-1}/r_k=|c_0|^{1/p}\le\rho_+\), the disk \(B(c_0,r)\) contains a closed
disk of radius \(\alpha_Kr\), \(\alpha_K=\varepsilon_0/(2\rho_+)\), contained in
\(\Theta_k(n)\subset\Thetafin(n)\), which is disjoint from \(\Upsilon_n\).
This gives \(\por(\Upsilon_n,c_0)\ge\alpha_K\).  By~\cite[Theorem~4.7]{JarvenpaaEtAl2010Porosity}, applied with Lebesgue measure on
\(\C\), a set whose lower porosity is at least \(\alpha\) at each of its points
has packing dimension at most \(2-c\alpha^2\) for an absolute constant
\(c>0\); this gives \(\delta_K\), and \(\dimH\le\dimP\).  Partitioning \(\Upsilon_n\cap K\) according to the least
\(j\) such that the hole condition holds for all \(r<1/j\), and exhausting
\(\calX_n\setminus\R\) by compact sets, shows that \(\Upsilon_n\) is
\(\sigma\)-uniformly porous; such sets have zero area by the Lebesgue density
theorem.

Let \(n\ge20\) and let \(K\subset\C\setminus(\Dbar\cup\R)\) be compact.  By
\cref{prop:imported}(c) and (b), \(\partial\calM_n\cap K\) is a compact subset
of \(\calX_n\setminus\R\) contained in \(\Upsilon_n\).  The holes provided for
\(K''=\partial\calM_n\cap K\) lie in \(\Thetafin(n)\subset\interior(\calM_n)\),
so they miss \(\partial\calM_n\), and the previous paragraph applies to
\(\partial\calM_n\cap K\). The remaining non-real boundary points lie on the
unit circle, which is uniformly porous.
\end{proof}

% ---------------------------------------------------------------------------
\section{Self-similar measures}\label{sec:measures}

In this section \(q\) is a non-real quadratic integer with minimal polynomial
\(X^2-aX+\nu\) and \(\nu\ge2\), so that \(q\overline q=\nu\), \(q+\overline q=a\) and
\(|q|=\sqrt\nu\), and \(\Lambda=\Z[q]=\Z+\Z q\); thus \(\Lambda\) is a lattice
in \(\C\) and \(q\Lambda\subset\Lambda\).  For \(n\ge2\) let \(\mu'_n\) be the
law of \(\sum_{k\ge0}d_kq^{-k}\), with \(d_k\) independent and uniform in
\(\{0,1,\ldots,n-1\}\).  It is the self-similar measure with equal weights of
the maps \(g_d(z)=d+z/q\), \(0\le d<n\), whose attractor we denote by
\(E'_n\).  The similarity \(z\mapsto2z-(n-1)q/(q-1)\) maps \(E'_n\) onto
\(E(q,n)\) and \(\mu'_n\) onto \(\mu_{q,n}\), and conjugates \(g_d\) to
\(z\mapsto2d-n+1+z/q\).  The qualitative assertions of \cref{thm:F} are invariant under
similarities, so we prove them for \(E'_n\) and \(\mu'_n\); the density bound
is proved in the original normalization.

\begin{lemma}\label{lem:residues}
The inclusion \(\Z\subset\Lambda\) induces an isomorphism
\(\Z/\nu\Z\to\Lambda/q\Lambda\).  For every \(K\ge1\), the \(\nu^K\) sums
\(\sum_{k=0}^{K-1}d_kq^k\) with \(0\le d_k<\nu\) represent each class of
\(\Lambda/q^K\Lambda\) exactly once.
\end{lemma}

\begin{proof}
We have \(\Lambda/q\Lambda\cong\Z[X]/(X^2-aX+\nu,X)=\Z[X]/(X,\nu)\cong\Z/\nu\Z\),
and the composite map \(\Z\to\Lambda/q\Lambda\) is reduction modulo \(\nu\).
If two such sums with digit strings \(d\ne\tilde d\) are congruent modulo
\(q^K\Lambda\), let \(k_0\) be the least index with \(d_{k_0}\ne\tilde d_{k_0}\).
Cancelling \(q^{k_0}\) in the integral domain \(\Lambda\) gives
\(d_{k_0}-\tilde d_{k_0}\in q\Lambda\cap\Z=\nu\Z\), which is impossible since
\(0<|d_{k_0}-\tilde d_{k_0}|<\nu\).  As \(\Lambda/q^K\Lambda\) has \(|q^K|^2=\nu^K\)
elements, the sums exhaust it.
\end{proof}

\begin{proof}[Proof of \cref{thm:F}\textup{(i)} and \textup{(ii)}]
(i) Let \(T=E'_\nu\).  By \cref{lem:residues} the digits \(0,\ldots,\nu-1\) form
a complete set of residues modulo \(q\Lambda\), so \(T\) has non-empty interior
and is the closure of its interior~\cite{Bandt1991,LagariasWang1996Adv}, as in
the first paragraph of the proof of \cref{prop:tile}, where the tiling is proved for the full trace range.  As \(T=\bigcup_{d<\nu}g_d(T)\) and
\(\area g_d(T)=\area T/\nu\), the pieces overlap in null sets.  Hence
\(U=\interior T\) satisfies \(g_d(U)\subset U\), and the open sets \(g_d(U)\),
\(0\le d<\nu\), are pairwise disjoint, since open sets that meet in a null set
are disjoint.  For \(n\le\nu\) the maps \(g_d\), \(0\le d<n\), therefore satisfy
the open set condition, with contraction ratio \(\nu^{-1/2}\), and Hutchinson's
theorem~\cite{Hutchinson1981} gives the assertions of (i), with
\(n\nu^{-s/2}=1\); for \(n=\nu\) we have \(s=2\), and \(\mathcal H^2\) is a
multiple of Lebesgue measure.  For \(n\ge\nu\), \(E'_n\) contains \(T\); for
\(E(q,n)\) this is the translate of the tile mentioned after \cref{thm:F}.

(ii) In the original symmetric normalization both digit decompositions
\(A_{m\nu}=A_\nu+\nu A_m=A_m+m A_\nu\) are unique. With
\(D_r(z)=rz\) and \(\mu_{q,1}=\delta_0\), independence gives
\begin{equation}\label{eq:measure-convolution}
 \mu_{q,m\nu}
 =\mu_{q,\nu}*(D_\nu)_*\mu_{q,m}
 =\mu_{q,m}*(D_m)_*\mu_{q,\nu}.
\end{equation}
The last factor has density bounded by
\(1/(m^2\area E(q,\nu))\), so convolution with a probability measure
gives the asserted bound. The area formula follows from
\cref{prop:tile}(a), using reflection and conjugation for negative traces.

If \(n=m\nu^2\), the first identity applied twice expresses \(\mu_{q,n}\)
as the convolution of two compactly supported bounded densities and a
probability measure. For \(f,g\in L^1\cap L^\infty\), translation continuity
in \(L^1\) gives
\[
 \|(\tau_hf-f)*g\|_\infty
 \le\|\tau_hf-f\|_1\|g\|_\infty\longrightarrow0,
 \qquad \tau_hf(x)=f(x-h).
\]
Thus \(f*g\) is uniformly continuous, and convolution with a probability
measure preserves this property.
\end{proof}

For a finite measure \(\mu\) on \(\C\) put
\(\widehat\mu(\xi)=\int e^{2\pi i\Real(\xi z)}\,d\mu(z)\), \(\xi\in\C\).  Since
\((\xi,z)\mapsto\Real(\xi z)\) is a non-degenerate real bilinear form on
\(\C=\R^2\), the Riemann--Lebesgue lemma applies.  Let
\(\phi_n(t)=\frac1n\sum_{d=0}^{n-1}e^{2\pi idt}\); thus \(\phi_n(t)=0\) exactly
when \(t\in\frac1n\Z\setminus\Z\), and, by independence of the digits,
\begin{equation}\label{eq:fourier-product}
 \widehat{\mu'_n}(\xi)=\prod_{k\ge0}\phi_n\bigl(\Real(\xi q^{-k})\bigr).
\end{equation}
Let \(\Lambda^*=\{\zeta\in\C:\Real(\zeta w)\in\Z\text{ for all }w\in\Lambda\}\)
be the dual lattice.

\begin{lemma}\label{lem:dual}
For \(\zeta\in\Lambda^*\) put \(s_j=\Real(\zeta\overline q^{\,j})\), \(j\ge0\).
Then \(s_j\in\Z\), \(s_{j+2}=as_{j+1}-\nu s_j\), \(\Real(\zeta q^{-j})=s_j/\nu^j\),
and
\begin{equation}\label{eq:invariance}
 \widehat{\mu'_n}(\zeta q^K)=\prod_{j\ge1}\phi_n(s_j/\nu^j)\qquad(K\ge0).
\end{equation}
Every pair \((s_0,s_1)\in\Z^2\) arises from exactly one \(\zeta\in\Lambda^*\).
\end{lemma}

\begin{proof}
Since \(\overline q=a-q\in\Lambda\), we have \(\overline q^{\,j}\in\Lambda\) and
\(s_j\in\Z\); the recurrence follows from \(\overline q^{\,2}=a\overline q-\nu\),
and \(\Real(\zeta q^{-j})=s_j/\nu^j\) from \(q^{-1}=\overline q/\nu\).  In
\eqref{eq:fourier-product} with \(\xi=\zeta q^K\), the factors with \(k\le K\)
equal \(1\), because \(q^{K-k}\in\Lambda\), and the factor with \(k=K+j\) is
\(\phi_n(s_j/\nu^j)\).  Finally, \(\zeta\mapsto(\Real\zeta,\Real(\zeta q))\) is a
bijection \(\Lambda^*\to\Z^2\), and \(\Real(\zeta\overline q)=a\Real\zeta-\Real(\zeta q)\).
\end{proof}

\begin{lemma}\label{lem:pure}
The measure \(\mu'_n\) is either absolutely continuous or singular.
\end{lemma}

\begin{proof}
Write \(\mu'_n=\mu_a+\mu_s\) with \(\mu_a\) absolutely continuous and
\(\mu_s\) singular.  Similarities preserve both classes, so
\(\frac1n\sum_d(g_d)_*\mu_a\) and \(\frac1n\sum_d(g_d)_*\mu_s\) are the
absolutely continuous and singular parts of
\(\frac1n\sum_d(g_d)_*\mu'_n=\mu'_n\).  Hence
\(\mu_a=\frac1n\sum_d(g_d)_*\mu_a\), and if \(\mu_a\ne0\), then
\(\mu_a/\mu_a(\C)\) is a self-similar probability measure for the weights
\(1/n\), so it equals \(\mu'_n\) by uniqueness, and \(\mu_s=0\).
\end{proof}

\subsection{The divisibility obstruction}
\begin{lemma}[Divisibility from a torus projection]\label{lem:torus-denominators}
Let \(A\) be an expanding integral \(d\times d\) matrix with
\(D=|\det A|\). Let \(b_j\) be independent copies of a finitely supported
\(\Z^d\)-valued variable whose probabilities belong to \(N^{-1}\Z\) for a
positive integer \(N\). If the law of \(Y=\sum_{j\ge1}A^{-j}b_j\) projects
to Haar probability on \(\R^d/\Z^d\), then \(D\mid N\).
\end{lemma}

\begin{proof}
Write \(P=[0,1)^d\), let \(\pi\) be the quotient map, and set
\(w_\ell=\Pr(Y\in P+\ell)\) for \(\ell\in\Z^d\). Only finitely many
\(w_\ell\) are nonzero because the support of \(Y\) is bounded. Write
\[
 A^kY=B_k+Y',\qquad B_k=\sum_{j=1}^k A^{k-j}b_j,
\]
where \(Y'\) is independent of \(B_k\) and has the law of \(Y\).
The sets \(\pi(A^{-k}(P+r))\), with \(r\) ranging over representatives of
\(\Z^d/A^k\Z^d\), partition the torus into \(D^k\) translates, each of Haar mass
\(D^{-k}\). Half-open cells assign every point to exactly one translate.
If \(Y'\in P+\ell\), the cell containing \(\pi(Y)\) has index
\(B_k+\ell\bmod A^k\Z^d\). Consequently the mass of the cell indexed by zero
satisfies
\[
 \left(\frac{N}{D}\right)^k
    = \sum_\ell c_{k,\ell} w_\ell,\qquad
 c_{k,\ell}=N^k\Pr\!\left(B_k\equiv-\ell\pmod{A^k\Z^d}\right)\in\Z.
\]
Let \(G\) be the additive group generated by the finitely many nonzero
\(w_\ell\). The subgroup \(G\cap\mathbb Q\) of the finitely generated
abelian group \(G\) is finitely generated. Its elements therefore have a
common denominator. All positive powers of \(N/D\) belong to this subgroup;
a rational number with this property is an integer, as seen by writing it
in lowest terms. Thus \(D\mid N\).
\end{proof}

For comparison, Feng, Lo and Shen identify absolute continuity with Haar
projection in this setting~\cite[Proposition~7.1]{FengLoShen2020}. In their construction,
after blocking \(s\) digits, the transition matrices \(M_i\) are nonnegative
and \(N^s M_i\) are integral for digit probabilities in \(N^{-1}\Z\).
Under absolute continuity the norms \(\|M_i^k\|\) are bounded above and
below by positive multiples of \(D^{-sk}\), by their estimate on cylinder
masses~\cite[proof of Theorem~7.5]{FengLoShen2020}. The spectral radius of \(N^sM_i\) is therefore \((N/D)^s\). This is
a rational algebraic integer by Perron's theorem, which again gives \(D\mid N\).

\begin{proof}[Proof of \cref{thm:F}\textup{(iii)}]
Use the basis \((1,q)\) of \(\Lambda\). Multiplication by \(q\) has integral
matrix \(\left(\begin{smallmatrix}0&-\nu\\1&a\end{smallmatrix}\right)\),
and the uniform digits have denominator \(n\). The projection of
\(Y=\sum_{j\ge1}q^{-j}d_j\) onto \(\C/\Lambda\) is invariant under
multiplication by \(q\), since \(qY\) is an integer digit plus a copy of
\(Y\). When \(\nu\nmid n\), \cref{lem:torus-denominators} shows that its
law differs from Haar probability. By uniqueness of Fourier coefficients
on the torus, some \(\zeta\in\Lambda^*\setminus\{0\}\) has a nonzero
coefficient. Invariance gives the same coefficient at every \(q^K\zeta\).
Adding the independent initial digit \(d_0\) does not change these coefficients,
so \(\widehat{\mu'_n}\) fails to tend to zero. The Riemann--Lebesgue lemma
and \cref{lem:pure} now imply singularity.
\end{proof}

% fig:measures takes a page of its own after the proofs of thm:F(i)--(iii).

\subsection{Explicit Fourier frequencies}
For some parameters one can exhibit the nondecaying frequency directly.
The supplementary note \emph{Arithmetic certificates for non-decaying
Fourier transforms} gives a constructive recurrence argument for every
nondivisible digit count, including real quadratic matrix dilations.
The following formulas also give finite arithmetic checks of the singularity
statement. For a prime \(p\), write \(v_p\) for the \(p\)-adic valuation, with
\(v_p(0)=\infty\).

\begin{proposition}[Explicit frequencies]\label{prop:fourier-frequencies}
If \(\gcd(n,\nu)=1\), every nonzero \(\zeta\in\Lambda^*\) has
\(\widehat{\mu'_n}(\zeta)\ne0\). Suppose a prime \(p\) satisfies
\(v_p(n)<e=v_p(\nu)\) and write \(\alpha=v_p(a)\). For \(2\alpha<e\), the
frequency corresponding to \((s_0,s_1)=(0,1)\) satisfies
\(\widehat{\mu'_n}(\zeta)\ne0\); for \(\alpha>e\), the same holds for
\((s_0,s_1)=(1,1)\).
\end{proposition}

\begin{proof}
Suppose that some \(\zeta\in\Lambda^*\setminus\{0\}\) satisfies
\begin{equation}\label{eq:certificate}
 s_j/\nu^j\notin\tfrac1n\Z\setminus\Z\qquad\text{for every }j\ge1.
\end{equation}
Then no factor in \eqref{eq:invariance} vanishes, and since
\(|s_j/\nu^j|\le|\zeta|\nu^{-j/2}\) and \(|1-\phi_n(t)|\le\pi(n-1)|t|\), the
product converges to a non-zero limit.  So \(|\widehat{\mu'_n}|\) takes the same
positive value at all the points \(\zeta q^K\), whose moduli tend to infinity.
By the Riemann--Lebesgue lemma \(\mu'_n\) is not absolutely continuous, and by
\cref{lem:pure} it is singular.

If \(\gcd(n,\nu)=1\), every \(\zeta\ne0\) satisfies \eqref{eq:certificate}: if
\(ns_j/\nu^j\in\Z\), then \(\nu^j\mid s_j\).  Suppose now that \(p\) is a prime
with \(v_p(n)<e=v_p(\nu)\), and put \(\alpha=v_p(a)\).  It suffices to find
\(\zeta\) with \(s_j\ne0\) and \(v_p(s_j)\le(j-1)e\) for all \(j\ge1\), because
then \(v_p(ns_j/\nu^j)\le v_p(n)-e<0\).  Let \(U_0=0\), \(U_1=1\) and
\(U_{j+2}=aU_{j+1}-\nu U_j\), so that, as one checks by induction,
\begin{equation}\label{eq:lucas}
 U_j=\sum_{0\le i<j/2}\binom{j-1-i}{i}a^{j-1-2i}(-\nu)^i\qquad(j\ge1).
\end{equation}

If \(2\alpha<e\), take \(\zeta\) with \((s_0,s_1)=(0,1)\), so that \(s_j=U_j\).
The term \(i=0\) of \eqref{eq:lucas} is \(a^{j-1}\), of valuation
\((j-1)\alpha\), and the term of index \(i\ge1\) has valuation at least
\((j-1-2i)\alpha+ie=(j-1)\alpha+i(e-2\alpha)>(j-1)\alpha\).  Hence
\(v_p(s_j)=(j-1)\alpha\le(j-1)e\).

If \(\alpha>e\), which includes the case \(a=0\), take \((s_0,s_1)=(1,1)\), so
that \(s_j=U_j-\nu U_{j-1}\) for \(j\ge1\).  By \eqref{eq:lucas}, \(s_j\) is a
sum of terms \(Ca^r\nu^l\) with integers \(C\), where \(r+2l=j-1\) for the terms
coming from \(U_j\) and \(r+2l=j\) for those coming from \(\nu U_{j-1}\); such a
term has valuation at least \(r\alpha+le=\frac{r+2l}2e+r(\alpha-\frac e2)\).  If
\(j\) is odd, the term \((-\nu)^{(j-1)/2}\) of \(U_j\) has valuation
\(\frac{j-1}2e\); the other terms of \(U_j\) have \(r\ge2\), and the terms of
\(\nu U_{j-1}\) have \(r\ge1\) and \(r+2l=j\), so all of them have larger
valuation.  If \(j\) is even, the term \(\nu(-\nu)^{(j-2)/2}\) of \(\nu U_{j-1}\)
has valuation \(\frac j2e\); the other terms of \(\nu U_{j-1}\) have \(r\ge2\),
and the terms of \(U_j\) have \(r\ge1\) and valuation at least
\(\frac{j-1}2e+\alpha-\frac e2=\frac j2e+\alpha-e\), so again all of them have
larger valuation.  Hence \(v_p(s_j)=\lfloor j/2\rfloor e\le(j-1)e\).
\end{proof}

\subsection{Entropy and dimension}
\begin{proof}[Proof of \cref{thm:F}\textup{(iv)}]
Since \(S_{K+L}=S_K+q^KS'_L\), where \(S'_L\) has the law of \(S_L\) and is
independent of \(S_K\), we have \(H(S_{K+L})\le H(S_K)+H(S_L)\); so
\(h_n(q)\) exists and equals \(\inf_KH(S_K)/K\).  Clearly
\(H(S_K)\le K\log n\).  Moreover \(S_K\) lies in \(\Lambda\) and in the disk
of radius \(R_K=(n-1)\nu^{K/2}/(\sqrt\nu-1)\) about \(0\), which contains at
most \(C_q(R_K+1)^2\) points of \(\Lambda\); hence
\(H(S_K)\le K\log\nu+O_{q,n}(1)\) and \(h_n(q)\le\log\nu\).  If \(n\le\nu\), the
\(n^K\) values of \(S_K\) are distinct by \cref{lem:residues}, so
\(H(S_K)=K\log n\).  If \(\nu\mid n\), write \(d_k=d'_k+\nu d''_k\), where \(d'_k\) and
\(d''_k\) are independent and uniform on \(\{0,\ldots,\nu-1\}\) and
\(\{0,\ldots,n/\nu-1\}\), respectively.  By \cref{lem:residues}, \(\sum_kd'_kq^k\) is uniformly
distributed on a set of representatives of \(\Lambda/q^K\Lambda\), and it is
independent of \(\nu\sum_kd''_kq^k\).  So \(S_K\) is uniformly distributed
modulo \(q^K\Lambda\), and \(H(S_K)\ge K\log\nu\).
\end{proof}

\begin{lemma}\label{lem:entropy-dimension-bound}
For every \(K\ge1\),
\[
 \dimH\mu_{q,n}\le \frac{2H(S_K)}{K\log\nu}.
\]
Consequently \(\dimH\mu_{q,n}\le2h_n(q)/\log\nu\).
\end{lemma}

\begin{proof}
It is enough to work with \(\mu'_n\). Fix \(K\), and group the independent
digits into blocks of length \(K\). The block variable
\(B=\sum_{j=0}^{K-1}d_jq^{-j}\) has entropy \(H(S_K)\), by reversal
of the digits and multiplication by \(q^{K-1}\). After equal values of
\(B\) have been merged, \(\mu'_n\) is the image of a Bernoulli measure
on a finite alphabet under the coding map for the similarities
\(z\mapsto B+q^{-K}z\).

Write \(H=H(S_K)\) and fix \(\varepsilon>0\). By the strong law applied
to the negative logarithms of the block probabilities, almost every
block sequence has, for all sufficiently large \(L\), an initial word
of probability at least \(\exp[-L(H+\varepsilon)]\). There are at most
\(\exp[L(H+\varepsilon)]\) such words of length \(L\), and their images
have diameter at most \(\operatorname{diam}(E'_n)|q|^{-KL}\).
For every \(s>(H+\varepsilon)/(K\log|q|)\), the sum of the \(s\)-powers
of these diameters tends to zero. Taking the countable union over
the possible cutoffs \(L_0\), each set being covered at every \(L\ge L_0\),
gives a full-measure set of
Hausdorff dimension at most \((H+\varepsilon)/(K\log|q|)\).
Letting \(\varepsilon\downarrow0\), then taking the infimum over \(K\),
proves the assertions.
\end{proof}

\begin{proof}[Proof of \cref{thm:F}\textup{(v)}]
Put \(\lambda=1/q\) and let \(\rho_n\) be the uniform probability measure on
\(\{0,1,\ldots,n-1\}\).  The primitive minimal polynomial of \(\lambda\) is
\(\nu X^2-aX+1\), so its Mahler measure is \(M_\lambda=\nu\).  Since
\(q\) is an algebraic integer, no finite place is contracting for \(\lambda\);
the contraction space in the sense of Streck is therefore the single complex
Archimedean place, naturally identified with \(\C\).  The associated
self-affine measure is exactly \(\mu'_n\).

The finite random sums used in the definition of Garsia entropy differ from
\(S_K=\sum_{k<K}d_kq^k\) only by reversal of the independent digits and
multiplication by a non-zero scalar.  Hence Streck's entropy
\(h_\lambda(\rho_n)\) equals \(h_n(q)\).  By~\cite[Corollary~1.8]{Streck2026}, maximal entropy
\(h_n(q)=\log M_\lambda=\log\nu\) is equivalent to absolute continuity of
\(\mu'_n\), and also to power Fourier decay. If \(\nu\nmid n\), part \textup{(iii)} and Streck's equivalence give
\(h_n(q)<\log\nu\), so \cref{lem:entropy-dimension-bound} implies
\(\dimH\mu_{q,n}<2\). Conversely, absolute continuity implies Hausdorff
dimension two. This recovers in the present setting the full-dimension
criterion of~\cite[Theorem~7.6]{FengLoShen2020}. Part \textup{(ii)} identifies absolute
continuity with bounded density, while part \textup{(iii)} and the
Riemann--Lebesgue lemma give the equivalence with Fourier decay to zero.
The similarity relating \(\mu'_n\) and \(\mu_{q,n}\) preserves all these
properties. Finally, this strict entropy inequality, together with part
\textup{(iv)}, proves the equality characterization stated there.
\end{proof}

% ---------------------------------------------------------------------------
\subsection{Cyclic integral dilations}\label{sec:matrix-measures}

\begin{proof}[Proof of \cref{cor:measures-matrix}]
We use the Euclidean Fourier pairing
\(\widehat\eta(\xi)=\int e^{2\pi i\langle\xi,x\rangle}\,d\eta(x)\).
For a lattice \(L\), write
\(L^*=\{\zeta\in\R^d:\langle\zeta,\ell\rangle\in\Z
\text{ for every }\ell\in L\}\).
Put \(L=\sum_{j=0}^{d-1}\Z A^jv\). The cyclicity assumption makes
\(L\) a full-rank lattice, and the Cayley--Hamilton theorem gives
\(AL\subset L\). In the displayed basis, \(A\) is the integral companion
matrix of its characteristic polynomial. Thus \(L/AL\) is generated by
the class of \(v\), and has \(\Delta\) elements. In particular,
\(0,v,\ldots,(\Delta-1)v\) form a complete set of residues modulo \(AL\).

The complete-residue tile theorem~\cite{Bandt1991,LagariasWang1996Adv}
gives \(\mathcal L^d(T)>0\). Since
\(T=\bigcup_{j=0}^{\Delta-1}A^{-1}(T+jv)\) and each piece has volume
\(\mathcal L^d(T)/\Delta\), the pieces overlap only in null sets.
Normalized Lebesgue measure on \(T\) therefore satisfies the defining
self-affine measure equation; uniqueness identifies it with
\(\eta_{A,v,\Delta}\).

For \(n=m\Delta\), the unique digit decomposition \(d=u+mw\), with
\(0\le u<m\) and \(0\le w<\Delta\), yields
\[
 \eta_{A,v,m\Delta}
 =\eta_{A,v,m}*(D_m)_*\eta_{A,v,\Delta},
 \qquad D_m(x)=mx,
\]
where \(\eta_{A,v,1}=\delta_0\). This gives the density bound. When
\(\Delta^2\mid n\), a second digit splitting gives two bounded
compactly supported densities as convolution factors. Translation
continuity in \(L^1\), as in the proof of \cref{thm:F}(ii), gives a
continuous representative.

Conversely, the projection of \(\eta_{A,v,n}\) to \(\R^d/L\) is
\(A\)-invariant. If \(\Delta\nmid n\), applying
\cref{lem:torus-denominators} in the basis of \(L\) shows that this
projection is not Haar probability. Hence some
\(\zeta\in L^*\setminus\{0\}\) has
\(\widehat\eta_{A,v,n}(\zeta)\ne0\). Invariance gives
\[
 \widehat\eta_{A,v,n}((A^{\mathsf T})^K\zeta)
 =\widehat\eta_{A,v,n}(\zeta)\qquad(K\ge0).
\]
Because \(A\) is expanding, \(|(A^{\mathsf T})^K\zeta|\to\infty\).
The Fourier transform therefore does not tend to zero. The
Riemann--Lebesgue lemma excludes absolute continuity, and the proof of
\cref{lem:pure}, which applies to invertible affine maps, gives singularity.
\end{proof}

\begin{corollary}\label{cor:expanding-algebraic-entropy}
Let \(\beta\) be an algebraic integer all of whose conjugates have modulus
greater than one, let \(N\) be its absolute norm, and let \(\rho_n\) be uniform on \(\{0,\ldots,n-1\}\),
where \(n\ge2\). Write
\[
 h_{1/\beta}(\rho_n)
 =\lim_{K\to\infty}\frac1K H\!\left(\sum_{k=0}^{K-1}d_k\beta^{-k}\right),
 \qquad d_k\text{ independent with law }\rho_n.
\]
Then
\[
 h_{1/\beta}(\rho_n)=\log N
 \quad\Longleftrightarrow\quad N\mid n.
\]
Equivalently, the associated measure on the contraction space of
\(1/\beta\) is absolutely continuous precisely when \(N\mid n\).
\end{corollary}

\begin{proof}
Let \(d\) be the degree of \(\beta\). Multiplication by \(\beta\) in
the basis \(1,\beta,\ldots,\beta^{d-1}\) is an expanding integral
companion matrix with determinant of absolute value \(N\); the vector
representing \(1\) is cyclic. The Minkowski embedding identifies this
real linear system with multiplication by the conjugates on
\(\R^r\times\C^s\), where \(r+2s=d\).
Since \(\beta\) is an algebraic integer, no finite place is contracting
for \(1/\beta\); thus this product is its entire contraction space.
The measure in \cref{cor:measures-matrix} differs from Streck's measure
only by the invertible multiplication by \(\beta\), which shifts the
series index from \(k=1\) to \(k=0\). Hence it is absolutely continuous
exactly when \(N\mid n\). The Mahler measure of \(1/\beta\) is \(N\),
so~\cite[Corollary~1.8]{Streck2026} gives the entropy equivalence.
\end{proof}

For example, \(\beta=\sqrt[3]{2}\) has absolute norm \(2\) and full
contraction space \(\R\times\C\). On this three-dimensional space the
consecutive-digit measure has bounded density for every even digit count
and is singular for every odd digit count. Its Garsia entropy equals
\(\log2\) exactly in the even case.

\section{Questions}\label{sec:questions}

\begin{question}
Is \(\Upsilon_n\cap\interior(\calM_n)\) countable?  Are its points algebraic
integers, or even complex Pisot numbers, and are they isolated in
\(\Upsilon_n\)?  Is it non-empty for \(n=2\)?  At which of its points does the
capture depth satisfy a logarithmic law as in \cref{thm:C}(ii)?
\end{question}

\begin{question}
Let \(c\in\calM_n\setminus\R\).  If the marked point has a unique address,
must \(c\) lie on \(\partial\calM_n\)?  \Cref{thm:transfer} gives this when the
address is eventually periodic and a periodic state lies on
\(\partial\Delta_c\).
\end{question}

\begin{question}
Is there an analogue of \cref{thm:A,thm:B} for complex Pisot numbers of higher
degree, with a coefficient of the minimal polynomial in the role of the norm?
\end{question}
Here the additional conjugates are contracting, so this question lies
outside the all-conjugates-expanding setting of
\cref{cor:expanding-algebraic-entropy}.

% ---------------------------------------------------------------------------
\section*{Acknowledgements}
This work forms part of the author's doctoral research at the Universitat de
Girona.  The author thanks Joan Salda\~na and David Juher for their guidance
and discussions on collinear fractals, connectedness loci and roots of
bounded-height integer polynomials; Stefano Silvestri for the thesis work~\cite{Silvestri2019Thesis} and exchanges that motivated the binary
construction; and the Centro di Ricerca Matematica Ennio De Giorgi and the
DinAmicI~VI organizers for their hospitality in Pisa in 2019.  The author was
supported by the Spanish Ministerio de Ciencia, Innovaci\'on y Universidades,
project PID2023-146424NB-I00, and by the Universitat de Girona and Banco
Santander Grant Programme for Researchers in Training, IFUdG 2022--2024.

The complex-tree viewpoint developed from the author's 2012--2013 fractal-tree
project in Heidelberg~\cite{Espigule2013Trees}.  The binary construction was
worked out during the DinAmicI~VI visit to the Centro di Ricerca Matematica
Ennio De Giorgi in Pisa in 2019, motivated in part by Silvestri's thesis~\cite{Silvestri2019Thesis} and related discussions.  The higher-arity extension
was developed in September 2023 and subsequently announced in talks and posters~\cite{EspiguleTCD2023,EspiguleBMD2023,EspigulePisaPoster2024,EspiguleGSDUAB2024}.

\section*{Computational software}
Python and C++ programs were used to verify the finite rational inequalities,
recompute threshold tables, test the Fourier certificates, and produce the
figures.  The proofs do not rely on floating-point experiments; the programs
and source data are included with the supplementary material.

\section*{Data availability}
The supplementary material is available with the arXiv version of this
article, as its source and ancillary files. It contains all seven figures and
their generation scripts, the exact rational inequalities used
in \cref{lem:theta-tiling,lem:theta-check}, and independent checks of
thresholds, Fourier certificates, transfer matrices, marked graphs and
root identities. It includes the standalone arithmetic supplement and its
verification program. The frozen numerical outline for \cref{fig:m21}
and the C++ search program and data for \cref{fig:capture} are also supplied.

% \section*{Competing interests}
% The author declares none.

% ---------------------------------------------------------------------------
\raggedbottom


\begin{thebibliography}{99}
\sloppy
\small

\bibitem{Akiyama2021CollinearTiles}
S.~Akiyama, B.~Loridant and J.~M.~Thuswaldner,
Topology of planar self-affine tiles with collinear digit set,
\emph{J. Fractal Geom.} \textbf{8} (2021), no.~1, 53--93,
\doi{10.4171/JFG/98}.

\bibitem{Bandt1991}
C.~Bandt,
Self-similar sets 5. Integer matrices and fractal tilings of \(\R^n\),
\emph{Proc. Amer. Math. Soc.} \textbf{112} (1991), no.~2, 549--562,
\doi{10.1090/S0002-9939-1991-1036982-1}.

\bibitem{Bandt2002}
C.~Bandt,
On the Mandelbrot set for pairs of linear maps,
\emph{Nonlinearity} \textbf{15} (2002), no.~4, 1127--1147,
\doi{10.1088/0951-7715/15/4/309}.

\bibitem{BarnsleyHarrington1985}
M.~F.~Barnsley and A.~N.~Harrington,
A Mandelbrot set for pairs of linear maps,
\emph{Physica D} \textbf{15} (1985), no.~3, 421--432,
\doi{10.1016/S0167-2789(85)80008-7}.

\bibitem{Bousch1992Thesis}
T.~Bousch,
\emph{Sur quelques probl\`emes de dynamique holomorphe},
Doctoral thesis, Universit\'e Paris-Sud, Orsay, 1992.

\bibitem{Bousch1993}
T.~Bousch,
Connexit\'e locale et par chemins h\"old\'eriens pour les syst\`emes
it\'er\'es de fonctions, unpublished manuscript, 1993.

\bibitem{CalegariKochWalker2017}
D.~Calegari, S.~Koch and A.~Walker,
Roots, Schottky semigroups, and a proof of Bandt's conjecture,
\emph{Ergodic Theory Dynam. Systems} \textbf{37} (2017), no.~8, 2487--2555,
\doi{10.1017/etds.2016.17}.

\bibitem{CalegariWalker2026}
D.~Calegari and A.~Walker,
Laminations and external angles for similarity pairs,
preprint (2026), \href{https://arxiv.org/abs/2608.12774}{arXiv:2608.12774}.

\bibitem{Erdos1939}
P.~Erd\H{o}s,
On a family of symmetric Bernoulli convolutions,
\emph{Amer. J. Math.} \textbf{61} (1939), no.~4, 974--976,
\doi{10.2307/2371641}.

\bibitem{Espigule2013Trees}
B.~Espigul\'e Pons,
Unfolding symmetric fractal trees,
in \emph{Proceedings of Bridges 2013: Mathematics, Music, Art, Architecture,
Culture}, Tessellations Publishing, 2013, 295--302,
\url{https://archive.bridgesmathart.org/2013/bridges2013-295.html}.

\bibitem{EspiguleTCD2023}
B.~Espigul\'e,
2-gon complex trees and the internal structure of \(M\),
talk, Topics in Complex Dynamics, Universitat de Barcelona, 20 June 2023.

\bibitem{EspiguleBMD2023}
B.~Espigul\'e,
Zeros of \(\{-1,0,1\}\) power series, connectedness loci and peephole sets,
poster, Barcelona Mathematical Days, Institut d'Estudis Catalans, 2--3
November 2023.

\bibitem{EspigulePisaPoster2024}
B.~Espigul\'e,
Mandelbrot set \(\calM_n\) for collinear fractals \(E(c,n)\), poster,
Parameter Spaces in Complex Dynamics and Related Topics, Centro di Ricerca
Matematica Ennio De Giorgi, Pisa, 27--31 May 2024; joint work with
J.~Salda\~na and D.~Juher.

\bibitem{EspiguleGSDUAB2024}
B.~Espigul\'e,
Mandelbrot set \(\calM_n\) associated to self-affine tiles and zeros of power
series with integer coefficients, International Online GSDUAB Seminar,
10 June 2024; joint work with D.~Juher and J.~Salda\~na.

\bibitem{Espigule2026Holes}
B.~Espigul\'e,
Infinitely many holes in connectedness loci for collinear affine iterated
function systems, preprint (2026),
\href{https://arxiv.org/abs/2606.01467}{arXiv:2606.01467}.

\bibitem{Espigule2026Regular}
B.~Espigul\'e,
Regular closedness off the real axis for root closures of bounded-height
integer polynomials, preprint (2026),
\href{https://arxiv.org/abs/2610.38971}{arXiv:2610.38971}.

\bibitem{Espigule2026RootClosures}
B.~Espigul\'e,
The closure of the nonreal roots of bounded-height polynomials is connected
exactly at pronic heights, preprint (2026),
\href{https://arxiv.org/abs/2611.14517}{arXiv:2611.14517}.

\bibitem{EspiguleJuher2026InteriorLayers}
B.~Espigul\'e and D.~Juher,
Semialgebraic interior layers in root closures of bounded-height integer
polynomials, preprint (2026),
\href{https://arxiv.org/abs/2603.07397}{arXiv:2603.07397}.

\bibitem{EspiguleJuherSaldana2024CollinearFractals}
B.~Espigul\'e, D.~Juher and J.~Salda\~na,
Collinear fractals and Bandt's conjecture,
\emph{Fractal Fract.} \textbf{8} (2024), no.~12, article 725,
\doi{10.3390/fractalfract8120725}.

\bibitem{FengLoShen2020}
D.-J.~Feng, C.-H.~Lo and S.~Shen,
Uniformity of Lyapunov exponents for non-invertible matrices,
\emph{Ergodic Theory Dynam. Systems} \textbf{40} (2020), no.~9, 2399--2433,
\doi{10.1017/etds.2019.4}.

\bibitem{FengYi2026}
D.-J.~Feng and T.-H.~Yi,
On the Rajchman property of homogeneous self-affine measures, preprint
(2026), \href{https://arxiv.org/abs/2609.23474}{arXiv:2609.23474}.

\bibitem{Garsia1962}
A.~M.~Garsia,
Arithmetic properties of Bernoulli convolutions,
\emph{Trans. Amer. Math. Soc.} \textbf{102} (1962), 409--432,
\doi{10.1090/S0002-9947-1962-0137961-5}.

\bibitem{Gilbert1981}
W.~J.~Gilbert,
Radix representations of quadratic fields,
\emph{J. Math. Anal. Appl.} \textbf{83} (1981), no.~1, 264--274,
\doi{10.1016/0022-247X(81)90262-6}.

\bibitem{Hata1985}
M.~Hata,
On the structure of self-similar sets,
\emph{Japan J. Appl. Math.} \textbf{2} (1985), 381--414,
\doi{10.1007/BF03167083}.

\bibitem{Hutchinson1981}
J.~E.~Hutchinson,
Fractals and self similarity,
\emph{Indiana Univ. Math. J.} \textbf{30} (1981), no.~5, 713--747,
\doi{10.1512/iumj.1981.30.30055}.

\bibitem{JarvenpaaEtAl2010Porosity}
E.~J\"arvenp\"a\"a, M.~J\"arvenp\"a\"a, A.~K\"aenm\"aki, T.~Rajala,
S.~Rogovin and V.~Suomala,
Packing dimension and Ahlfors regularity of porous sets in metric spaces,
\emph{Math. Z.} \textbf{266} (2010), no.~1, 83--105,
\doi{10.1007/s00209-009-0555-2}.

\bibitem{KataiKovacs1981}
I.~K\'atai and B.~Kov\'acs,
Canonical number systems in imaginary quadratic fields,
\emph{Acta Math. Acad. Sci. Hungar.} \textbf{37} (1981), no.~1--3, 159--164,
\doi{10.1007/BF01904880}.

\bibitem{Kewarth2026Boundary}
J.~Kewarth,
Boundary and interior of root sets of power series,
preprint, 2026, \href{https://arxiv.org/abs/2610.36279}{arXiv:2610.36279}.

\bibitem{KiratLau2000}
I.~Kirat and K.-S.~Lau,
On the connectedness of self-affine tiles,
\emph{J. London Math. Soc. (2)} \textbf{62} (2000), no.~1, 291--304,
\doi{10.1112/S002461070000106X}.

\bibitem{LagariasWang1996Adv}
J.~C.~Lagarias and Y.~Wang,
Self-affine tiles in \(\R^n\),
\emph{Adv. Math.} \textbf{121} (1996), no.~1, 21--49,
\doi{10.1006/aima.1996.0045}.

\bibitem{LaiLauRao2013}
C.-K.~Lai, K.-S.~Lau and H.~Rao,
Spectral structure of digit sets of self-similar tiles on \(\mathbb R^1\),
\emph{Trans. Amer. Math. Soc.} \textbf{365} (2013), no.~7, 3831--3850,
\doi{10.1090/S0002-9947-2013-05787-X}.

\bibitem{LauNgaiRao2001}
K.-S.~Lau, S.-M.~Ngai and H.~Rao,
Iterated function systems with overlaps and self-similar measures,
\emph{J. London Math. Soc. (2)} \textbf{63} (2001), no.~1, 99--116,
\doi{10.1112/S0024610700001654}.

\bibitem{LeungLau2007}
K.-S.~Leung and K.-S.~Lau,
Disklikeness of planar self-affine tiles,
\emph{Trans. Amer. Math. Soc.} \textbf{359} (2007), no.~7, 3337--3355,
\doi{10.1090/S0002-9947-07-04106-2}.

\bibitem{LeungLuo2013}
K.-S.~Leung and J.~J.~Luo,
Boundaries of disk-like self-affine tiles,
\emph{Discrete Comput. Geom.} \textbf{50} (2013), 194--218,
\doi{10.1007/s00454-013-9505-1}.

\bibitem{LiuLuoXie2014}
J.-C.~Liu, J.~J.~Luo and H.-W.~Xie,
On the connectedness of planar self-affine sets,
\emph{Chaos Solitons Fractals} \textbf{69} (2014), 107--116,
\doi{10.1016/j.chaos.2014.09.008}.

\bibitem{Rapaport2022Rajchman}
A.~Rapaport,
On the Rajchman property for self-similar measures on \(\R^d\),
\emph{Adv. Math.} \textbf{403} (2022), article 108375,
\doi{10.1016/j.aim.2022.108375};
\href{https://arxiv.org/abs/2104.03955}{arXiv:2104.03955}.

\bibitem{ShmerkinSolomyak2006}
P.~Shmerkin and B.~Solomyak,
Zeros of \(\{-1,0,1\}\) power series and connectedness loci for self-affine
sets, \emph{Exp. Math.} \textbf{15} (2006), no.~4, 499--511,
\doi{10.1080/10586458.2006.10128977}.

\bibitem{Silvestri2019Thesis}
S.~Silvestri,
\emph{The dynamics of semigroups of contraction similarities on the plane},
Ph.D. dissertation, Purdue University, Indianapolis, 2019,
\doi{10.7912/C2/2406}.

\bibitem{Solomyak2004}
B.~Solomyak,
``Mandelbrot set'' for a pair of linear maps: the local geometry,
\emph{Anal. Theory Appl.} \textbf{20} (2004), no.~2, 149--157,
\doi{10.1007/BF02901438}.

\bibitem{Solomyak2005Asymptotic}
B.~Solomyak,
On the ``Mandelbrot set'' for pairs of linear maps: asymptotic
self-similarity, \emph{Nonlinearity} \textbf{18} (2005), no.~5, 1927--1943,
\doi{10.1088/0951-7715/18/5/003}.

\bibitem{SolomyakXu2003}
B.~Solomyak and H.~Xu,
On the ``Mandelbrot set'' for a pair of linear maps and complex Bernoulli
convolutions, \emph{Nonlinearity} \textbf{16} (2003), no.~5, 1733--1749,
\doi{10.1088/0951-7715/16/5/311}.

\bibitem{Streck2026}
L.~Streck,
On absolute continuity and maximal Garsia entropy for self-similar measures
with algebraic contraction ratio,
\emph{Math. Proc. Cambridge Philos. Soc.} \textbf{180} (2026), no.~1,
145--190,
\doi{10.1017/S0305004125000350}.

\bibitem{Varju2018Survey}
P.~P.~Varj\'u,
Recent progress on Bernoulli convolutions, in \emph{European Congress of
Mathematics}, Eur. Math. Soc., Z\"urich, 2018, 847--867,
\doi{10.4171/176-1/38}.

\bibitem{Zajicek2005}
L.~Zaj\'\i\v{c}ek,
On \(\sigma\)-porous sets in abstract spaces,
\emph{Abstr. Appl. Anal.} \textbf{2005} (2005), no.~5, 509--534,
\doi{10.1155/AAA.2005.509}.

\end{thebibliography}
\end{document}

\maketitle

This supplement accompanies \emph{Quadratic integers in the connectedness
loci of collinear fractals}. It records an independent arithmetic proof of
the singularity direction of the divisibility criterion. The main paper uses
a fundamental-cell counting argument; the construction here instead produces
an explicit dual-lattice frequency at which the Fourier transform is nonzero
and remains unchanged along an expanding sequence. The arithmetic statement
allows either sign of the norm and does not require irreducibility.

\section{A valuation certificate for quadratic recurrences}

For a prime \(p\), write \(v_p\) for the valuation on \(\Q\), normalized by
\(v_p(p)=1\), with \(v_p(0)=\infty\). The inequality below in particular
requires every indicated term to be nonzero.

\begin{theorem}\label{thm:certificate}
Let \(a,\nu\in\Z\), with \(\nu\ne0\), and let \(p\) be a prime with
\(e=v_p(\nu)\ge1\). There are integers \(s_0,s_1\) for which the sequence
defined by
\[
 s_{j+2}=as_{j+1}-\nu s_j\qquad(j\ge0)
\]
satisfies
\[
 s_j\ne0,\qquad v_p(s_j)\le(j-1)e\qquad(j\ge1).
\]
\end{theorem}

\begin{proof}
Write \(v=v_p\) and \(\alpha=v(a)\). Let
\(U_0=0\), \(U_1=1\), and \(U_{j+2}=aU_{j+1}-\nu U_j\). Induction gives
\begin{equation}\label{eq:lucas}
 U_j=\sum_{0\le i<j/2}\binom{j-1-i}{i}a^{j-1-2i}(-\nu)^i,
 \qquad U_{j+1}U_{j-1}-U_j^2=-\nu^{j-1}\quad(j\ge1).
\end{equation}

\emph{The case \(2\alpha<e\).}
Take \((s_0,s_1)=(0,1)\). In the first formula of \eqref{eq:lucas}, the
term of index zero has valuation \((j-1)\alpha\), and every other nonzero
term has strictly larger valuation, because \(e-2\alpha>0\).
Thus \(s_j=U_j\ne0\) and \(v(s_j)=(j-1)\alpha\le(j-1)e\).

\emph{The case \(2\alpha\ge e\).}
Now \(p\mid a\). Every nonzero term in \eqref{eq:lucas} has valuation at
least \((j-1)e/2\), also when \(a=0\). Consequently
\begin{equation}\label{eq:lower}
 v(U_j)\ge(j-1)e/2\quad(j\ge1).
\end{equation}
Put \(J=\{j\ge2:v(U_j)\ge je/2\}\). If \(j\in J\), then
\(v(U_jU_{j-2})>(j-2)e\): for \(j=2\) this follows from \(U_0=0\),
and otherwise from \eqref{eq:lower}. Cassini's identity in
\eqref{eq:lucas} therefore gives
\begin{equation}\label{eq:predecessor}
 v(U_{j-1})=(j-2)e/2\quad(j\in J).
\end{equation}
If \(J\) is empty, the pair \((0,1)\) works, since
\(v(U_j)<je/2\le(j-1)e\) for \(j\ge2\).
Suppose henceforth that \(J\ne\varnothing\), and put \(k=\min J\).

Let \(R=\Z_{(p)}\) be the rational numbers with denominator prime to
\(p\), and let \(\mathcal O=R[X]/(X^2-aX+\nu)\). Denote the class of
\(X\) by \(x\). Every element has a unique form \(r+tx\), with
\(r,t\in R\); write \(\beta(r+tx)=t\). For \(c\in R\), put
\(w_c=1+cx\). Since \(x^j=U_jx-\nu U_{j-1}\),
\begin{equation}\label{eq:slopes}
 \beta(w_cx^j)=U_j+cU_{j+1},\qquad
 w_cw_d=(1-\nu cd)w_{c\oplus d},\qquad
 c\oplus d=\frac{c+d+acd}{1-\nu cd}.
\end{equation}
The denominator is a unit in \(R\). Multiplication in \(\mathcal O\)
shows that \(\oplus\) is associative and commutative. Its identity is zero
and the inverse of \(c\) is \(-c/(1+ac)\), whose denominator is a unit
because \(p\mid a\). Thus \((R,\oplus)\) is a group. Write \([m]c\)
for the sum of \(m\) copies of \(c\), with \([0]c=0\).

The identity
\[
 c\oplus d-(c+d)=\frac{cd\bigl(a+\nu(c+d)\bigr)}{1-\nu cd}
\]
implies
\begin{equation}\label{eq:congruence}
 v\bigl(c\oplus d-(c+d)\bigr)\ge v(c)+v(d)+1.
\end{equation}
In particular \(c\oplus d\equiv c+d\pmod p\), and \(pR\) is closed
under \(\oplus\). If \(c\in pR\setminus\{0\}\), induction gives
\([m]c\equiv mc\pmod{p^{2v(c)+1}}\). Hence
\(v([m]c)=v(c)\) for \(p\nmid m\), and
\(v([p]c)=v(c)+1\), since \(v(c)+1<2v(c)+1\).
Iterating proves
\begin{equation}\label{eq:multiples}
 v([m]c)=v(c)+v(m)
 \qquad(c\in pR\setminus\{0\},\ m\ge1).
\end{equation}
For \(c=0\), all multiples are zero.

By \eqref{eq:predecessor}, \(A=-\nu U_{k-1}\ne0\) has valuation
\(ke/2\). Thus \(c_*=U_k/A\in R\) and \(x^k=Aw_{c_*}\).
For \(1\le i<k\), minimality of \(k\), together with
\eqref{eq:lower}, gives
\(v(U_i)<ie/2\le v(U_{i+1})\). Therefore
\begin{equation}\label{eq:generic}
 v\bigl(\beta(w_cx^i)\bigr)=v(U_i)<ie/2
 \qquad(c\in R,\ 1\le i<k).
\end{equation}

Choose an integer \(c\), to be specified, and set
\(s_j=\beta(w_cx^j)=U_j+cU_{j+1}\). Its initial pair is
\((s_0,s_1)=(c,1+ca)\). For \(j=mk+i\), where
\(m\ge0\) and \(0\le i<k\), repeated use of \eqref{eq:slopes} gives
\(w_cx^j=\varepsilon A^mw_{c\oplus[m]c_*}x^i\), with
\(\varepsilon\) a unit in \(R\). Hence
\begin{align}
 v(s_j)&=mke/2+v(U_i)<je/2 &&(1\le i<k),\label{eq:ordinary}\\
 v(s_{mk})&=mke/2+v(c\oplus[m]c_*) &&(m\ge1).\label{eq:exceptional}
\end{align}
The desired conclusion follows from \eqref{eq:ordinary} when \(i>0\):
for \(j\ge2\), \(je/2\le(j-1)e\), and \(s_1=1+ca\) is a unit.
It remains to choose \(c\in\Z\) such that
\begin{equation}\label{eq:target}
 v(c\oplus[m]c_*)\le(mk/2-1)e\quad(m\ge1).
\end{equation}
The right side is nonnegative, since \(k\ge2\).

If \(c_*\in pR\), including \(c_*=0\), take \(c=1\).
Then \(1\oplus[m]c_*\equiv1\pmod p\), proving \eqref{eq:target}.

Otherwise \(c_*\) is a unit. Put \(D=v([p]c_*)\), allowing
\(D=\infty\) if \([p]c_*=0\). Reduction modulo \(p\) gives
\(D\ge1\) and \(v([m]c_*)=0\) when \(p\nmid m\).
If \(D<\infty\), \eqref{eq:multiples} gives
\(v([pt]c_*)=D+v(t)\) for \(t\ge1\).
If \(D\le(pk/2-1)e\), take \(c=0\). For \(m=pt\), use
\(v(t)\le t-1\le(t-1)pke/2\) to obtain \eqref{eq:target};
for \(p\nmid m\), its left side is zero.

Finally suppose that \(D>(pk/2-1)e\), including \(D=\infty\).
Since \((pk/2-1)e\ge1\), one has \(D\ge2\).
Put \(g=[2]c_*\) and \(g'=-g/(1+ag)\), so that \(g'\oplus g=0\).
Choose any integer \(c\) with
\(c\equiv p\oplus g'\pmod{p^2}\).
All denominators in \(\oplus\) are units, so this operation respects
congruences modulo \(p^2\). Consequently
\(y=c\oplus g\equiv p\pmod{p^2}\), and \(v(y)=1\).
Also \(c\equiv-2c_*\pmod p\), so \(c\oplus[m]c_*\) is a unit unless
\(m\equiv2\pmod p\).

Every positive integer in the latter residue class is \(m=2+pt\) with
\(t\ge0\), also when \(p=2\). For such \(m\),
\[
 c\oplus[m]c_*=y\oplus[pt]c_*.
\]
The second term is zero or has valuation at least \(D\ge2\), so
\eqref{eq:congruence} shows that this expression has valuation one.
Since \(m\ge2\), one has \((mk/2-1)e\ge1\), proving
\eqref{eq:target} and the theorem.
\end{proof}

\begin{remark}[Termination and the small primes]\label{rem:termination}
The search for \(k\) in the second case always terminates. To see this,
let \(\theta,\theta'\) be the roots of \(X^2-aX+\nu\) in a finite
extension of \(\Q_p\), and extend \(v_p\) there. Both roots have valuation
\(e/2\) when \(2v_p(a)\ge e\). If they coincide, then
\(U_j=j\theta^{j-1}\). Otherwise, with \(u=\theta'/\theta\),
\[
 v(U_j)-(j-1)e/2=v(1-u^j)-v(1-u).
\]
The right side is unbounded: a suitable positive power of the unit \(u\)
has residue one, and its successive \(p\)-power iterates tend to one.
The same conclusion holds if a power is already one. Thus \(J\ne\varnothing\).

The final branch of the proof is needed only at \(p=2,3\).
For \(p\ge5\), induction using \eqref{eq:congruence} more precisely gives
\[
 [m]c\equiv mc
 +ac^2\frac{m(m-1)}2
 +\nu c^3\frac{m(m-1)(m+1)}3\pmod{p^2}.
\]
At \(m=p\), the last two terms vanish modulo \(p^2\), so
\([p]c\equiv pc\pmod{p^2}\). Thus \(D=1\) for a unit \(c\),
which belongs to the preceding branch. This observation is not needed
for the theorem.
\end{remark}

\section{The Fourier certificate}

For an expanding real matrix \(M\), every eigenvalue has modulus greater
than one. Its inverse powers decay geometrically up to a polynomial factor;
equivalently, for some \(C>0\) and \(0<r<1\),
\(\|M^{-j}\|\le Cr^j\). This ensures convergence of all series below.

\begin{corollary}\label{cor:fourier}
Let \(M\in M_2(\R)\) have characteristic polynomial
\(X^2-aX+\nu\in\Z[X]\), with \(M\) expanding, and suppose that
\(v,Mv\) are linearly independent. Put \(L=\Z v+\Z Mv\), and let
\(\mu_n\) be the law of
\(\sum_{j\ge1}d_jM^{-j}v\), where the digits are independent and
uniform on \(\{0,\ldots,n-1\}\), \(n\ge2\).
If \(\nu\nmid n\), there is \(\zeta\in L^*\setminus\{0\}\) such that
\[
 \widehat\mu_n((M^{\mathsf T})^K\zeta)
 =\widehat\mu_n(\zeta)\ne0\quad(K\ge0).
\]
In particular, \(\mu_n\) is singular and its Fourier transform does not
tend to zero at infinity. The frequency \(\zeta\) is determined by the
initial pair in Theorem~\ref{thm:certificate}.
\end{corollary}

\begin{proof}
Define \(B=aI-M=\nu M^{-1}\). Cayley--Hamilton gives
\(ML\subset L\), \(BL\subset L\), and \(B^2=aB-\nu I\).
Moreover \(v,Bv\) is a basis of \(L\), because \(Bv=av-Mv\).
Choose a prime \(p\) for which \(v_p(n)<e=v_p(\nu)\), and obtain
\((s_0,s_1)\) from Theorem~\ref{thm:certificate}. There is a unique
\(\zeta\in L^*\) with
\(\langle\zeta,v\rangle=s_0\) and
\(\langle\zeta,Bv\rangle=s_1\). It is nonzero since \(s_1\ne0\).
By the recurrence,
\[
 \langle\zeta,B^jv\rangle=s_j,\qquad
 \langle\zeta,M^{-j}v\rangle=s_j/\nu^j.
\]
With
\(\phi_n(t)=n^{-1}\sum_{d=0}^{n-1}e^{2\pi i dt}\), independence gives
\[
 \widehat\mu_n(\xi)
 =\prod_{j\ge1}\phi_n(\langle\xi,M^{-j}v\rangle).
\]
The zeros of \(\phi_n\) are precisely
\(n^{-1}\Z\setminus\Z\). Since
\[
 v_p(ns_j/\nu^j)\le v_p(n)-e<0,
\]
none of the factors at \(\xi=\zeta\) vanishes.
Also \(\sum_j|\langle\zeta,M^{-j}v\rangle|<\infty\), and
\(|1-\phi_n(t)|\le\pi(n-1)|t|\), so their product converges to a
nonzero value.

For \(\xi=(M^{\mathsf T})^K\zeta\), the factors with \(j\le K\)
are one, since \(M^{K-j}v\in L\). The remaining factors give exactly
the same product as at \(\zeta\). Furthermore
\(|(M^{\mathsf T})^K\zeta|\to\infty\), because
\(\zeta=(M^{-\mathsf T})^K(M^{\mathsf T})^K\zeta\) and
\(\|(M^{-\mathsf T})^K\|\to0\).
The Riemann--Lebesgue lemma therefore excludes absolute continuity.

Finally, \(\mu_n\) has pure Lebesgue type. Indeed, in its Lebesgue
decomposition, the absolutely continuous and singular parts separately
satisfy the affine invariance equation, because invertible affine maps
preserve these classes. If the absolutely continuous part were nonzero,
normalizing it would give the same invariant probability measure, by
uniqueness for a contracting affine iterated function system. Thus
non-absolute-continuity implies singularity.
\end{proof}

For a non-real quadratic integer \(q\) of trace \(a\) and norm
\(\nu\ge2\), take multiplication by \(q\) for \(M\) and \(v=1\).
Then \(L=\Z[q]\) and \(B\) is multiplication by \(\overline q\).
Using the real bilinear pairing \((\zeta,z)\mapsto\Rea(\zeta z)\),
the frequency is characterized by
\[
 \Rea\zeta=s_0,\qquad \Rea(\zeta\overline q)=s_1.
\]
Writing \(q=x+iy\), one can take
\(\zeta=s_0+i(s_1-xs_0)/y\). The expansion sequence is \(\zeta q^K\)
in this convention. Affine rescaling transfers the conclusion to the
symmetric digits used in the main paper.

\section{Examples and verification}

The Lucas pair \((0,1)\) does not always work. The table gives three
instances where it fails and the replacement furnished by the construction.
The third column records one forbidden Fourier factor for the Lucas pair.
\[
\begin{array}{c|c|c|c|c}
(a,\nu)&n&U_j/\nu^j& p &(s_0,s_1)\\\hline
(4,6)&9&U_2/6^2=1/9&2&(1,5)\\
(2,6)&81&U_4/6^4=-1/81&2&(2,5)\\
(3,30)&10^6&U_6/30^6=7/10^6&3&(2,7)
\end{array}
\]
For the first example, \(k=2\) and \(c_*=-2/3\in2R\).
For the second, \(k=2\), \(c_*=-1/3\), and
\([2]c_*=-4/3\), so \(D=2\).
For the third, \(k=2\), \(c_*=-1/10\), and
\([3]c_*=-189/190\), so \(D=3\).
The latter two examples exercise the final branch at both small primes.

The companion verification program checks the construction with exact
integer and rational arithmetic over stated finite ranges, including
negative norms and traces. These checks are independent of the proof;
Theorem~\ref{thm:certificate} gives the valuation inequality for every
index, and Corollary~\ref{cor:fourier} gives the full infinite product.